\documentclass[ecta,nameyear,final,nolinenumbers]{econsocart-arxiv}
\usepackage{setspace}
\makeatletter
\let\plainfrontnotetext\@footnotetext
\AddToHook{env/frontmatter/begin}{\let\@footnotetext\plainfrontnotetext}
\makeatother
\RequirePackage[colorlinks,citecolor=blue,linkcolor=blue,urlcolor=blue]{hyperref}

\makeatletter
\def\copyright@text{}
\def\copyrightline@text{}
\makeatother

\newcommand{\E}{\mathbb{E}}
\newcommand{\p}{\mathbb{P}}
\newcommand{\st}{\le_{\mathrm{st}}}

\newcommand{\icx}{\leq_{\mathrm{2\textnormal{-}icx}}}
\newcommand{\sicx}{\leq_{\mathrm{s\textnormal{-}icx}}}
\newcommand{\icv}{\leq_{\text {2-icv}}}

\newcommand{\R}{\mathbb{R}}
\newcommand{\Z}{\mathbb{Z}}

\newcommand{\Rp}{[0,+\infty)}

\newcommand{\SL}{\mathrm{SL}}
\newcommand{\diff}{\mathop{}\!\mathrm{d}}
\newcommand{\I}[1]{\mathbf{1}_{\{#1\}}}

\newcommand{\ppp}{\mathrm{ppp}}
\newcommand{\cfep}{\mathrm{cfep}}

\newcommand{\wt}{\mathrm{wt}}

\DeclareMathOperator{\sgn}{sgn}
\DeclareMathOperator{\He}{He}
\DeclareMathOperator{\mrl}{mrl}
\DeclareMathOperator{\hmrl}{hmrl}
\DeclareMathOperator{\LT}{LT}

\usepackage{amsmath, amssymb, amsthm}
\usepackage{natbib}
\usepackage{bm}
\usepackage{enumitem}
\usepackage{graphicx}
\graphicspath{{image/}}
\usepackage{multirow}
\usepackage{xcolor}
\usepackage{subcaption}
\usepackage{booktabs}
\usepackage{tabularx}
\usepackage{multirow}
\usepackage{rotating}

\usepackage{makecell}
\usepackage{algorithm}
\usepackage{algpseudocode}
\usepackage{pifont}
\newcommand{\xmark}{\text{\ding{55}}}
\startlocaldefs
\theoremstyle{plain}
\newtheorem{theorem}{Theorem}[section]
\newtheorem{lemma}{Lemma}[section]
\newtheorem{proposition}{Proposition}[section]

\theoremstyle{definition}
\newtheorem{definition}{Definition}[section]

\newtheorem{remark}{Remark}[section]
\newtheorem{example}{Example}[section]
\endlocaldefs
\allowdisplaybreaks[2]
\setlist[description]{beginpenalty=10000}
\newcommand{\beginsupplement}{%
    \clearpage
    \setcounter{section}{0}
    \renewcommand{\thesection}{S\arabic{section}}
    \renewcommand{\theHsection}{S\arabic{section}}
    \renewcommand{\theHequation}{S\arabic{equation}}

    \setcounter{equation}{0}
    \renewcommand{\theequation}{S\arabic{equation}}

    \setcounter{table}{0}
    \renewcommand{\thetable}{S\arabic{table}}

    \setcounter{figure}{0}
    \renewcommand{\thefigure}{S\arabic{figure}}

    \setcounter{theorem}{0}
    \renewcommand{\thetheorem}{S\arabic{theorem}}
    \counterwithout{lemma}{section}
    \setcounter{lemma}{0}
    \renewcommand{\thelemma}{S\arabic{lemma}}
    \counterwithout{proposition}{section}
    \setcounter{proposition}{0}
    \renewcommand{\theproposition}{S\arabic{proposition}}
    \phantomsection
    \addcontentsline{toc}{section}{Supplementary Material}
}

\begin{document}

\begin{frontmatter}

\runtitle{Moment Testing for Stochastic Orders}
\title{Moment Characterizations and Nonparametric Testing for Stochastic Orders}

\begin{aug}
\author[ad2]{\fnms{Lan}~\snm{Bu}\ead[label=e1]{bulan@sufe.edu.cn}}
\author[ad1]{\fnms{Ning}~\snm{Cai}\ead[label=e2]{ningcai@hkust-gz.edu.cn}}
\address[ad1]{%
\orgdiv{Thrust of Financial Technology},
\orgname{The Hong Kong University of Science and Technology (Guangzhou)}}
\address[ad2]{%
\orgdiv{School of Mathematics},
\orgname{Shanghai University of Finance and Economics}}
\end{aug}

\begin{abstract}
We use classical moment problems to obtain a unified characterization of stochastic orders.
Under mild determinacy conditions, each order we study holds if and only if every matrix in an associated sequence of Hankel or Toeplitz matrices constructed from generalized moments is positive semidefinite.
Our results cover the usual stochastic order, $s$-increasing convex orders, infinite-order stochastic dominance, uniform stochastic ordering, and Lorenz dominance, among other stochastic orders.
We use these characterizations to develop two nonparametric tests, a pooled permutation procedure (PPP) and a novel cross-fitted eigen-projection (CFEP) test.
CFEP offers a new testing method that does not rely on the least favorable case (LFC).
Both tests accommodate discrete distributions, unequal sample sizes, and, under mild tail conditions, unbounded support.
Their reliance on sample moments permits privacy-preserving, decentralized implementation via secure multi-party computation.
In Monte Carlo experiments, the tests have power comparable to or greater than that of standard tests based on empirical distribution functions.
\end{abstract}


\end{frontmatter}
\section{Introduction}
\subsection{Background}

Stochastic orders (or stochastic dominance) are fundamental tools for comparing random variables and probability distributions.
They are widely used across a variety of fields, including economics, finance, and other areas of social sciences, to compare welfare, risk, and the performance of different random phenomena.
For example, in welfare economics, stochastic orders are used to compare income distributions and assess welfare implications (\citealp{davidson2000statistical}; \citealp{duclos2006robust}; \citealp{alkire2011counting}; \citealp{muller2017between}; \citealp{pomatto2020stochastic}; \citealp{mu2024background}); in finance, they are employed to compare asset returns and evaluate portfolio performance (\citealp{porter1972stochastic}; \citealp{kuosmanen2004efficient}; \citealp{post2017portfolio}; \citealp{post2018portfolio}; \citealp{luo2025portfolio}).
In a broad range of economic and social science contexts, such as industrial organization, public economics, labor economics, behavioral economics, consumer economics, and economics of education, stochastic orders are used to compare different scenarios or policies (\citealp{guerre2009nonparametric, grubb2009selling, gavazza2011leasing, martinez2019failures, fort2020cognitive, abebe2021selection, esponda2024mental, cotton2026don}).
Testing for stochastic orders is an essential aspect of statistical inference in these contexts, as it allows researchers to formally assess whether one distribution can be considered better or worse than another according to specific criteria.

Traditional inference for stochastic orders is fundamentally anchored in the evaluation of empirical distribution functions (EDFs).
The predominant paradigm in this literature operates by measuring the distance between the EDFs of two samples---or their integrated counterparts for higher-order dominance---using various functional norms.
For instance, taking the supremum of these EDF differences (the one-sided Kolmogorov-Smirnov statistic) has been a cornerstone since the pioneering work of \citet{mcfadden1989testing}.
This foundational framework was subsequently generalized by \citet{barrett2003consistent} for higher-order dominance.
It was further extended by \citet{linton2005consistent} to accommodate serial dependence and by \citet{horvath2006testing} to allow for unbounded supports.
Within this same EDF-based architecture, utilizing integral-based metrics---analogous to one-sided Cram\'{e}r-von Mises and Anderson-Darling statistics---provides an alternative way to aggregate these distributional differences, as demonstrated by \citet{hall2005unified} and \citet{bennett2008consistent}.

Many extensions of these EDF-based methods have also been proposed.
Some aim to improve test power (\citealp{linton2010improved, donald2016improving, lok2021improved, beare2026modified}); others focus on testing the stochastic dominance efficiency of portfolios (\citealp{post2003empirical, scaillet2010testing, linton2014testing}), testing ``almost stochastic dominance'' (\citealp{baillo2025tests, anderson2020somewhere}) and ``time stochastic dominance'' (\citealp{LEE2023352}), or accommodating covariates (\citealp{lee2009testing, ANDREWS2017275, linton2023testing}).
For a comprehensive review of the literature on
stochastic dominance testing, we refer to \citet{whang2019econometric}.

\subsection{Motivation and Our Contribution}

In this paper, we explore a fundamentally different approach to stochastic order testing based on the moment characterizations of stochastic orders.
The central motivation stems from the concept of moment determinacy: under classical conditions (e.g., compact support or Carleman's condition), a moment sequence uniquely determines its underlying probability distribution.
Therefore, stochastic orders should, in principle, be fully characterizable through moment sequences.
Classical moment problems---such as the Hamburger, Stieltjes, and Hausdorff problems---provide necessary and sufficient conditions for a sequence to represent a valid measure, formulated via the positive semidefiniteness of Hankel matrices.
Inspired by these classical results, we investigate whether stochastic orders can be algebraically characterized through similar matrix properties.

Our investigation confirms this intuition and constitutes the main theoretical contribution of this paper.
For distributions supported on bounded intervals, and for half-line distributions satisfying a joint shifted Carleman condition, we establish that $s$-increasing convex orders can be completely characterized by the positive semidefiniteness of specific Hankel-type matrices derived from normalized moment difference sequences.
When lower moments are matched, these characterizations extend to the whole real line.
Moreover, for distributions supported on $(0,2\pi]$, the trigonometric moment problem yields analogous characterizations in terms of Toeplitz matrices.

Building upon these algebraic characterizations, we propose a novel nonparametric testing framework for stochastic orders.
The test statistic is defined as the minimum eigenvalue of empirical Hankel or Toeplitz matrices constructed from sample moments, with critical values determined via resampling procedures, including pooled permutation procedures and cross-fitted eigen-projection methods.

Compared to the extensive literature on EDF based tests, our moment-based framework overcomes several intrinsic limitations and offers distinct methodological advantages:

\textbf{Methodological Generality and Robustness.}
Many EDF-based tests assume continuous distributions or effectively restrict testing to bounded sets.
In contrast, our moment-based procedures naturally accommodate unbounded supports under mild Carleman conditions, and apply to discrete distributions without any modification.
When a Gaussian or exponential weighting is used, these tail conditions can be relaxed further, enabling the testing of heavier-tailed distributions as long as the moments required for the stochastic order to be well-defined exist.
Moreover, our framework naturally accommodates unequal sizes between the two samples, avoiding the restrictive assumptions required by some canonical tests.
See Table~\ref{tab:method_comparison} for a detailed comparison of our method with existing approaches.

\begin{table}[htbp]
    \centering
    \caption{Comparison of our proposed method with existing methods}
    \label{tab:method_comparison}
    \resizebox{\textwidth}{!}{
        \begin{tabular}{@{}lccccccccccc@{}}
        \toprule
        \textbf{Feature} & \textbf{Our method} & \textbf{MF} &\textbf{BD} & \textbf{LMW} & \textbf{HY} & \textbf{HKZ} & \textbf{BN} & \textbf{LSW} & \textbf{DH} & \textbf{LT} &\textbf{BC}\\
        \midrule
        Test statistic & \textbf{Min. EV} & KS & KS & KS & Int. & W.KS & Int. & Int. & KS & Int. & WMW\\
        SD of arbitrary order & \textbf{\checkmark} & \xmark & \checkmark & \checkmark & \checkmark & \checkmark & \checkmark & \checkmark & \checkmark & \checkmark & \xmark \\
        Extended to other orders & \textbf{\checkmark} & \xmark & \xmark & \xmark & \xmark & \xmark & \xmark & \xmark & \xmark & \xmark & \xmark \\
        Unbounded distribution & \textbf{\checkmark} & \xmark & \xmark & \xmark & \xmark & \checkmark & \xmark & \checkmark & \xmark & \xmark & \checkmark\\
        Discrete distribution & \textbf{\checkmark} & \xmark & \xmark & \xmark & \xmark & \xmark & \xmark & \xmark & \xmark & \xmark & \xmark\\
        Privacy preservation  & \textbf{\checkmark} & \xmark & \xmark & \xmark & \xmark & \xmark & \xmark & \xmark & \xmark & \xmark & \xmark\\
        Not LFC based & \ding{109} & \xmark & \xmark & \checkmark & \xmark & \xmark & \xmark & \checkmark & \checkmark & \checkmark & \checkmark\\
        Non-i.i.d. data & \xmark & \xmark & \xmark & \checkmark & \xmark & \xmark & \xmark & \checkmark & \xmark & \xmark & \xmark\\
        Unequal sample sizes & \textbf{\checkmark} & \xmark & \checkmark & \xmark & \checkmark & \checkmark & \checkmark & \xmark & \checkmark & \xmark & \checkmark\\
        \bottomrule
        \end{tabular}
    }
    \vspace{1ex}
    \begin{minipage}{0.9\textwidth}
        \vspace{4pt}
        \footnotesize
        \textbf{Notes:} Comparison of our proposed method with existing approaches, including \citet{mcfadden1989testing} (``MF''), \citet{barrett2003consistent} (``BD''), \citet{linton2005consistent} (``LMW''), \citet{hall2005unified} (``HY''), \citet{horvath2006testing} (``HKZ''), \citet{bennett2008consistent} (``BN''), \citet{linton2010improved} (``LSW''), \citet{donald2016improving} (``DH''), \citet{lok2021improved} (``LT'') and \citet{beare2026modified} (``BC'').
        ``Min. EV'' denotes the minimum eigenvalue of empirical moment matrices,
         ``KS'' denotes Kolmogorov-Smirnov type test statistics, ``Int.'' denotes integral-based test statistics,  ``W.KS'' denotes weighted Kolmogorov-Smirnov type test statistics, and ``WMW'' denotes the Wilcoxon-Mann-Whitney type test statistics.
         The checkmark (\checkmark) indicates that the method can handle the corresponding feature, and the cross (\xmark)  indicates that it cannot handle the corresponding feature.
         ``Not LFC based'' indicates whether the method relies on the least favorable case (LFC) for inference, which can lead to conservative tests.
         We use a special symbol (\ding{109}) because PPP relies on the LFC whereas CFEP does not.
         Our moment-based test can be extended to accommodate non-i.i.d. data, but we do not pursue this extension in the current paper due to space constraints.
    \end{minipage}
\end{table}

\textbf{Theoretical Extensibility and a Unified Framework.}
Beyond its application to the $s$-increasing convex and concave orders, a fundamental advantage of this moment-based approach is its extensive generalizability.
We demonstrate that this methodology can be developed into a unified framework for characterizing a much broader range of stochastic orders. 
Indeed, our tests can be extended to various important stochastic orders, including the star-shaped order, the hazard rate order, the Laplace transform order, and the Lorenz order.
See Table~\ref{tab:delta_gamma_final_fixed} for the types of stochastic orders that can be characterized by our moment-based approach.

\textbf{Testing without Reliance on the Least Favorable Case.}
Many tests of stochastic dominance are calibrated under the least favorable case (LFC), in which the two distributions coincide.
Such tests can have low power when the proposed order holds over much of the support but fails in a small region.
Our cross-fitted eigen-projection (CFEP) test avoids reliance on the LFC by using one part of each sample to identify a potential violation and the other to assess the evidence for it.

\textbf{Suitability for Decentralized and Privacy-Preserving Data Environments.}
A unique practical advantage of our testing framework is its reliance exclusively on sample moments rather than full individual-level observations.
This feature renders the proposed tests highly suitable for modern decentralized data environments.
It allows for strict privacy-preserving, distributed implementations (e.g., via Secure Multi-Party Computation) where raw data sharing across institutions is prohibited, a scenario where traditional EDF-based supremum or integral tests become computationally prohibitive or impossible to implement.

\textbf{Empirical Efficacy and Robustness.}
Extensive Monte Carlo simulations demonstrate that our proposed test exhibits robust finite-sample properties.
It effectively controls size and frequently delivers competitive or superior statistical power compared to canonical EDF benchmarks.
The power gains are particularly pronounced when violations of stochastic dominance occur in the tails. 
The test also performs well for distributions with unbounded support, including those with heavy tails.

The remainder of this paper is organized as follows.
Section~\ref{sec:prelim} introduces the necessary preliminaries on stochastic orders and moment problems.
Section~\ref{sec:moment_char} presents the main theoretical results on moment and trigonometric moment characterizations of stochastic orders.
Section~\ref{sec:general_test} develops the nonparametric testing framework and details the resampling methods; the asymptotic properties of the proposed tests are also established.
Section~\ref{sec:sim} reports the Monte Carlo simulation results, and Section~\ref{sec:empirical_application} presents the empirical application.
Section~\ref{sec:discussion} concludes with a discussion of potential extensions and future research directions.

\section{Preliminaries}\label{sec:prelim}
Throughout this paper, we consider two random variables $\xi$ and $\eta$ supported on an interval $I$, which can be either bounded or unbounded.
For any integer $k \ge 0$, their $k$-th moments are denoted by $\mu_k=\E[\xi^k]$ and $\nu_k=\E[\eta^k]$, respectively; for any integer $k \in\Z$, their $k$-th trigonometric moments are denoted by
$\mu_k^\triangle = \E[\exp(\mathrm{i} k \xi)]$ and $\nu_k^\triangle = \E[\exp(\mathrm{i} k \eta)]$, respectively, with $\mathrm{i}:=\sqrt{-1}$.
We assume, unless explicitly stated otherwise, that all these moments exist.

\subsection{Stochastic Orders}\label{subsec:stochastic_orders}

In this subsection, we introduce the definitions of stochastic orders and their equivalent characterizations that are relevant for our subsequent analysis.
For a comprehensive overview of stochastic orders and their applications, we refer to the monographs by \citet{shaked2007stochastic} and \citet{belzunce2015introduction}.

For any real-valued random variable $X$, we denote its cumulative distribution function (CDF) by $F_X(t):=\p(X\le t)$ and its survival function by $\overline F_X(t):=1-F_X(t)=\p(X>t)$.
Furthermore, for any integer $r\ge 0$, define the $r$-th order \textit{stop-loss transform} as $\SL_r(X;t) := \E\bigl[((X-t)_+)^{\,r}\bigr]$ for any $t\in \R$, where
$(y)_+ := \max\{y,0\}$ and $((y)_+)^0$ is interpreted as $\I{y > 0}$.
Note that $\SL_0(X;t)=\overline F_X(t)$, the survival function of $X$.
\begin{definition}[\emph{$s$-Increasing Convex and Concave Orders}]
\leavevmode\label{def:s_orders_stoploss}%
Let $s\ge 1$ be an integer.
We say that $\xi$ is smaller than $\eta$ in the \emph{$s$-increasing convex order}, denoted by
$\xi \sicx \eta$, if
\begin{equation}
\label{eq:def_sicx}
    \SL_{s-1}(\xi;t) \le \SL_{s-1}(\eta;t) \quad \text{for all } t\in I.
\end{equation}
We say that $\xi$ is smaller than $\eta$ in the \emph{$s$-increasing concave order}, denoted by $\xi \le_{s\text{-icv}} \eta$, if $-\eta \sicx -\xi$.
Moreover, we say that $\xi$ is smaller than $\eta$ in the \emph{$s$-convex order} (\emph{$s$-concave order}, resp.), denoted by $\xi \le_{s\text{-cx}} \eta$ ($\xi \le_{s\text{-cv}} \eta$, resp.), if $\xi \sicx \eta$ ($\xi \le_{s\text{-icv}} \eta$, resp.) and the first $s-1$ moments coincide, i.e., $\mu_k = \nu_k$ for all $k \in \{1, 2, \ldots, s-1\}$.
\end{definition}

The $\le_{s\text{-icv}}$ order is also called $s$-th-order stochastic dominance in the economics literature.
The first-order stochastic dominance implies that any decision-maker with an increasing utility function would prefer $\eta$ to $\xi$, and the second-order stochastic dominance implies that any decision-maker with an increasing and concave utility function (i.e., a risk-averse decision maker) would prefer $\eta$ to $\xi$.

For any real-valued random variable $X$ and any integer $s \ge 1$, define the $s$-th iterated tail integral of the survival function of $X$ recursively by
$\overline F_X^{[s]}(t):=\int_t^{\infty}\overline F_X^{[s-1]}(u) \diff u$ for $s\ge 1$, with the base case $\overline F_X^{[0]}(t):=\overline F_X(t)$.
A well-known characterization (see, e.g., \citealt{shaked2007stochastic}) states that $\xi \sicx \eta$ if and only if
$\overline F_\xi^{[s-1]}(t)\le \overline F_\eta^{[s-1]}(t)$ for all $t\in I$;
when $s=1$, this reduces to the familiar first-order stochastic dominance condition $\overline F_\xi(t)\le \overline F_\eta(t)$.
For any integer $s\geq1$, let $\mathcal U_s$ be the class of functions $u:I\to\R$ satisfying $u^{(j)}(t)\geq0$ for all $1\leq j\leq s$ and all $t\in I$.
When $I\subseteq[0,\infty)$, a sufficient condition for $\xi\sicx\eta$ is that $\E[u(\xi)]\leq\E[u(\eta)]$ for all $u\in\mathcal U_s$ for which both expectations are finite.
This condition is also necessary for $s=1,2$.

Our primary focus in this paper is on the moment and trigonometric moment characterizations of the convex-type orders ($\sicx$).
However, due to the duality relation that $\xi \le_{s\text{-icv}} \eta \iff -\eta \sicx -\xi$, our results can be naturally extended to the concave-type counterparts.%

\subsection{Hankel Matrices and the Moment Problems}
In this subsection, we introduce the necessary notations and definitions related to Hankel matrices and classical moment problems.
For any integer $n \ge 0$, the \textbf{standard Hankel matrix operator} $H_n$ and the \textbf{shifted Hankel matrix operator} $H_n^{(1)}$ are defined as linear maps from the space of infinite real sequences $\mathbb{R}^{\mathbb{N}_0}$ to the space of $(n+1) \times (n+1)$ real matrices $\mathbb{R}^{(n+1) \times (n+1)}$.
For a real sequence $\mathbf{c} = \{c_k\}_{k = 0}^{\infty}$, their images are given by
\begin{equation*}
    H_n(\mathbf{c}) = \begin{pmatrix}
        c_0 & c_1 & \cdots & c_n \\
        c_1 & c_2 & \cdots & c_{n+1} \\
        \vdots & \vdots & \ddots & \vdots \\
        c_n & c_{n+1} & \cdots & c_{2n}
    \end{pmatrix} \quad \text{and} \quad
    H_n^{(1)}(\mathbf{c}) = \begin{pmatrix}
        c_1 & c_2 & \cdots & c_{n+1} \\
        c_2 & c_3 & \cdots & c_{n+2} \\
        \vdots & \vdots & \ddots & \vdots \\
        c_{n+1} & c_{n+2} & \cdots & c_{2n+1}
    \end{pmatrix}.
\end{equation*}
For a fixed truncation order $n \ge 1$ and each interval $I \in \{[0, 1], [0, \infty), \mathbb{R}\}$, we define the finite set of Hankel matrix operators $\mathcal{H}_n^I$ as
\begin{equation}\label{eq:def_HnI}
    \mathcal{H}_n^I =
    \begin{cases}
        \{ H_n^{(1)}, H_n \circ \Delta \}, & \text{if } I = [0, 1], \\
        \{ H_n, H_n^{(1)} \}, & \text{if } I = [0, \infty), \\
        \{ H_n \}, & \text{if } I = \mathbb{R},
    \end{cases}
\end{equation}
where $\Delta: \mathbb{R}^{\mathbb{N}_0} \to \mathbb{R}^{\mathbb{N}_0}$ is the (backward) linear difference operator defined by $\Delta(\mathbf{c}) = {\{c_k - c_{k+1}\}}_{k=0}^\infty$.
The full set of operators $\mathcal{H}^I$ for a given interval $I$ is defined as the union $\mathcal{H}^I = \bigcup_{n=0}^{\infty} \mathcal{H}_n^I$.
Accordingly, for a given sequence $\mathbf{c} \in \mathbb{R}^{\mathbb{N}_0}$, the sets of Hankel matrices $\mathcal{H}_n^I(\mathbf{c})$ and $\mathcal{H}^I(\mathbf{c})$ are defined as the images of $\mathbf{c}$ under the operators in $\mathcal{H}_n^I$ and $\mathcal{H}^I$, respectively:
\begin{equation}\label{eq:H_set_def}
    \mathcal{H}_n^I(\mathbf{c}) = \{ M(\mathbf{c}) : M \in \mathcal{H}_n^I \} \quad \text{and} \quad \mathcal{H}^I(\mathbf{c}) = \{ M(\mathbf{c}) : M \in \mathcal{H}^I \}.
\end{equation}

We say that $\mathbf{c}={\{c_k\}}_{k = 0}^\infty$ is the moment sequence of a (signed) measure $\rho$ supported on $I$ if $c_k = \int_I t^k \, \diff \rho(t)$ for all $k \ge 0$.
Using these notations, the classical moment theorems can be succinctly stated as follows.
See~\cite{schmudgen2017moment} for details.
\begin{theorem}[Classical Moment Theorems]\label{thm:classical_moment_theorems}
    Let $I$ be one of $[0,1]$, $[0,\infty)$, or $\R$ (we call them the Hausdorff, Stieltjes, and Hamburger cases, respectively).
    Then, for a sequence $\mathbf{c} = {\{c_k\}}_{k\in \mathbb{N}_0}$, there exists a nonnegative measure $\rho$ on $I$ whose moments are given by $\mathbf{c}$ if and only if every matrix in the set $\mathcal{H}^I(\mathbf{c})$ is positive semidefinite.
\end{theorem}

For unbounded supports (Stieltjes and Hamburger cases), the positive semidefiniteness of Hankel matrices guarantees the existence of a corresponding nonnegative measure, but not necessarily its uniqueness.
A moment sequence is said to be \textit{determinate} if it corresponds to a unique measure.
A classical sufficient condition for determinacy is \textit{Carleman condition}, which requires that the moments do not grow too rapidly (or equivalently, that the distribution does not have an excessively heavy tail).
Specifically,
\begin{itemize}
    \item for the Hamburger problem, the moment sequence is determinate if $\sum_{k=1}^\infty c_{2k}^{-\frac{1}{2k}} = \infty$;
    \item for the Stieltjes problem, the moment sequence is determinate if $\sum_{k=1}^\infty c_{k}^{-\frac{1}{2k}} = \infty$.
\end{itemize}
For the Hausdorff problem (support on $[0, 1]$), the moment sequence is always determinate due to the compactness of the support.

\subsection{Toeplitz Matrices and the Trigonometric Moment Problem}

This subsection introduces the necessary notations and definitions related to Toeplitz matrices and the trigonometric moment problem.
For any integer $n \geq 0$, the \textbf{Toeplitz matrix operator} $G_n$ is defined as a linear map from the space of infinite complex sequences $\mathbb{C}^\Z$ to the space of $(n+1) \times (n+1)$ complex matrices $\mathbb{C}^{(n+1) \times (n+1)}$.
For a complex sequence $\mathbf{d} = \{d_k\}_{k \in \Z}$ with $d_{-k} = \overline{d_k}$ for all $k \in \Z$, the image is given by
\[
    G_n(\mathbf{d}) = \begin{pmatrix}
        d_0 & d_{-1} & \cdots & d_{-n} \\
        d_1 & d_0 & \cdots & d_{-(n - 1)} \\
        \vdots & \vdots & \ddots & \vdots \\
        d_n & d_{n-1} & \cdots & d_{0}
    \end{pmatrix},
\]
and the set of all such Toeplitz matrices is denoted by $\mathcal{G}(\mathbf{d}) = \{ G_n(\mathbf{d}) : n \ge 0 \}$.

We say that $\mathbf{d}={\{d_k\}}_{k \in \Z}$ is the trigonometric moment sequence of a (signed) measure $\rho$ supported on $I$ if $d_k = \int_I \exp(\mathrm{i}kt) \diff \rho(t)$ for all $k \in \Z$, where $I=(0,2\pi]$.
Using these notations, the classical moment theorems can be stated as follows.
See Theorem 11.3 of \cite{schmudgen2017moment} for details.
\begin{theorem}[Carath\'eodory--Toeplitz Theorem]\label{thm:caratheodory_toeplitz}
    For a complex sequence $\mathbf{d} = \{d_k\}_{k \in \mathbb{Z}}$ with $d_{-k} = \overline{d_k}$ for all $k \in \mathbb{Z}$, there exists a nonnegative measure $\rho$ on $I=(0, 2\pi]$ whose trigonometric moments are given by $\mathbf{d}$ if and only if every matrix in the set $\mathcal{G}(\mathbf{d})$ is positive semidefinite.
\end{theorem}
A trigonometric moment sequence is always determinate owing to the compactness of the support.

\section{Moment Characterizations of Stochastic Orders}\label{sec:moment_char}

In this section, we establish the theoretical foundation of our testing framework.
Section \ref{secsub:main_charac} presents the necessary and sufficient conditions for the $s$-increasing convex order in terms of Hankel and Toeplitz matrices.
Then in Section \ref{secsub:intuition}, we explain the intuition behind these algebraic conditions, and in Section \ref{secsub:violation}, we show how violations of these matrix conditions explicitly translate into violations of expected utility inequalities.
Section \ref{sec:gaussian_weighting} extends our results to heavy-tailed distributions where the moment problems are indeterminate or the higher moments do not exist. Finally, in Section \ref{secsub:extension} we demonstrate that these characterizations can be extended to a unified framework applicable to a much broader class of general stochastic orders.

\subsection{Main Characterization Theorems for the \texorpdfstring{$s$}{s}-Increasing Convex Order}\label{secsub:main_charac}

Below, we first introduce two families of normalized moment difference sequences.
For any integer $s \ge 1$, we define the \textbf{$s$-th order normalized moment difference sequence} $\boldsymbol{\delta}^{(s)} = {\{\delta_k^{(s)}\}}_{k=0}^\infty$ as
\begin{equation}
    \label{eq:s_seq_def}
    \delta_k^{(s)} := \frac{\nu_{k+s} - \mu_{k+s}}{(k+s)!/ k!} \quad \text{for } k \ge 0
\end{equation}
and the \textbf{$s$-th order normalized trigonometric moment difference sequence} $\boldsymbol{\gamma}^{(s)} = {\{\gamma_k^{(s)}\}}_{k=-\infty}^\infty$ as
\begin{equation}\label{eq:trig_diff_sequence}
    \gamma_k^{(s)} := \begin{cases}
        \delta_0^{(s)} & \text{if } k = 0, \\
        \frac{\nu_k^\triangle - \mu_k^\triangle}{(\mathrm{i}k)^s} - \sum_{j = 1}^{s - 1} \frac{\nu_j - \mu_j}{j!(\mathrm{i}k)^{s - j}}& \text{if } k \neq 0. \\
    \end{cases}
\end{equation}
With these definitions, we can state our main results on the moment and trigonometric moment characterizations of the $s$-increasing convex order.
\begin{theorem}[Moment Characterization of $\sicx$]\label{thm:st_unified}
    Suppose that $\xi$ and $\eta$ have finite absolute moments of all orders and that one of the following conditions holds:
    \begin{enumerate}
        \item[(i)] $I=[0,1]$;
        \item[(ii)] $I=[0,+\infty)$ and
        \begin{equation}\label{eq:joint_carleman_stieltjes}
            \sum_{n=1}^{\infty}
            \left(\E[\xi^{n+s}]+\E[\eta^{n+s}]\right)^{-1/(2n)}=\infty;
        \end{equation}
        \item[(iii)] $I=\R$, $\mu_j=\nu_j$ for all $j\in\{1,\ldots,s-1\}$, and
        \begin{equation}\label{eq:joint_carleman_hamburger}
            \sum_{n=1}^{\infty}
            \left(\E[|\xi|^{2n+s}]+\E[|\eta|^{2n+s}]\right)^{-1/(2n)}=\infty.
        \end{equation}
    \end{enumerate}
    Then $\xi \sicx \eta$ if and only if every matrix in the set $\mathcal{H}^I(\boldsymbol{\delta}^{(s)})$ is positive semidefinite.
\end{theorem}
\begin{theorem}[Trigonometric Moment Characterization of $\sicx$]\label{thm:trig_moment_charac}
    Assume that $I = (0, 2\pi]$.
    Then $\xi \sicx \eta$ if and only if every matrix in $\mathcal{G}(\boldsymbol{\gamma}^{(s)})$ is positive semidefinite.
\end{theorem}

\begin{remark}[\emph{Resolving the Additional Lower Moment Constraints in the Hamburger Case}]
	\label{rem:hamburger_lower_moment_constraints_0}
	In the Hamburger case, Theorem~\ref{thm:st_unified} requires an  additional matching condition on the first $s-1$ moments, which may fail to hold in practice. In fact, under this additional condition, the Hamburger part of Theorem~\ref{thm:st_unified}  characterizes the $s$-convex order $\le_{s\text{-cx}}$.
	This additional condition is essential and cannot be removed in general; see Remark \ref{rem:hamburger_lower_moment_constraints}.
	In Section \ref{sec:gaussian_weighting}, we propose a Gaussian weighting approach to removing this additional condition by constructing a different moment difference sequence.
	For the important special case $s=2$, alternatively, we show that an increasing-convex comparison with unequal first moments can be reduced to a convex-order comparison after left truncating the smaller-mean variable at the unique point $t^*$ satisfying $\E[\max\{\xi,t^*\}]=\E[\eta]$; see Appendix~\ref{sec:appendix_lower_moment_constraints} for the details of this truncation reduction.
\end{remark}

\subsection{The Intuition and the Underlying Measures}\label{secsub:intuition}
The algebraic characterizations established in Theorems \ref{thm:st_unified} and \ref{thm:trig_moment_charac} are based on a core intuition: $\xi \sicx \eta$ if and only if $\phi_s(t) \ge 0$ for all $t \in I$, where \begin{equation}
	\phi_s(t) := \frac{1}{(s-1)!}\Bigl(\E[{((\eta-t)}_+)^{\,s-1}]-\E[{((\xi-t)}_+)^{\,s-1}]\Bigr)  \quad \text{for $s \ge 1$ and $t\in I$}.
	\label{eq:phi_s_def}
\end{equation}
If we regard $\phi_s(t)$ as the density of a signed measure on $I$, then under some mild conditions, the non-negativity of $\phi_s(t)$ is equivalent to the positive semidefiniteness of the corresponding Hankel or Toeplitz matrices. Indeed, the moment and trigonometric moment sequences associated with these Hankel or Toeplitz matrices are exactly the sequences $\boldsymbol{\delta}^{(s)}$ and $\boldsymbol{\gamma}^{(s)}$ defined in \eqref{eq:s_seq_def} and \eqref{eq:trig_diff_sequence}, respectively:
\begin{align}
	\delta_k^{(s)} &= \int_I t^k \phi_s(t) \diff t  \quad \text{for any integer $k \ge 0$},
	\label{eq:phi_s_repre}\\
	\gamma_k^{(s)} &= \int_0^{2\pi} \exp(\textrm{i}kt) \phi_s(t) \diff t  \quad \text{for any } k \in \Z.
	\label{eq:trig_moment_phi_s}
\end{align}
See Section~\ref{sec:prob_rep} of the Supplemental Material for the detailed proofs of \eqref{eq:phi_s_repre} and \eqref{eq:trig_moment_phi_s}.

The positive semidefiniteness of the associated Hankel or Toeplitz matrices is necessary for the stochastic order to hold.
This necessity does not rely on the determinacy of the moment sequence.
Even when only a finite number of moments exist, for instance up to order $2n+s$, the integral representation~\eqref{eq:phi_s_repre} remains valid for the truncated sequence ${\{\delta_k^{(s)}\}}_{k=0}^{2n}$.
Consequently, the Hankel matrices in $\mathcal{H}_n(\boldsymbol{\delta}^{(s)})$ are guaranteed to be positive semidefinite, provided that the $\sicx$ order holds and the requisite moments are well-defined.

Conversely, the sufficiency requires the relevant uniqueness property for the signed measure with density $\phi_s$.
The compact-support condition or the jointly shifted Carleman condition in Theorem~\ref{thm:st_unified} ensures this uniqueness via the signed-measure argument in Lemma~\ref{lem:signed_measure_uniqueness} of the Appendix.
For the trigonometric characterization, no additional condition is needed because the full sequence of Fourier coefficients uniquely determines any finite signed measure on the circle; see Lemma~\ref{lem:trigonometric_signed_measure_uniqueness} of the Appendix.

\begin{remark}[\emph{Lower Moment Constraints in the Hamburger Case}]
\label{rem:hamburger_lower_moment_constraints}
The additional matching condition on the first $s-1$ moments in the Hamburger case of Theorem~\ref{thm:st_unified} is essential.
If these lower moments do not match, the function $\phi_s$ in \eqref{eq:phi_s_def} has a nonzero polynomial component as $t\to -\infty$ and hence fails to define a finite signed measure on $\R$; see Proposition~\ref{prop:hamburger_phi_integrability}.
Consequently, the Hankel positive semidefiniteness is no longer a necessary condition for the stochastic order on the real line.
\end{remark}

\subsection{Constructing Violating Polynomials from Violating Hankel Matrices}\label{secsub:violation}

A notable theoretical advantage of our moment-based framework is its constructive nature when the stochastic order is violated.
Specifically, if the positive semidefiniteness condition of the Hankel matrices fails in the Hausdorff or Stieltjes cases, this implies the existence of an explicit test function that contradicts the stochastic order.
The following proposition details the explicit construction of such polynomial test functions.

\pagebreak[2]
\begin{proposition}[Constructing Polynomial Test Functions Contradicting the Stochastic Order When the Hankel Positive Semi-definiteness Fails]\leavevmode\label{prop:violation_unified}%
Let $s$ be a positive integer. Assume that one of the conditions (i) or (ii) in Theorem~\ref{thm:st_unified} holds, but the Hankel positive semidefiniteness condition is violated.
That is, there exist an operator $M\in\mathcal H_n^I$ and a vector $\mathbf a=(a_0,\ldots,a_n)^\top\in\R^{n+1}$ such that $\mathbf a^\top M(\boldsymbol\delta^{(s)})\mathbf a<0$.
Then the polynomial test function $u_s:I\to\R$ given by
\begin{equation}\label{eq:violating_polynomial}
    u_s(t)=\frac{1}{(s-1)!}\int_0^t (t-z)^{s-1}w_M(z)p_{\mathbf a}(z)^2\diff z,
    \qquad t\in I,
\end{equation}
belongs to $\mathcal U_s$ and satisfies $\E[u_s(\xi)]>\E[u_s(\eta)]$, contradicting $\xi\sicx\eta$.
Here $p_{\mathbf a}:I\to\R$ and $w_M:I\to[0,\infty)$ are defined by
\begin{equation}\label{eq:wM_def}
    p_{\mathbf a}(z)=\sum_{i=0}^n a_i z^i,\qquad
    w_M(z)=\begin{cases}
        1,   & M=H_n,\\
        z,   & M=H_n^{(1)},\\
        1-z, & M=H_n\circ\Delta.
    \end{cases}
\end{equation}
\end{proposition}

A similar construction can be established for the trigonometric moment characterization in Theorem~\ref{thm:trig_moment_charac}, where the violating test function takes the form of a trigonometric polynomial. We omit the details for brevity.

\subsection{Extension to Heavy-Tailed Distributions via Gaussian Weighting}\label{sec:gaussian_weighting}

When $I \in \{\Rp, \R\}$, the moment characterizations established in Theorem~\ref{thm:st_unified} rely on not only the existence of all moments but also the stronger jointly shifted Carleman conditions.
When these conditions fail (i.e., when the jointly shifted Carleman conditions fail or even when higher-order moments do not exist), we propose a Gaussian weighting approach to characterizing stochastic orders.

Specifically, let $w(t) := \frac{1}{\sqrt{2\pi}} e^{-t^2/2}$ be the standard Gaussian density.
For any $I \in \{\Rp, \R\}$, since $w(t) > 0$ for all $t \in I$, the stochastic order condition $\phi_s(t) \ge 0$ on $I$ is equivalent to the nonnegativity of the weighted function $\phi_{s,\wt}(t) := w(t)\,\phi_s(t)$ on $I$.
If the first $s-1$ moments of $\xi$ and $\eta$ exist, $|\phi_s(t)|$ is bounded by a constant multiple of $(1+|t|)^{s-1}$.
The Gaussian factor therefore makes all absolute moments of the signed measure with density $\phi_{s,\wt}(t)$ finite and ensures that its total-variation moments satisfy the Carleman condition.
Consequently, the signed-measure uniqueness argument of Lemma~\ref{lem:signed_measure_uniqueness} applies on $I$.

In Section \ref{sec:gaussian_weighted_moment_characterization_hamburger} of the Supplemental Material, we show that the moment sequence $\boldsymbol{\delta}_{\wt}^{(s)} = \{\delta_{k,\wt}^{(s)}\}_{k=0}^{\infty}$ of this signed measure $\phi_{s,\wt}(t)$, $\delta_{k,\wt}^{(s)} := \int_{I} t^{k}\,\phi_{s,\wt}(t)\,\diff t$, is given by
\begin{equation}\label{eq:delta_wt}
    \delta_{k,\wt}^{(s)} = \begin{cases}
        \E[g_k(\eta)] - \E[g_k(\xi)] &\text{if } I = \R, \\[2pt]
        \E[g_k^+(\eta)] - \E[g_k^+(\xi)] &\text{if }  I = \Rp,
    \end{cases}
\end{equation}
where $g_k(y) := \frac{1}{(s-1)!} \sum_{j=0}^{s-1} \binom{s-1}{j} (-1)^{j} y^{s-1-j} J_{k+j}(y)$,
$J_m(y) := \int_{-\infty}^{y} t^{m} w(t)\,\diff t$,
and $g_k^+$ and $J_m^+$ are defined analogously with the lower integration limits replaced by $0$.

This leads to the following extension of Theorem~\ref{thm:st_unified}.

\begin{theorem}[Gaussian-Weighted Moment Characterization]\label{thm:gaussian_weighted}
    Suppose that $\xi$ and $\eta$ are random variables supported on $I \in \{\Rp, \R\}$ and that the first $s-1$ moments of both $\xi$ and $\eta$ exist.
    Then $\xi \sicx \eta$ if and only if every matrix in $\mathcal{H}^{I}(\boldsymbol{\delta}_{\wt}^{(s)})$ is positive semidefinite.
\end{theorem}

More generally, any strictly positive weight function that ensures the relevant Carleman condition for the total variation of the weighted signed measure can be used in this framework, such as $e^{-t}$ on $[0, \infty)$.
See Section~\ref{sec:exponentially_weighted_moment_characterization} in the Supplemental Material for a detailed discussion of this generalization.

\subsection{A Unified Framework for General Stochastic Orders}\label{secsub:extension}

Apart from the $s$-increasing convex order, many other important stochastic orders have been widely applied across economics, finance, actuarial science, and other fields.
For example, the Laplace transform order (also known as infinite-order stochastic dominance) has a decision-theoretic interpretation through preferences represented by classes of CARA utility functions, with applications in finance, risk, and insurance (\citealp{knight2008testing}; \citealp{bhattacharyya2021tests}).
The Lorenz order is a fundamental tool for comparing income distributions and assessing economic inequality (\citealp{beach1983distribution}; \citealp{barrett2014consistent}).
The hazard-rate and mean-residual-life (MRL) orders provide complementary comparisons of lifetime distributions and mortality;
the hazard-rate order compares mortality intensity conditional on survival to each age, whereas the MRL order compares expected remaining lifetime conditional on reaching each age \citep{shaked2007stochastic}.
The excess wealth order is applied to compare the tail variabilities and expected shortfalls of risks robustly, and to evaluate the variability of distorted distributions (\citealp{sordo2009comparing};  \citealp{sordo2011stochastic}; \citealp{sordo2018stochastic}).

The moment-based approach developed in this paper can be extended to derive characterizations for this broader class of stochastic orders in a unified manner.
Fundamentally, our methodology applies to any stochastic order $\le_*$ that can be equivalently characterized by the pointwise nonnegativity of a specific function $\phi_*(t) \equiv \phi_*(t; F_\xi, F_\eta) \ge 0$ over its intrinsic parameter domain.
For example, the Laplace transform order $\le_{\LT}$ can be characterized by the nonnegativity of the function $\phi_{\LT}(t) = e^{-t}[\E[e^{-t\xi}] - \E[e^{-t\eta}]]$ for all $t\in[0,\infty)$, irrespective of the support of $\xi$ and $\eta$.
Regarding $\phi_{\LT}(t)$ as the density of a signed measure, the corresponding moment sequence $\delta_k^{\LT} = \int_0^\infty t^k \phi_{\LT}(t) \diff t$ can be represented as a difference of expectations of certain functions of $\xi$ and $\eta$.
Thus, the problem of characterizing the Laplace transform order is transformed into verifying the positive semidefiniteness of the corresponding Hankel matrices.

Viewed through this unified lens, our approach naturally encompasses the stochastic orders mentioned above, as well as many other important stochastic orders such as the star-shaped order and the harmonic mean residual life order.
The sequences $\boldsymbol{\delta}^*$ and $\boldsymbol{\gamma}^*$ for these orders are summarized in Table~\ref{tab:delta_gamma_final_fixed}.
Detailed derivations of these sequences and their corresponding functions $\phi_*(t)$  are provided in Section~\ref{sec:other_orders} of the Supplemental Material.

For the moment characterizations in Theorem~\ref{thm:general_stochastic_orders}, let $J_*$ denote the intrinsic parameter domain of $\phi_*$, where
\[
J_*:=
\begin{cases}
	I & \text{if  $*\in\{\mathrm{ss},\mathrm{hr},\mathrm{mrl},\mathrm{hmrl}\}$ and
	$I\in\{[0,1],[0,\infty)\}$},\\
	[0,\infty) & \text{if $*=\mathrm{LT}$},\\
	[0,1] & \text{if $*\in\{\mathrm{ew},\mathrm{Lor}\}$},
\end{cases}
\]
and, in the first case, $I$ is a common support domain of $\xi$ and $\eta$.

The generalized moment and trigonometric moment characterizations are given in the following Theorem \ref{thm:general_stochastic_orders}.

\pagebreak[2]
\begin{theorem}[Unified Moment Characterizations of Seven Other Stochastic Orders]\leavevmode\label{thm:general_stochastic_orders}%
	Suppose that $\xi$ and $\eta$ are nonnegative random variables. For the star-shaped order, assume additionally that $\xi$ and $\eta$ have finite moments of all orders; for the hazard rate order, assume additionally that $\xi$ and $\eta$ are independent, absolutely continuous random variables with finite moments of all orders and with densities continuous on $[0,\infty)$; for the mean residual life order, assume additionally that $\xi$ and $\eta$ are independent random variables with finite moments of all orders; for the harmonic mean residual life order, assume additionally that $\xi$ and $\eta$ have finite moments of all orders with $\E[\xi]>0$ and $\E[\eta]>0$; for the excess wealth order, assume additionally that $\xi$ and $\eta$ have finite means; for the Lorenz order, assume additionally that $\xi$ and $\eta$ have finite, positive means.

	Furthermore, for the star-shaped, mean residual life, and harmonic mean residual life orders, assume that condition~\eqref{eq:joint_carleman_stieltjes} holds with $s=2$;
	for the hazard rate order, assume that $\xi$ and $\eta$ are absolutely continuous and that at least one of them satisfies the Stieltjes--Carleman condition.
    Then the following statements hold:

    \noindent(a) For $*\in\{\mathrm{ss},\mathrm{hr},\mathrm{LT},\mathrm{mrl},\mathrm{hmrl},\mathrm{ew},\mathrm{Lor}\}$, $\xi\leq_*\eta$ if and only if every matrix in $\mathcal H^{J_*}(\boldsymbol\delta^*)$ is positive semidefinite.

    \noindent(b) For $*\in\{\mathrm{ss},\mathrm{hr},\mathrm{mrl},\mathrm{hmrl}\}$, if $\xi$ and $\eta$ are supported on $(0,2\pi]$, then $\xi\leq_*\eta$ if and only if every matrix in $\mathcal G(\boldsymbol\gamma^*)$ is positive semidefinite.
\end{theorem}

\begin{table}[!htbp]
    \centering
    \small
    \caption{Normalized Difference Sequences for Seven Further Stochastic Orders}
    \label{tab:delta_gamma_final_fixed}
    \setlength{\abovetopsep}{1pt}
    \setlength{\tabcolsep}{2.5pt}
    \newcommand{\seqrow}{\rule[-11.75pt]{0pt}{29pt}}
    \begin{tabular*}{\linewidth}{@{\extracolsep{\fill}}lcc@{}}
    \toprule
    \textbf{Stochastic order} & $\delta_k^*,\quad k=0,1,\ldots$ & $\gamma_k^*,\quad k\in\Z\setminus\{0\}$ \\
    \midrule
    \seqrow Star-shaped
        & $\dfrac{\nu_{k+2}-\mu_{k+2}}{k+1}$
        & $\E[\eta\,d_k(\eta)-\xi\,d_k(\xi)]$ \\
    \seqrow\makecell[l]{Hazard rate\\[-1pt]\footnotesize(uniform stochastic order)}
        & $\E[W^k\sgn(\eta-\xi)]$
        & $\E[e^{\mathrm{i}kW}\sgn(\eta-\xi)]$ \\
    \seqrow Mean residual life (MRL)
        & $\dfrac{\E[(\eta-\xi)W^{k+1}]}{k+1}$
        & $\E[(\eta-\xi)d_k(W)]$ \\
    \seqrow Harmonic MRL
        & $\dfrac{\nu_{k+2}/\nu_1-\mu_{k+2}/\mu_1}{(k+1)(k+2)}$
        & $\dfrac{\mu_k^\triangle-1}{k^2\mu_1}-\dfrac{\nu_k^\triangle-1}{k^2\nu_1}$ \\
    \midrule
    \seqrow\makecell[l]{Laplace transform\\[-1pt]\footnotesize(infinite-order stochastic dominance)}
        & $k!\,\E[(1+\xi)^{-(k+1)}-(1+\eta)^{-(k+1)}]$ & --- \\
    \seqrow Excess wealth
        & $\dfrac{\E[\eta_{(k+2)}-\eta_{(k+1)}+\xi_{(k+1)}-\xi_{(k+2)}]}{k+1}$ & --- \\
    \seqrow Lorenz
        & $\dfrac{\E[\eta_{(k+2)}]/\nu_1-\E[\xi_{(k+2)}]/\mu_1}{(k+1)(k+2)}$ & --- \\
    \bottomrule
    \end{tabular*}\par
    \noindent\begin{minipage}{\linewidth}
        \footnotesize
        \setlength{\parindent}{0pt}
        \setlength{\parskip}{0pt}
        \setlength{\parfillskip}{0pt plus .5em}
        \textit{Notes.} In rows 1--4, $\gamma_0^*=\delta_0^*$ and $d_k(t)=(e^{\mathrm{i}kt}-1)/(\mathrm{i}k)$ for $k\ne0$. Rows 5--7 give only $\delta_k^*$.
        For independent $\xi,\eta$, define $W=\min(\xi,\eta)$. We use $\sgn(x)=\I{x>0}-\I{x<0}$. $X_{(n)}$ is the maximum of $n$ i.i.d.\ copies of $X$.
    \end{minipage}
\end{table}

\begin{remark}[Order Induced by Monotone Additive Statistics]
Recently, \citet{mu2024monotone} introduced the class of \emph{monotone additive statistics} (MAS) to characterize statistics that are monotone with respect to first-order stochastic dominance and additive over independent random variables.\footnote{Formally, a statistic is a distribution-based mapping $\Phi: L^\infty \to \mathbb{R}$ satisfying $\Phi(c) = c$ for any constant $c$. It is a MAS if it satisfies (i) Monotonicity: $\Phi(\xi) \leq \Phi(\eta)$ whenever $\xi \st \eta$; and (ii) Additivity: $\Phi(\xi + \eta) = \Phi(\xi) + \Phi(\eta)$ for any independent random variables $\xi$ and $\eta$.}
Crucially, they show that MAS provide a preference representation for decision makers whose choices remain consistent after independent risks are combined.
More precisely, consider a
preference relation $\succeq$.
If $\eta_1 \succeq \xi_1$ and $\eta_2 \succeq \xi_2$ imply that $\xi_1+\xi_2$ does not strictly dominate $\eta_1+\eta_2$ in first-order stochastic dominance for any independent random variables $\xi_1,\xi_2,\eta_1,\eta_2$, then under mild regularity conditions, there exists a MAS $\Phi$ such that $\eta \succeq \xi$ if and only if $\Phi(\eta)\geq \Phi(\xi)$.

This framework naturally induces a novel stochastic order. For bounded random variables $\xi$ and $\eta$ supported on $[0,1]$, we define the \emph{MAS order} as follows: $\xi \leq_{\mathrm{MAS}} \eta \Longleftrightarrow \Phi(\xi) \leq \Phi(\eta)$ for all MAS $\Phi$.
Economically, $\xi \leq_{\mathrm{MAS}} \eta$ implies that $\eta$ is universally preferred to $\xi$ by all agents whose preferences are robust against dominated combined choices.

By the representation theorem of \citet{mu2024monotone}, this order is mathematically tantamount to a bilateral Laplace-transform dominance: $\frac{1}{a}\log [\E(e^{a\xi})] \leq \frac{1}{a}\log [\E(e^{a\eta})]$ for all $a \neq 0$.
For random variables supported on $[0,1]$, this requirement can be equivalently decoupled into $\xi \leq_{\LT} \eta$ and $1-\eta \leq_{\LT} 1-\xi$. Consequently, the methodological results developed in this section directly provide a moment-based characterization for $\leq_{\mathrm{MAS}}$, which can be operationalized by imposing the Laplace-transform-order moment conditions simultaneously on the pair $(\xi,\eta)$ and its reflection $(1-\eta,1-\xi)$.
\end{remark}

\section{Moment-Based Nonparametric Testing for Stochastic Orders}
\label{sec:general_test}

The moment and trigonometric moment characterizations established in Theorems~\ref{thm:st_unified}--\ref{thm:general_stochastic_orders} provide a theoretical basis for characterizing stochastic orders via infinite matrix sequences.
For practical testing involving finite samples, these conditions translate into statistical tests based on the spectral properties of the empirical counterparts of the matrices in $\mathcal{H}^I(\boldsymbol{\delta}^{(s)})$ or $\mathcal{G}(\boldsymbol{\gamma}^{(s)})$.
In this section, we develop a moment-based nonparametric testing framework for the $s$-increasing convex order $\sicx$ by drawing on Theorem~\ref{thm:st_unified}.
The testing built upon the trigonometric moment characterizations in Theorem~\ref{thm:trig_moment_charac} and that for general stochastic orders based on Theorem~\ref{thm:general_stochastic_orders} can be developed analogously; we omit the details for brevity.

\subsection{Test Statistics Construction}

Let $\mathcal{X} = {\{X_i\}}_{i=1}^{N_1}$ and $\mathcal{Y} = {\{Y_j\}}_{j=1}^{N_2}$ be two independent samples, where $X_1,\cdots,X_{N_1}$ are i.i.d. copies of $\xi$ and $Y_1,\ldots,Y_{N_2}$ are i.i.d. copies of $\eta$. Assume that as $N\to\infty$, $\frac{N_1}{N}\to \ell$ for some $\ell\in(0,1)$, where $N = N_1 + N_2$.

We aim to test the null hypothesis $\mathrm{H}_0: \xi \sicx \eta$ against the alternative $\mathrm{H}_1: \xi \not\sicx \eta$.
Under the regularity conditions of Theorem~\ref{thm:st_unified},
$\mathrm{H}_0$ holds if and only if all Hankel matrices in $\mathcal{H}^I(\boldsymbol{\delta}^{(s)})$ are positive semidefinite.
Fix a truncation order $n\geq1$. By \eqref{eq:def_HnI}, the matrices in $\mathcal H_n^I(\boldsymbol\delta^{(s)})$ involve only $\delta_0^{(s)},\ldots,\delta_m^{(s)}$, where $m=2n$ for $I=\R$ and $m=2n+1$ otherwise.
For this $n$, we therefore identify $\boldsymbol\delta^{(s)}$ with the column vector $(\delta_k^{(s)})_{k=0}^m$ of its first $m+1$ entries.
We define the population parameter $T_{n,I}^{(s)}$ by
\begin{equation}\label{eq:pop_stat}
	T_{n, I}^{(s)} := \min_{M \in \mathcal{H}_n^I} \lambda_{\min}(M(\boldsymbol{\delta}^{(s)})).
\end{equation}
Under the null hypothesis $\mathrm{H}_0$, it follows from Theorem~\ref{thm:st_unified} that $T_{n, I}^{(s)} \ge 0$ for all $n$.
Conversely, a violation of the stochastic order implies that $T_{n, I}^{(s)} < 0$ for all sufficiently large $n$, because a Hankel matrix violating positive semidefiniteness appears as a principal submatrix of higher-order matrices of the same form.\footnote{Alternatively, one can define $T_{n, I}^{(s)}$ as the sum of all negative eigenvalues or the sum of squares of the negative eigenvalues over the matrices in $\mathcal{H}_n^I(\boldsymbol{\delta}^{(s)})$.
	Either choice yields a parallel testing procedure, and the asymptotic properties of the resulting test statistics can be derived analogously.}

For any integer $n\geq 1$, we introduce the population-level condition $\mathrm{H}_{1,n}:  T_{n, I}^{(s)} < 0$. Then under the alternative hypothesis $\mathrm{H}_{1}$, $\mathrm{H}_{1,n}$ holds for all sufficiently large $n$. Conversely, if there exists $n_0$ such that $\mathrm{H}_{1,n_0}$ holds, then $\mathrm{H}_{1}$ holds. 
In the remainder, we fix the truncation order $n$ and test the null hypothesis $\mathrm{H}_0$ against the population-level condition $\mathrm{H}_{1,n}$, which serves as a surrogate for the alternative hypothesis \(\mathrm{H}_1\).

In practice, the population moments are unknown and must be estimated from samples.
Denote the empirical moments by $\hat{\mu}_k = \frac{1}{N_1} \sum_{i=1}^{N_1} X_i^k$ and $\hat{\nu}_k = \frac{1}{N_2} \sum_{j=1}^{N_2} Y_j^k$ for $k=0,\ldots,m+s$.
Substituting these empirical moments into~\eqref{eq:s_seq_def}, we obtain $\hat{\delta}_k^{(s)} = \frac{\hat{\nu}_{k+s} - \hat{\mu}_{k+s}}{(k+s)!/k!}$ for $k=0,\ldots,m$.
Replacing $\boldsymbol\delta^{(s)}$ in~\eqref{eq:pop_stat} with its empirical counterpart $\hat{\boldsymbol\delta}^{(s)}=(\hat\delta_k^{(s)})_{k=0}^m$ gives the empirical test statistic
\begin{equation}\label{eq:emp_stat}
\hat T_{n,I,N}^{(s)} := \min_{M \in \mathcal{H}_n^I} \lambda_{\min}(M(\hat{\boldsymbol{\delta}}^{(s)})).
\end{equation}
A statistically significant negative value of $\hat T_{n,I,N}^{(s)}$ provides evidence against $\mathrm{H}_0$.

In the remainder of this section, we assume that the support interval $I$, the order of stochastic dominance $s$, and the truncation order $n$ are fixed.
To simplify notation, we write $\boldsymbol\delta$, $\hat{\boldsymbol\delta}$, $T$ and $\hat T_N$ for $\boldsymbol\delta^{(s)}$, $\hat{\boldsymbol\delta}^{(s)}$, $T_{n,I}^{(s)}$ and $\hat T_{n,I,N}^{(s)}$, respectively.

\subsection{Testing Methods}

We propose two moment-based nonparametric methods for testing stochastic orders. Method~1 uses a pooled permutation procedure (PPP), and Method~2 uses cross-fitted eigen-projection (CFEP). Theorem~\ref{prop:method3_asy} establishes the asymptotic properties of both methods.

\par\addvspace{\medskipamount}
\noindent \textbf{Method 1} (\textit{Pooled Permutation Procedure, PPP})
\begin{description}[
	leftmargin=4em,
	labelindent=2em,
	labelsep=0.5em,
	font=\normalfont
	]
	\item[Step 1.] Compute the test statistic $\hat T_N$ from the original samples $(\mathcal{X}, \mathcal{Y})$.

	\item[Step 2.] Pool the observations into $\mathcal Z=(X_1,\ldots,X_{N_1},Y_1,\ldots,Y_{N_2})$. For each replication $b=1,\ldots,B$, proceed as follows.
	\begin{enumerate}[label=(\alph*), leftmargin=2em, topsep=0.5ex]
		\item Split the pooled observations uniformly at random into two disjoint groups $\mathcal{X}^*_{b}$ and $\mathcal{Y}^*_{b}$ of sizes $N_1$ and $N_2$, respectively. Draw the partitions independently across replications and independently of the observations.
		\item Compute the vector $\hat{\boldsymbol\delta}_b^*$ from $(\mathcal X_b^*,\mathcal Y_b^*)$ and calculate $\hat T_{b,N}^*$ by \eqref{eq:emp_stat}.
	\end{enumerate}

	\item[Step 3.] Calculate the pooled permutation $p$-value $\hat p_{N, B}^{\ppp} = \frac{1}{B} \sum_{b=1}^B \I{\hat T_{b,N}^* \le \hat T_N}$.\newline
	\mbox{Reject $\mathrm{H}_0$} at significance level $\alpha$ if $\hat p_{N, B}^{\ppp} \le \alpha$.
\end{description}
\par\addvspace{\medskipamount}

\par\addvspace{\medskipamount}
\noindent \textbf{Method 2} (\textit{Cross-Fitted Eigen-Projection, CFEP})
\begin{description}[
	leftmargin=4em,
	labelindent=2em,
	labelsep=0.5em,
	font=\normalfont
	]
	\item[Step 1.] For each $b = 1, \dots, B$, perform the following cross-fitting procedure:
	\begin{enumerate}[label=(\alph*), leftmargin=2em, topsep=0.5ex, itemsep=0.5ex]
		\item Split $\mathcal{X}$ uniformly at random into two disjoint halves $\mathcal{X}_{1,b}$ and $\mathcal{X}_{2,b}$ of prescribed sizes differing by at most one. Similarly, split $\mathcal{Y}$ into $\mathcal{Y}_{1,b}$ and $\mathcal{Y}_{2,b}$. Use the same prescribed sizes in every replication. Draw the partitions independently across samples and replications and independently of the observations. Let $\mathcal{D}_{j,b}=(\mathcal{X}_{j,b},\mathcal{Y}_{j,b})$ for $j=1,2$.

		\item Using the first half $\mathcal D_{1,b}$, compute the vector $\hat{\boldsymbol\delta}_{1,b}\in\R^{m+1}$. Select an operator $\hat M_{1,b}\in\mathcal H_n^I$ such that
		\[
		 \lambda_{\min}(\hat M_{1,b}(\hat{\boldsymbol\delta}_{1,b}))
		 =\min_{M\in\mathcal H_n^I}\lambda_{\min}(M(\hat{\boldsymbol\delta}_{1,b})),
		\]
		and let $\hat{\mathbf v}_{1,b}$ be a unit eigenvector corresponding to this minimum eigenvalue. Use a fixed selection rule satisfying the conditions in \hyperref[eq:test_selection]{Section~\ref*{sec:test_prelim}(ii)} of the Appendix.

		\item Using the second half $\mathcal D_{2,b}$, compute the vector $\hat{\boldsymbol\delta}_{2,b}\in\R^{m+1}$ and construct the matrix $\hat M_{1,b}(\hat{\boldsymbol\delta}_{2,b})$ using the operator selected in Step~1(b).

		\item Calculate the sample-split statistic $\hat Q_b=\hat{\mathbf v}_{1,b}^\top\hat M_{1,b}(\hat{\boldsymbol\delta}_{2,b})\hat{\mathbf v}_{1,b}$.

	\end{enumerate}

	\item[Step 2.] Calculate the CFEP $p$-value $\hat p_{N,B}^{\cfep}=\frac1B\sum_{b=1}^B\I{\hat Q_b\ge0}$.
	Reject $\mathrm{H}_0$ at significance level $\alpha$ if $\hat p_{N, B}^{\cfep} \le \alpha$.
\end{description}
\par\addvspace{\medskipamount}

The following theorem establishes the asymptotic properties of the two testing methods.
\begin{theorem}\label{prop:method3_asy}
Under the conditions of Theorem~\ref{thm:st_unified}, the following properties hold.
\begin{enumerate}
    \item \textbf{Size Control.} For each fixed pair of distributions satisfying $\mathrm H_0$, the rejection probability for the PPP method satisfies
    \begin{equation}\label{eq:size_PPP}
        \limsup_{N,B\to\infty}\p\big(\hat p_{N,B}^{\ppp}\le\alpha\big)
        \le\alpha\qquad\text{for every fixed }\alpha\in(0,1).
    \end{equation}
    For the CFEP method, there exists $\alpha_0\in(0,1)$ such that for every such pair,
    \begin{equation}\label{eq:size_CFEP}
        \limsup_{N,B\to\infty}\p\big(\hat p_{N,B}^{\cfep}\le\alpha\big)
        \le\alpha\qquad\text{for every fixed }0<\alpha<\alpha_0.
    \end{equation}
    If, in addition, $\xi\overset{d}{\ne}\eta$, the rejection probabilities of both methods converge to zero for every fixed $\alpha\in(0,1)$.
    \item \textbf{Consistency.} Under the population-level condition $\mathrm H_{1,n}$, which serves as a surrogate for the alternative hypothesis $\mathrm H_1$, both methods satisfy
    \begin{equation}\label{eq:consis}
        \lim_{N,B\to\infty}\p\big(\hat p_{N,B}\le\alpha\big)=1
        \qquad\text{for every fixed }\alpha\in(0,1),
    \end{equation}
    where $\hat p_{N,B}$ denotes the $p$-value of either method.
\end{enumerate}
\end{theorem}

\begin{remark}[Comparison of Testing Methods]
	The PPP method is similar in spirit to the pooled sample bootstrap method of \cite{barrett2003consistent} and \cite{hall2005unified}, and they both rely on the least favorable case.
	As a result, the PPP method demonstrates robust finite-sample performance under the null hypothesis, but it can become conservative under alternatives where the stop-loss functions intersect  (i.e., there exist $t_1$ and $t_2$ such that $\phi_s(t_1) < 0$ and $\phi_s(t_2) > 0$).
	The statistical power of the PPP method could be enhanced by incorporating a ``selective recentering'' technique similar to that of \cite{donald2016improving}, thereby relaxing the need for the least favorable case assumption.
	However, this extension entails introducing tuning parameters, for which no universally optimal choice exists across all alternatives.
	As such, this extension falls beyond the scope of the current paper and is left for future research. Even so, our simulation study in Section~\ref{sec:sim} demonstrates that the PPP method already performs competitively relative to EDF-based tests designed for ``improved power''.
	In contrast, our CFEP method inherently avoids the least favorable case restriction and thus can yield higher power against these alternatives.
	When $\xi\overset{d}{=}\eta$, Theorem~\ref{prop:method3_asy} establishes asymptotic size control for the CFEP method only for sufficiently small significance levels.

	In comparing the trigonometric moment based tests and the moment based tests, intuitively the former are powerful for detecting violations both in the central part and the tail part of the distributions,
	whereas the latter are more sensitive to violations in the right tail of the distributions.
	Furthermore, these methods differ in their underlying algebraic structures, with moment-based tests relying on Hankel matrices and trigonometric tests utilizing Toeplitz matrices.
	From a computational perspective, eigenvalue calculations for Toeplitz matrices generally offer superior numerical stability compared with Hankel matrices, an advantage that becomes particularly pronounced as the truncation order $n$ increases.
	The numerical stability of the moment-based tests can be improved by employing the orthogonal polynomial basis, as discussed in Section~\ref{sec:numerical-stabilization} in the Supplementary Material.
\end{remark}
\begin{remark}[Extension to Other Stochastic Orders]
	The proposed testing methods can be extended to other stochastic orders in Theorem~\ref{thm:general_stochastic_orders} by replacing the normalized moment difference sequence $\boldsymbol{\delta}^{(s)}$ with the corresponding sequence $\boldsymbol{\delta}^{*}$ given in Table~\ref{tab:delta_gamma_final_fixed}.
	The asymptotic properties of size control and consistency can be established through analogous arguments.
	There exist testing methods for some of these stochastic orders in the literature (e.g., \citealp{knight2008testing}; \citealp{barrett2014consistent}; \citealp{tang2017nonparametric}; \citealp{bhattacharyya2021tests}; \citealp{chang2024likelihood}), and the testing procedures are often developed in an ad hoc manner for each specific order.
	In contrast, our framework offers a unified route to derive the moment characterizations and the corresponding testing procedures for a wide range of stochastic orders, including some that, to the best of our knowledge, have not been previously studied in the literature (e.g., the star-shaped order).
\end{remark}

\subsection{Privacy-Preserving Distributed Moment Test}

Statistical inference in distributed data settings has received significant attention in recent years, driven by the increasing prevalence of data collected and stored across multiple locations or institutions \citep{cai2019econometrics, yu2026enhancements}.
In many of these applications, data cannot be shared or pooled directly due to strict privacy concerns.
For example, one may want to test the stochastic order of income distributions across different regions without sharing individual-level data, or compare the risk profiles of financial portfolios held by different institutions without disclosing sensitive information.
To address these practical constraints, both of the testing methods introduced earlier can be generalized to privacy-preserving distributed scenarios.
For conciseness, we present the detailed procedure for the distributed version of the PPP method, while the extension to the CFEP method can be achieved through analogous steps.

Suppose that party $k \in \{1, \dots, K\}$ holds local samples $\mathcal{X}_k = \{X_{i,k}\}_{i=1}^{N_{1,k}}$ and $\mathcal{Y}_k = \{Y_{j,k}\}_{j=1}^{N_{2,k}}$.
Denote $N_1 = \sum_{k=1}^K N_{1,k}$, $N_2 = \sum_{k=1}^K N_{2,k}$, and $N = N_1 + N_2$.
The privacy-preserving testing procedure is conducted as follows.

\par\addvspace{\medskipamount}
\noindent \textbf{Algorithm 3} (\textit{Privacy-Preserving PPP})
\begin{description}[
	before=\raggedright,
	leftmargin=4em,
	labelindent=2em,
	labelsep=0.5em,
	font=\normalfont
	]
	\item[Step 1.] \textbf{Initialization and Parameter Synchronization:}
	\begin{enumerate}[label=(\alph*), leftmargin=2em, topsep=0.5ex]
		\item Each party $k$ reports their local sample sizes $N_{1,k}$ and $N_{2,k}$ to the central processor.
		\item The processor computes the global sample sizes $N_1$ and $N_2$ and broadcasts them to all parties.
	\end{enumerate}

	\item[Step 2.] \textbf{Calculation of the Observed Test Statistic:}
	\begin{enumerate}[label=(\alph*), leftmargin=2em, topsep=0.5ex, beginpenalty=10000]
		\item Each party $k$ computes the weighted moment differences \mbox{$V_{j,k}=\frac1{N_2}\sum_{i=1}^{N_{2,k}}Y_{i,k}^j -\frac1{N_1}\sum_{i=1}^{N_{1,k}}X_{i,k}^j$}, $j=1,\ldots,m+s$,
		and submits the vector $\mathbf V_k=(V_{j,k})_{j=1}^{m+s}$ using a secure multi-party computation (SMPC) protocol.
		\item The processor aggregates the vectors via SMPC to obtain $\hat{\boldsymbol\delta}$ with entries $\hat\delta_j^{(s)}=\frac{j!}{(j+s)!}\sum_{k=1}^K V_{j+s,k}$ for $j=0,\ldots,m$.
		\item The processor computes $\hat T_N=\min_{M\in\mathcal H_n^I}\lambda_{\min}(M(\hat{\boldsymbol\delta}))$.
	\end{enumerate}

	\item[Step 3.] \textbf{Distributed Random Permutation} (for each replication $b = 1, \dots, B$):
	\begin{enumerate}[label=(\alph*), leftmargin=2em, topsep=0.5ex]
		\item Independently for each replication, the processor draws $(N_{1,k,b})_{k=1}^K$ jointly from the multivariate hypergeometric distribution with category sizes $(N_{1,k}+N_{2,k})_{k=1}^K$ and sample size $N_1$. Thus $\sum_{k=1}^K N_{1,k,b}=N_1$. The processor sends $N_{1,k,b}$ to party $k$.
		\item Each party $k$ pools its local samples and selects $N_{1,k,b}$ observations uniformly at random without replacement for $\mathcal X_{k,b}^*$. The remaining observations form $\mathcal Y_{k,b}^*$. Conditional on the counts, the parties make their selections independently.
		\item Each party $k$ submits $\mathbf V_{k,b}^*=(V_{j,k,b}^*)_{j=1}^{m+s}$ via SMPC, where \mbox{$V_{j,k,b}^*=\frac1{N_2}\sum_{Z\in\mathcal Y_{k,b}^*}Z^j -\frac1{N_1}\sum_{Z\in\mathcal X_{k,b}^*}Z^j$}, $j=1,\ldots,m+s$.
		\item The processor aggregates the vectors via SMPC to obtain $\hat{\boldsymbol\delta}_b^*$ with entries $\hat\delta_{j,b}^{(s)*}=\frac{j!}{(j+s)!}\sum_{k=1}^K V_{j+s,k,b}^*$ for $j=0,\ldots,m$ and computes $\hat T_{b,N}^*=\min_{M\in\mathcal H_n^I}\lambda_{\min}(M(\hat{\boldsymbol\delta}_b^*))$.
	\end{enumerate}

	\item[Step 4.] Compute $\hat p_{N, B}^{\ppp} = \frac{1}{B} \sum_{b=1}^B \I{\hat T_{b,N}^* \le \hat T_N}$ and reject $\mathrm{H}_0$ if $\hat p_{N, B}^{\ppp} \le \alpha$.
\end{description}
\par\addvspace{\medskipamount}

In Method~1, the numbers of observations from each party in $\mathcal X_b^*$ follow the multivariate hypergeometric distribution in Step~3(a). Conditional on these counts, the selections within parties are independent and uniform, as in Step~3(b). Hence Algorithm~3 and Method~1 yield the same permutation distribution for $\hat T_{b,N}^*$. The processor receives the local sample sizes and obtains the aggregate moment differences through SMPC. Individual observations remain with the parties.

\section{Monte Carlo Simulation}\label{sec:sim}

In this section, we conduct Monte Carlo experiments to evaluate the finite-sample performance of the proposed nonparametric moment tests for the usual stochastic order ($\st$) and the increasing convex order ($\icx$).

\subsection{Experimental Design}\label{sec:mc_design}
\begin{table}[htbp]
    \centering
    \caption{Data-Generating Processes and Valid Regions for Stochastic Orders}
    \label{tab:mc_design}
    \renewcommand{\arraystretch}{1.2}
    \begin{tabular}{lllll}
        \toprule
        \textbf{Case} & \textbf{Distribution of $\xi$} & \textbf{Distribution of $\eta$} & \textbf{$\xi \st \eta$} & \textbf{$\xi \icx \eta$} \\
        \midrule
        1 & $\text{Beta}(4 - \theta, \theta)$ & $\text{Beta}(4 - \theta, \theta)$ & All $\theta$ & All $\theta$ \\
        2 & $\theta \cdot \text{Binom}(8, 0.4) + (1 - \theta) \cdot \delta_8$ & $\text{Binom}(8, 0.5)$ & $\theta \ge 0.997$ & $\theta \ge 0.997$ \\
        3 & $\text{Lognormal}(0, 2^2)$ & $\text{Lognormal}(\theta, 1^2)$ & None & None \\
        4a & $\text{Cauchy}(0, \theta)$ & $\text{Cauchy}(0, 1)$ & $\theta = 1.0$ & --- \\
        4b & $t_2(0, \theta)$ & $t_2(0, 1)$ & --- & $\theta \le 1.0$ \\
        \bottomrule
    \end{tabular}
\end{table}

We consider four representative data-generating processes (DGPs), whose configurations and theoretical order relations are summarized in Table \ref{tab:mc_design}.
These four cases are designed to evaluate the proposed methods under various distinct scenarios:
\begin{itemize}
    \item \textbf{Case 1} features identical distributions for $\xi$ and $\eta$ with varying shape parameters ($a = 4 - \theta$, $b = \theta$).
    As $\theta$ varies, the distribution transitions from left-skewed ($\theta < 2$) through symmetric ($\theta = 2$) to right-skewed ($\theta > 2$).
    It assesses the size control (Type I error) of the proposed methods under various null scenarios.

    \item \textbf{Case 2} is a discrete mixture design.
    As $\theta$ decreases from $1$, the distribution of $\xi$ places increasing probability mass on the rightmost point $\delta_8$, the maximum possible value.
    When this mass exceeds the threshold ($\theta < 0.997$), both $\st$ and $\icx$ are violated; otherwise the orders hold.
    At $\theta = 1.0$, $\xi$ follows a pure binomial distribution that is dominated by $\eta$, providing an embedded size-check point.

    \item \textbf{Case 3} evaluates power using log-normal distributions on the positive half-line.
    This design is motivated by the fact that financial asset returns are commonly modeled as log-normal (e.g., the Black--Scholes framework) or with even heavier tails; testing stochastic dominance among such distributions is central to portfolio choice and risk management.
    The distribution of $\xi \sim \text{Lognormal}(0, 2^2)$ has a substantially thicker right tail than $\eta \sim \text{Lognormal}(\theta, 1^2)$, so the stochastic orders are violated for all $\theta$.
    The log-normal moment problem is \emph{indeterminate}, which necessitates the use of the  weighted moment test introduced in Section \ref{sec:gaussian_weighting}.

    \item \textbf{Case 4} examines heavy-tailed distributions on the full real line, where higher-order moments may not exist.
    This case is motivated by the empirical observation that social wealth and income distributions are typically heavy-tailed, often with infinite higher moments.
    We therefore test the heaviest-tailed distributions for which the relevant stochastic order remains well-defined.
    \textbf{Case 4a} ($\st$) uses Cauchy distributions, i.e., Student's $t$ with one degree of freedom.
    At $\theta = 1$, the distributions are identical, providing a size check.
    For $\theta \neq 1$, the CDFs cross at the shared median, so the usual stochastic order is violated.
    The Cauchy distribution possesses no finite moments, providing an extreme stress test of the moment-based framework.
    \textbf{Case 4b} ($\icx$) uses Student's $t_2$ distributions: $\eta \sim t_2(0, 1)$ and $\xi \sim t_2(0, \theta)$.
    For $\theta \le 1$, the null hypothesis holds by $\icx$-ordering (narrower spread is dominated); for $\theta > 1$, it is violated.
    The $t_2$ distribution has only one finite moment (the mean), which is the minimum requirement for the increasing convex order to be well-defined.
\end{itemize}

For the experimental setup, we generate independent and identically distributed (i.i.d.) samples of size $N_1 = N_2 = 500$ for both $\xi$ and $\eta$ across all cases.
The nominal significance level is set at $\alpha = 0.05$.

Both the proposed moment tests (``M-CFEP'' and ``M-PPP'') and the trigonometric moment tests (``TM-CFEP'' and ``TM-PPP'') use a truncation order of $n = 10$.
\footnote{We note that the performance of the proposed tests is similar for higher truncation orders.}
For Cases~1--2 with bounded support, we implement both the Hausdorff moment and trigonometric moment tests (rescaled to the unit interval or $(0, 2\pi]$).
For Case~3 with unbounded support on $[0, \infty)$, we implement the exponentially weighted Stieltjes moment test; for Case~4 with support on the full real line, we implement the Gaussian-weighted Hamburger moment test.
For all cases, we apply the orthogonal correction as described in Section~\ref{sec:numerical-stabilization} to enhance the numerical stability of the tests.

To provide a comprehensive evaluation, we benchmark our approach against several established tests: the McFadden test (``MF''); the Barrett-Donald test using both the multiplier method (``BD-M'') and the pooled bootstrap method (``BD-P''), the Linton-Maasoumi-Whang (``LMW'') test, the Hall-Yatchew (``HY'') test, and the Linton-Song-Whang (``LSW'') test.
These benchmarks encompass both Kolmogorov--Smirnov-type (MF, BD-M, BD-P, LMW) and integral-type (HY, LSW) statistics, as well as resampling procedures that do and do not rely on the least favorable case (LFC) configuration.
\footnote{For the LMW test, we use the median $p$-value over subsampling sizes $b \in \{10, 15, 20, 25, 30\}$ to mitigate sensitivity to the choice of $b$. For the LSW test, we use the tuning parameter $c = 3.0$, and the sequence used to estimate the contact set is given by $c_N = c\log(\log(N))$.}

Each DGP is replicated $M = 1{,}000$ times to estimate the empirical size and power of the testing methods across different parameter configurations.
For every replication, we employ $B = 1{,}000$ resampling procedures to compute the $p$-values for both our proposed moment tests and the benchmark tests that rely on resampling techniques.

\subsection{Results for the Usual Stochastic Order (\texorpdfstring{$\st$}{≤st})}
\begin{figure}[htbp]
    \caption{Monte Carlo results for the first-order stochastic order ($\st$) test.}
    \includegraphics[width=0.95\textwidth]{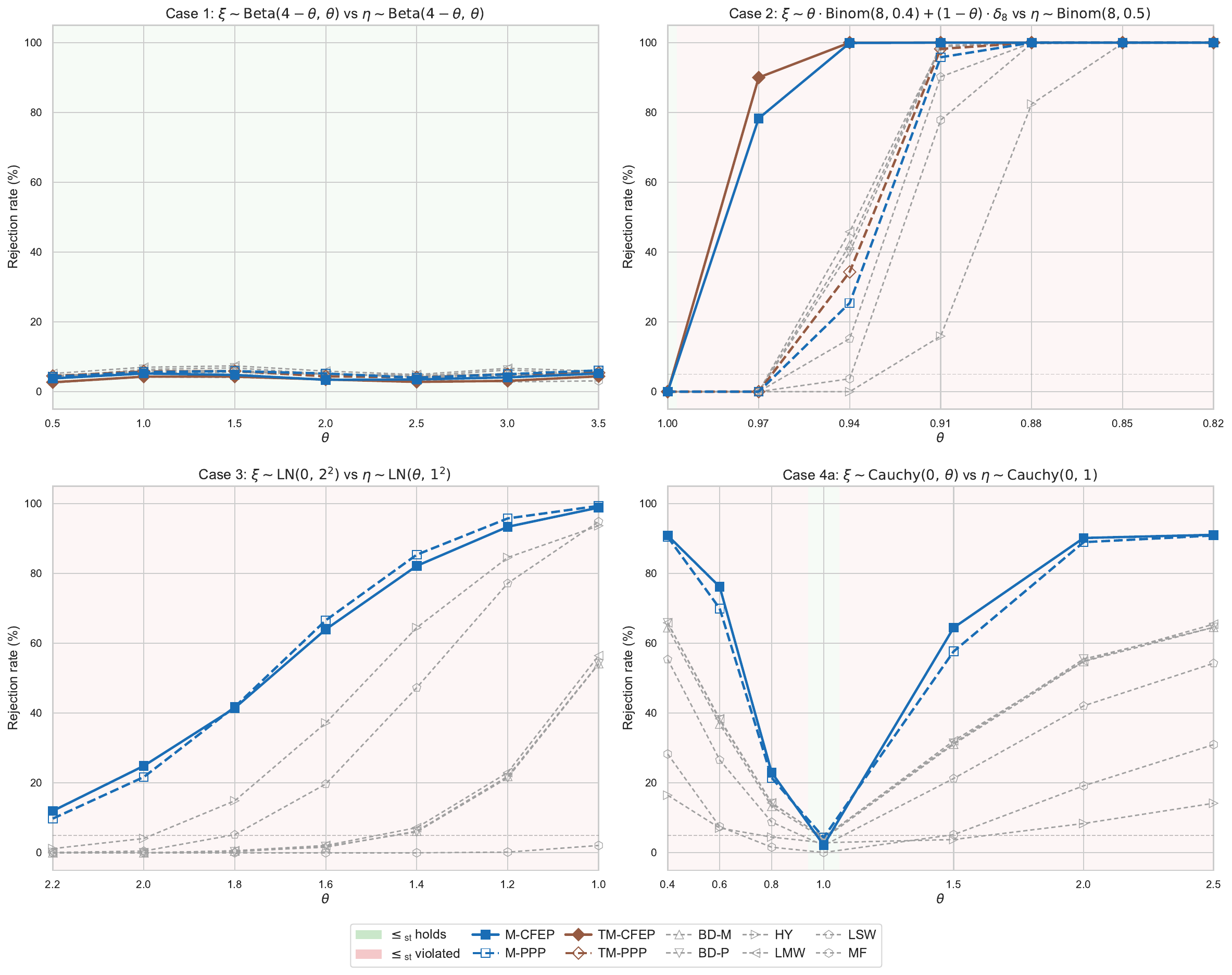}
    \begin{minipage}{0.9\textwidth}
    {\footnotesize \textbf{Notes:} This figure presents the empirical rejection rates of the proposed moment and trigonometric moment tests for the usual stochastic order ($s=1$) across the four cases described in Section~\ref{sec:mc_design}.
    The significance level is set at $\alpha = 0.05$.
    Each experiment is replicated $1{,}000$ times.
    The sample sizes are $N_1 = N_2 = 500$, and $B = 1{,}000$ resampling draws are used for resampling-based tests.
    The green (red) shaded area in each panel indicates the parameter range where the $\st$ order holds (is violated).
    Moment tests (M-CFEP, M-PPP) are shown in blue, trigonometric moment tests (TM-CFEP, TM-PPP) in brown, and EDF-based benchmark tests in gray with distinct markers. Solid (dashed) lines correspond to CFEP (PPP) resampling.\par}
    \end{minipage}
\label{fig:mc_results}
\end{figure}

Figure~\ref{fig:mc_results} summarizes the results for the usual stochastic order test across all four cases.
We observe several key findings.

First, the proposed moment and trigonometric moment tests demonstrate excellent size control under the null hypothesis.
In Case~1, where both $\xi$ and $\eta$ follow identical Beta distributions, the empirical rejection rates for all tests remain close to the nominal significance level across all variations of the parameter $\theta$.
The average rejection rates for the moment-based tests are $4.3\%$ (M-CFEP), $5.2\%$ (M-PPP), $3.6\%$ (TM-CFEP), and $5.0\%$ (TM-PPP).
The EDF-based tests also exhibit good size control.
The LMW test shows a slight over-rejection, with an average rejection rate of $6.1\%$, and all other tests have average rejection rates falling within $3.4\%$--$5.4\%$.

Second, our tests exhibit substantially superior power in detecting violations of the stochastic order compared to the EDF-based benchmarks, as illustrated in Cases~2--4.

In Case~2 (discrete binomial mixture), the CFEP-based moment tests achieve much higher power than all EDF-based tests, particularly near the null boundary.
At $\theta = 0.97$, TM-CFEP retains $90.0\%$ power and M-CFEP retains $78.3\%$, while all EDF-based tests have already dropped to zero.
At $\theta = 0.94$, TM-CFEP and M-CFEP both achieve near-perfect power ($100\%$ and $99.9\%$), whereas the best EDF competitor (LMW) reaches only $45.8\%$.
The PPP tests yield slightly lower power than the supremum-type EDF tests (BD, LMW), and both outperform the integral-type tests (HY, LSW).

In Case~3 (log-normal distributions), the moment-based tests exhibit a large power advantage.
At $\theta = 1.4$, the rejection rates for M-CFEP and M-PPP are $82.2\%$ and $85.4\%$, respectively, while the KS-type EDF tests (BD, LMW) achieve only $6.0\%$--$7.2\%$.
The best EDF competitor (HY) reaches $64.5\%$, and the MF test has near-zero power ($0.0\%$--$2.1\%$) throughout this case.

In Case~4a (Cauchy distributions), the rejection rates trace a V-shaped curve centered at $\theta = 1.0$, where the distributions are identical and all methods are well-calibrated (M-CFEP $2.2\%$, M-PPP $4.4\%$, BD $4.0\%$--$4.5\%$).
At the extremes ($\theta = 0.4$ and $\theta = 2.5$), the moment-based tests achieve roughly $91\%$ power, compared to $55\%$--$66\%$ for the Barrett-Donald and LMW tests.
The HY test has notably low power for these heavy-tailed distributions ($3.8\%$--$16.5\%$), and the MF test is very weak ($0.1\%$--$31.0\%$).
This case shows that the moment-based framework remains effective even when the underlying distributions possess no finite moments.

\subsection{Results for the Increasing Convex Order (\texorpdfstring{$\icx$}{≤2-icx})}

\begin{figure}[htbp]
    \caption{Monte Carlo results for the increasing convex stochastic order ($\icx$) test.}
    \includegraphics[width=0.95\textwidth]{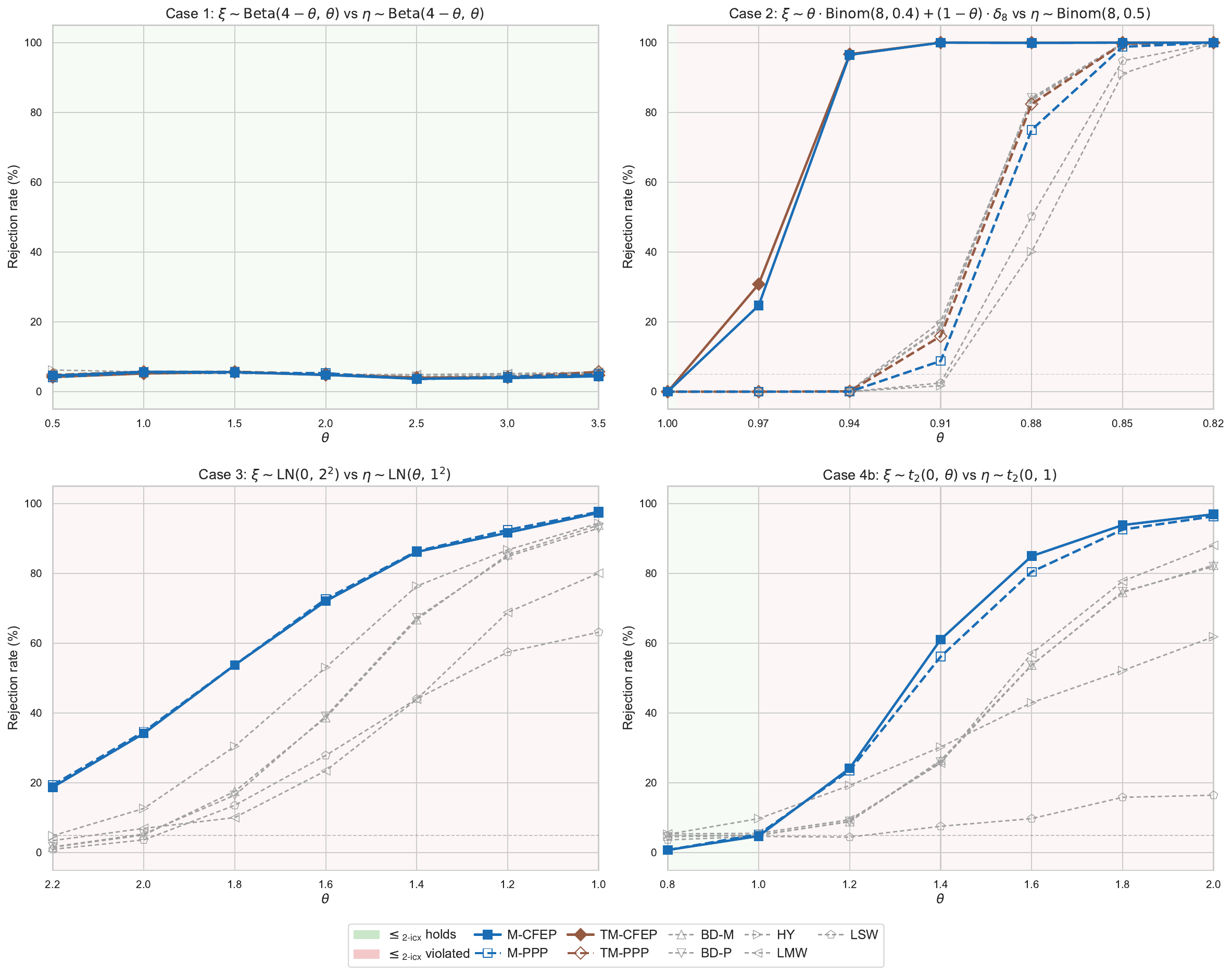}
    \begin{minipage}{0.9\textwidth}
    {\footnotesize \textbf{Notes:}
    This figure presents the empirical rejection rates of the proposed moment and trigonometric moment tests for the increasing convex stochastic order ($\icx$) across the four cases described in Section~\ref{sec:mc_design}.
    The significance level is set at $\alpha = 0.05$.
    Each experiment is replicated $1{,}000$ times. The sample sizes are $N_1 = N_2 = 500$, and $B = 1{,}000$ resampling procedures are conducted.
    The green (red) shaded area in each panel indicates the parameter range where the $\icx$ order holds (is violated).
    The dashed horizontal line marks the nominal 5\% level.
    Moment tests (M-CFEP, M-PPP) are shown in blue, trigonometric moment tests (TM-CFEP, TM-PPP) in brown, and EDF-based benchmark tests in gray with distinct markers.
    Solid (dashed) lines correspond to CFEP (PPP) resampling.
    \par}
    \end{minipage}
\label{fig:mc_results_icx}
\end{figure}

Figure~\ref{fig:mc_results_icx} summarizes the simulation results for the increasing convex order ($\icx$) tests.
The overall pattern parallels that of the first-order tests, with the moment-based CFEP tests maintaining a clear power advantage over the EDF-based methods; the gap is, in several configurations, even more pronounced than in the $s=1$ case.

First, the proposed tests maintain good size control under the null hypothesis.
In Case~1, the average rejection rates for M-CFEP, M-PPP, TM-CFEP, and TM-PPP are $4.7\%$, $4.7\%$, $4.7\%$, and $5.0\%$, respectively.
The average rejection rates for the EDF-based tests range from $4.7\%$ (LSW) to $5.3\%$ (LMW), with all methods remaining within reasonable bounds of the nominal level.

Second, the moment-based tests again dominate the power comparisons, with a particularly pronounced gap relative to the EDF-based methods near the null boundary.

In Case~2 (discrete binomial mixture), the contrast is even more striking than in the $s=1$ case.
At $\theta = 0.94$, TM-CFEP retains $96.7\%$ power and M-CFEP retains $96.5\%$, while all EDF-based methods have rejection rates at or below $0.2\%$.
At $\theta = 0.97$ (the weakest violation), TM-CFEP and M-CFEP still achieve $30.8\%$ and $24.7\%$, whereas every EDF method has zero power.
This dramatic gap underscores the ability of the CFEP resampling procedure to detect violations that are completely invisible to EDF-based tests.

In Case~3 (log-normal distributions), the gap narrows relative to the $s=1$ case but remains substantial.
At $\theta = 1.4$, M-CFEP and M-PPP achieve $86.2\%$ and $86.4\%$, compared to $67.3\%$ (BD-P), $76.4\%$ (HY), and $44.1\%$ (LSW).
At $\theta = 2.2$, the moment-based tests achieve roughly $19\%$ power, while the EDF methods remain at $1.0\%$--$4.9\%$.

In Case~4b (Student's $t_2$ distributions), the separation between methods is also pronounced.
At the null ($\theta = 1.0$), the moment-based tests (M-CFEP $4.8\%$, M-PPP $5.3\%$) and most EDF methods (BD $5.0\%$--$5.1\%$, LMW $5.6\%$, LSW $4.7\%$) are well-calibrated; the HY test, however, shows substantial size distortion ($9.8\%$).
At $\theta = 2.0$, M-CFEP achieves $97.0\%$ and M-PPP achieves $96.4\%$, while the best EDF competitors reach $88.1\%$ (LMW) and $82.4\%$ (BD-Multiplier); the LSW test only achieves $16.5\%$.
Even at the mild violation $\theta = 1.2$, the moment-based tests achieve $24.2\%$ power, compared to roughly $9\%$ for the Barrett-Donald and LMW tests.

Taken together, these results demonstrate that the moment-based tests with CFEP resampling consistently dominate the existing EDF-based procedures in terms of power across all configurations, while maintaining comparable size control.
The advantage is most pronounced when the deviation from the null is subtle and when distributions have heavy tails.
The PPP-based tests are also competitive with the best-performing EDF methods.
Across all four cases and both stochastic orders, the moment-based framework successfully handles distributions with bounded support, unbounded support, and heavy tails.

\section{Empirical Applications}\label{sec:empirical_application}

We illustrate the empirical utility of the unified nonparametric testing framework in two settings.
The first compares U.S.\ labor-income distributions before and during the COVID-19 pandemic, while the second uses mortality data to compare survival-related stochastic orders.

\subsection{Labor Income Before and During the COVID-19 Pandemic: 2018 vs 2020}

We use the December 2018 and December 2020 real-time Distributional National Accounts (DINA) microfiles for the U.S.\ population \citep{piketty2018distributional}.
The outcome is annual labor income expressed in the common real-dollar units of the files.\footnote{Labor income is nonnegative in these data, allowing all four orders to be applied to the same outcome without truncating negative observations.}
The files contain $435{,}360$ and $422{,}070$ valid weighted observations, respectively.
For inference, we convert each weighted distribution into an equally weighted sample of size $422{,}070$ by sampling with replacement according to the DINA weights.
We compare the two distributions under FSD ($\st$), SSD ($\icv$), the Laplace-transform order ($\le_{\LT}$), and the Lorenz order ($\le_{\mathrm{Lor}}$).

\begin{figure}[!htbp]
    \centering
    \caption{FSD and SSD Curves for Labor Income: 2018 vs 2020}
    \includegraphics[width=0.80\textwidth]{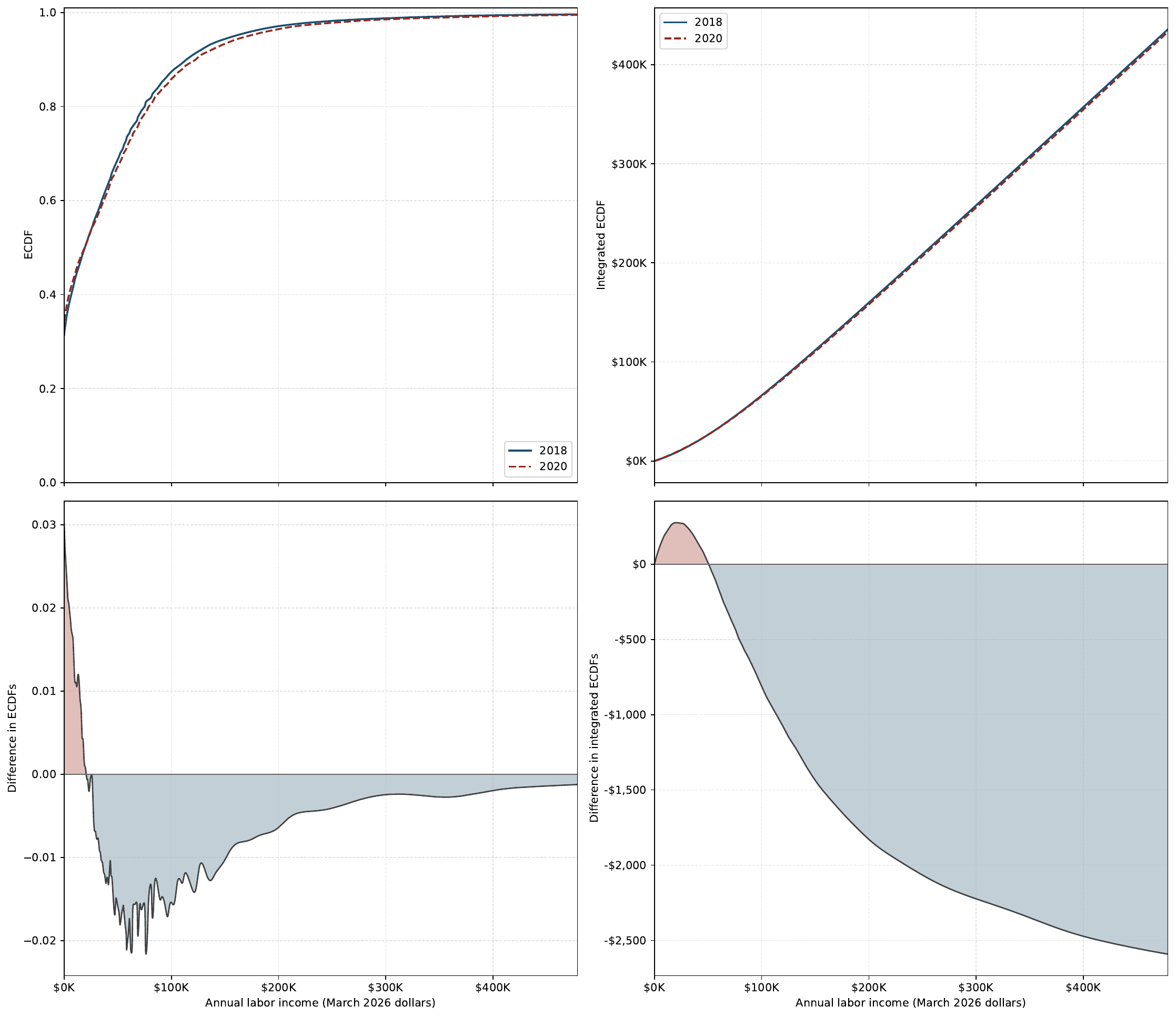}
    \begin{minipage}{0.82\textwidth}
        \footnotesize
        \textbf{Notes:}
        The top-left panel plots the weighted ECDFs and the top-right panel plots the integrated ECDFs $\widehat H_y(t)=\int_{-\infty}^t\widehat F_y(x)\diff x$.
        The 2018 distribution is shown by the solid blue line and the 2020 distribution by the dashed red line.
        The bottom panels plot the 2020-minus-2018 differences; red and blue shading indicate positive and negative differences, respectively.
        For readability, the income axis ends at the larger of the two weighted 99.5th percentiles.
    \end{minipage}
\label{fig:monthly-flemp-fsd-ssd}
\end{figure}

\begin{figure}[!htbp]
    \centering
    \caption{Laplace Transform and Lorenz Curves for Labor Income: 2018 vs 2020}
    \includegraphics[width=0.80\textwidth]{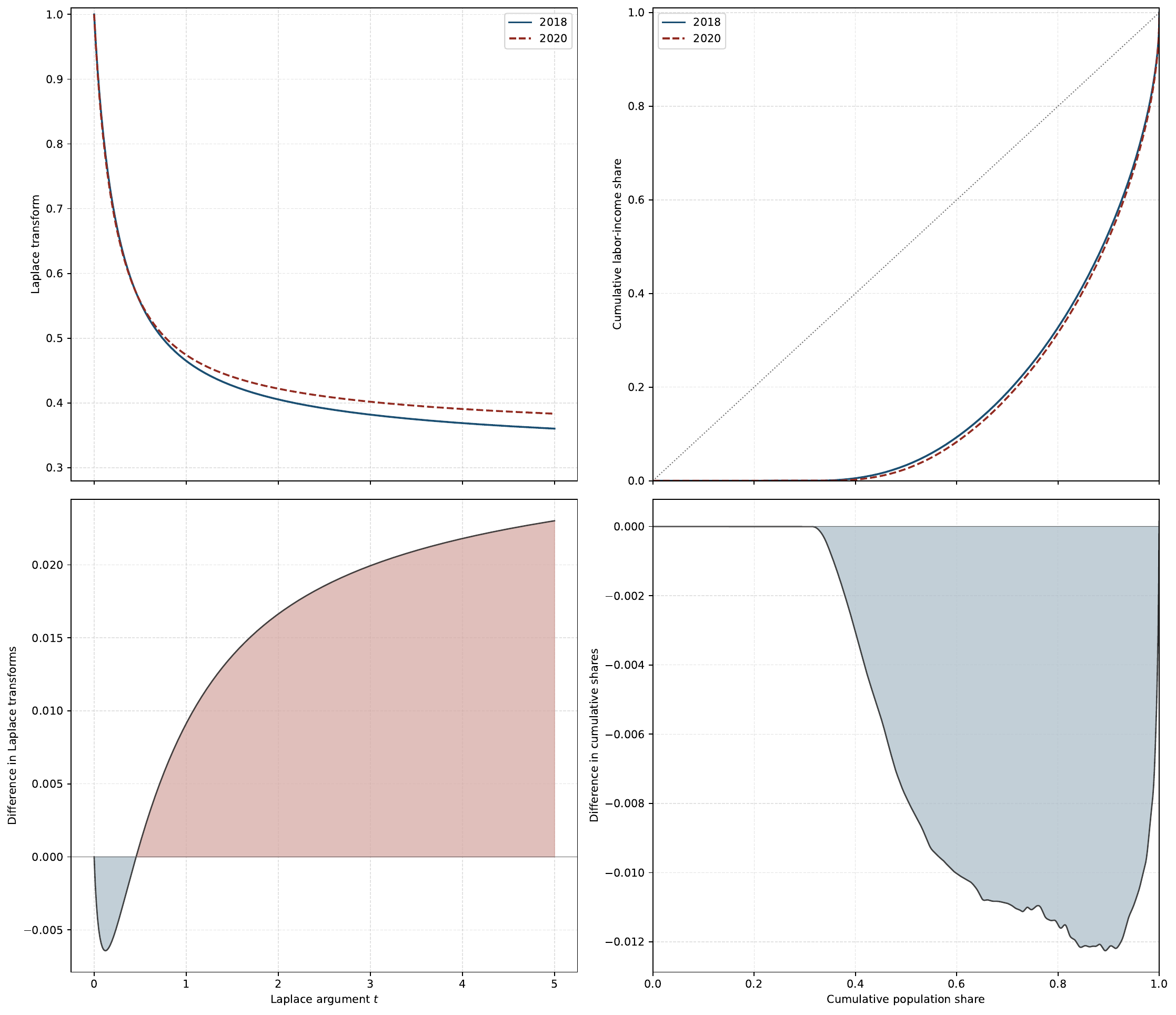}
    \begin{minipage}{0.82\textwidth}
        \footnotesize
        \textbf{Notes:}
        The top-left panel plots the empirical Laplace transforms.
        The top-right panel plots the weighted Lorenz curves together with the 45-degree line of equality.
        The 2018 distribution is shown by the solid blue line and the 2020 distribution by the dashed red line.
        The bottom panels plot the corresponding 2020-minus-2018 differences; red and blue shading indicate positive and negative differences, respectively.
    \end{minipage}
\label{fig:monthly-flemp-lt-lorenz}
\end{figure}

Mean real labor income increased from $\$45{,}288$ in 2018 to $\$48{,}390$ in 2020, a gain of $6.8\%$.
The increase was not broadly shared: the median edged down from $\$19{,}213$ to $\$19{,}040$, while the weighted share with zero labor income rose from $31.4\%$ to $34.4\%$.
Figures~\ref{fig:monthly-flemp-fsd-ssd} and~\ref{fig:monthly-flemp-lt-lorenz} show how these opposing changes appear under the four orders.
In the weighted descriptive curves, the 2020-minus-2018 ECDF difference changes from positive to negative near $\$20{,}600$, while the corresponding integrated-ECDF difference changes sign near $\$50{,}600$.
Thus, the empirical curves satisfy neither direction of FSD or SSD.

The Laplace-transform curves also cross.
The 2020-minus-2018 difference is negative near the origin and becomes positive for larger transform arguments.
The initial sign reflects the higher 2020 mean, whereas the limiting positive difference reflects the higher mass at zero in 2020.
Thus, the mean gain is not sufficient to establish Laplace-transform dominance.
The Lorenz comparison is more directional: the 2020 curve lies below the 2018 curve for almost the entire population, and the Gini coefficient increases from $0.683$ to $0.695$.
A minute reversal confined to the extreme upper tail does not alter the broad evidence of increased relative inequality.

Table~\ref{tab:monthly-flemp} reports the formal tests.
For FSD, the moment tests reject both directions, and all five EDF benchmarks reject at the $5\%$ level or exactly at its boundary.
For SSD, PPP and CFEP again reject both directions.
The EDF tests are less sensitive to the smaller violation of $2018\icv 2020$: four of the five do not reject this direction, whereas all five reject the reverse direction.

The Laplace-transform results reflect the localized crossing in Figure~\ref{fig:monthly-flemp-lt-lorenz}.
Both moment methods reject $2018\le_{\LT}2020$.
For the reverse direction, CFEP rejects but PPP does not ($p=0.469$), indicating that the two calibrations differ in their sensitivity to the violation near the origin.
For the Lorenz order, neither method rejects $2018\le_{\mathrm{Lor}}2020$, while both reject the reverse direction.
Taken together, the evidence shows that the rise in mean labor income between 2018 and 2020 did not generate a uniform improvement under FSD, SSD, or the Laplace-transform order, and it was accompanied by greater relative inequality.

\begin{table}[!htbp]
\centering
\caption{Moment and EDF Tests --- Labor Income in 2018 vs 2020}
\label{tab:monthly-flemp}
\scriptsize
\setlength{\tabcolsep}{2.5pt}
\begin{tabular}{llccccccc}
\toprule
\multirow{2}{*}{Order} & \multirow{2}{*}{Direction} & \multicolumn{2}{c}{Moment} & \multicolumn{5}{c}{EDF} \\
\cmidrule{3-4}\cmidrule{5-9}
 & & PPP & CFEP & BD(P) & BD(M) & LMW & HY & LSW \\
\midrule
FSD & 2018 $\st$ 2020 & $<0.001$ & $<0.001$ & $<0.001$ & $<0.001$ & $<0.001$ & $0.050$ & $0.001$ \\
    & 2020 $\st$ 2018 & $<0.001$ & $<0.001$ & $<0.001$ & $<0.001$ & $<0.001$ & $<0.001$ & $<0.001$ \\
\midrule
SSD & 2018 $\icv$ 2020 & $0.001$ & $<0.001$ & $0.108$ & $0.130$ & $0.077$ & $0.699$ & $<0.001$ \\
    & 2020 $\icv$ 2018 & $<0.001$ & $<0.001$ & $<0.001$ & $<0.001$ & $<0.001$ & $<0.001$ & $<0.001$ \\
\midrule
Laplace-transform & 2018 $\le_{\LT}$ 2020 & $<0.001$ & $<0.001$ & -- & -- & -- & -- & -- \\
                  & 2020 $\le_{\LT}$ 2018 & $0.469$ & $<0.001$ & -- & -- & -- & -- & -- \\
\midrule
Lorenz & 2018 $\le_{\mathrm{Lor}}$ 2020 & $0.840$ & $0.348$ & -- & -- & -- & -- & -- \\
       & 2020 $\le_{\mathrm{Lor}}$ 2018 & $<0.001$ & $<0.001$ & -- & -- & -- & -- & -- \\
\bottomrule
\end{tabular}
\vspace{0.5em}
\begin{minipage}{0.95\linewidth}
\footnotesize \textit{Notes:}
The table reports p-values for the null hypotheses shown in the direction column.
All tests use equally weighted samples of $422{,}070$ observations per year, truncation order $n=20$ for the moment methods, and $1{,}000$ resampling iterations.
A dash indicates that the EDF benchmark is not applicable.
\end{minipage}
\end{table}

\subsection{An Illustration with Mortality Orders}

As a final illustration, we apply the generalized-order tests to a setting in which stochastic orders arise naturally from survival comparisons.
The data are U.S. public-use death-certificate micro records for an approximate 1903 birth cohort, conditional on survival to age 65.
The outcome is remaining lifetime after age 65, defined as age at death minus 65.
We compare Black and White decedents using a matched sample that keeps all Black observations and samples the same number of White observations within each sex stratum.
The final sample contains $128{,}454$ observations in each group, with exactly matched sex composition.
Average remaining lifetime after age 65 is 13.82 years for Black decedents and 15.64 years for White decedents.

\begin{figure}[htbp]
    \centering
    \caption{Mean Residual Life and Discrete Hazard Curves by Race}
    \includegraphics[width=0.95\textwidth]{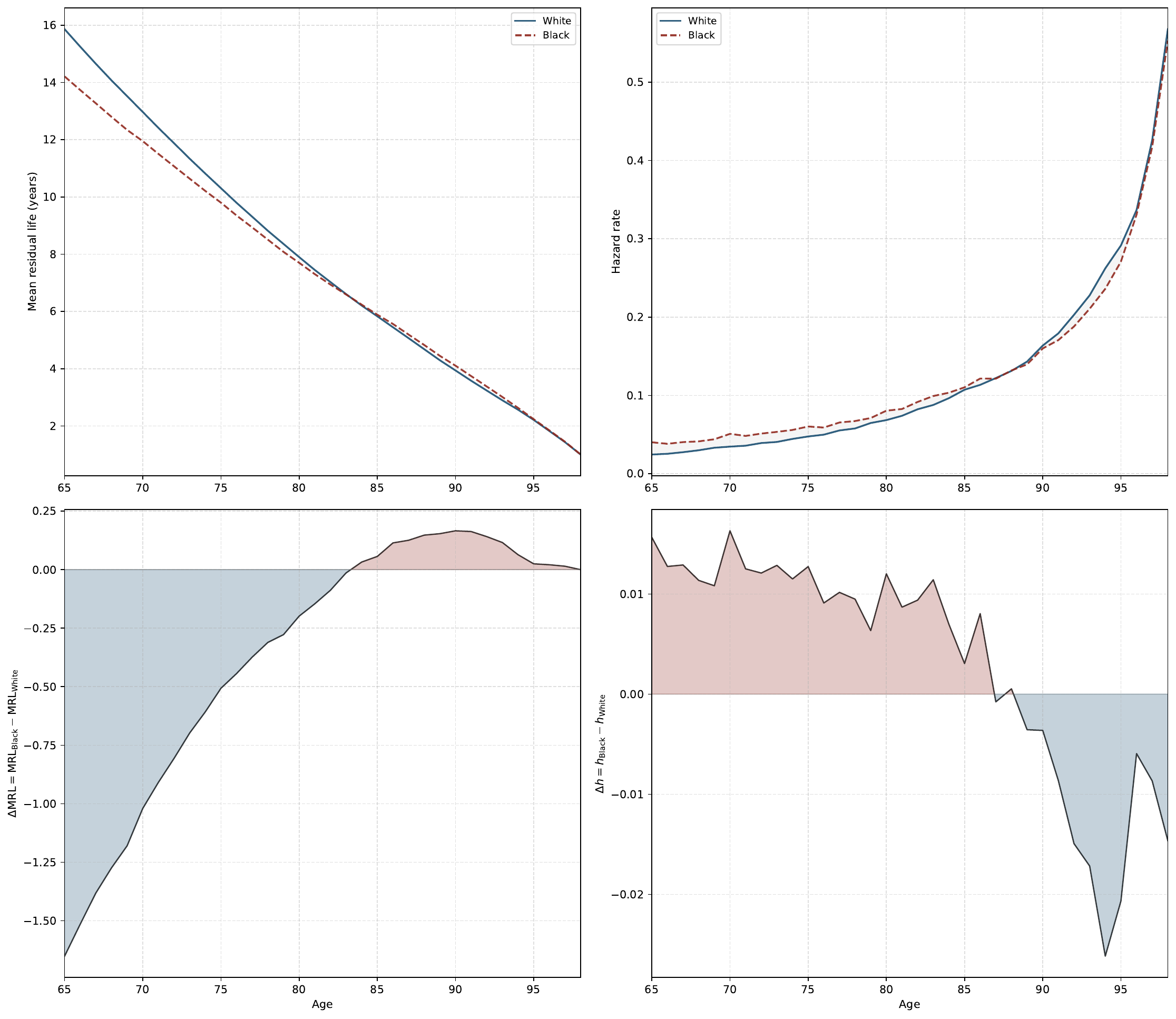}
    \vspace{1ex}
    \begin{minipage}{0.9\textwidth}
        \vspace{4pt}
        \footnotesize
        \textbf{Notes:}
        The top-left panel plots the empirical mean-residual-life curves for White decedents (solid blue) and Black decedents (dashed red).
        The top-right panel plots the corresponding discrete hazards.
        The bottom panels plot the Black-minus-White differences between the curves in the top panels, so positive values indicate that the Black curve lies above the White curve.
    \end{minipage}
\label{fig:mortality-mrl-hr-curves}
\end{figure}

This application illustrates the testing procedure for the hazard-rate order and the mean-residual-life (MRL) order.
For the lifetime outcome, $\xi \le_{\mathrm{hr}} \eta$ means that $\xi$ has uniformly higher hazard than $\eta$, while $\xi \le_{\mrl} \eta$ means that the expected remaining lifetime of $\xi$ is uniformly no larger than that of $\eta$ at every age threshold.
Figure~\ref{fig:mortality-mrl-hr-curves} presents the corresponding descriptive curves.
The MRL curves cross between ages 83 and 84.
The hazard comparison also reverses at older ages: the Black hazard is higher through age 86, whereas the White hazard is higher from age 89 onward.

\begin{table}[!htbp]
\centering
\caption{Mortality Hazard-Rate and MRL Order Tests}
\label{tab:mortality-mrl-hr}
\scriptsize
\setlength{\tabcolsep}{4pt}
\begin{tabular}{llccc}
\toprule
Order & Direction & Statistic & PPP & CFEP \\
\midrule
Hazard rate & White $\le_{\mathrm{hr}}$ Black & $-6.406$ & $0.038$ & $<0.001$ \\
Hazard rate & Black $\le_{\mathrm{hr}}$ White & $-22.44$ & $<0.001$ & $<0.001$ \\
MRL & White $\le_{\mrl}$ Black & $-10.21$ & $0.007$ & $<0.001$ \\
MRL & Black $\le_{\mrl}$ White & $-25.51$ & $<0.001$ & $<0.001$ \\
\bottomrule
\end{tabular}
\vspace{0.5em}
\begin{minipage}{0.95\linewidth}
\footnotesize \textit{Notes:} The table reports p-values for the null hypothesis shown in the direction column.
The sample consists of an approximate 1903 U.S. birth cohort observed from ages 65 to 99, with $128{,}454$ Black and $128{,}454$ White observations matched by sex.
The outcome is remaining lifetime after age 65, scaled so that the pooled 95th percentile equals 10.
The reported p-values use $B=1{,}000$ resampling iterations.
\end{minipage}
\end{table}

We implement the moment-based tests for the
HR and MRL orders using the Stieltjes Hankel matrices, and the results are reported in Table~\ref{tab:mortality-mrl-hr}.
Both resampling calibrations reject the HR and MRL restrictions in both directions, with the weakest rejection occurring for the White-to-Black hazard-rate order under PPP ($p=0.038$).
Thus, neither group is globally smaller than the other in the hazard-rate or MRL sense.
This is consistent with the descriptive crossover pattern: White decedents have longer average remaining lifetime after age 65, but late-life hazard and residual-life comparisons are not uniformly ordered across the support.

\section{Concluding Remarks}
\label{sec:discussion}

We have shown that several stochastic orders admit a common characterization in terms of the positive semidefiniteness of Hankel or Toeplitz matrices.
These restrictions lead to two nonparametric tests.
The pooled permutation procedure (PPP) calibrates the minimum eigenvalue statistic under the least favorable case of identical distributions.
We also introduce a cross-fitted eigen-projection (CFEP) test that avoids this calibration.
The key idea is to use an eigenvector estimated from one subsample to select a single moment inequality for evaluation on an independent subsample.
Both tests accommodate discrete distributions and, under suitable tail conditions, unbounded support.
Institutions can implement the tests jointly without sharing individual observations.

One direction for further research is to develop a moment test of the null of non-dominance.
\citet{davidson2013testing} study this problem on an interior interval of the support.
For inference over the full support, our characterization suggests letting the truncation order $n$ grow with the sample size.
Of particular interest are the conditions under which such a test would control size and be consistent against fixed alternatives of strict dominance.

A second direction is to extend the tests to weakly dependent time series.
One could use subsampling as in \citet{linton2005consistent} or a block bootstrap to obtain critical values.
A block version of the cross-fitted test would use one block of observations to select the projection and another to evaluate the corresponding moment inequality.
A natural application would be to compare the return distributions of two trading strategies.

\clearpage
\bibliography{stochastic_order_test}

\appendix

\section{The Proofs}\label{sec:main_proof}

\subsection{Some Preliminary Lemmas}
Before proving the main results, we first establish some preliminary lemmas.

\begin{lemma}[Uniqueness for Signed Measures]\leavevmode\label{lem:signed_measure_uniqueness}%
Let $\tau$ be a finite signed measure on $I$ with finite absolute moments of all orders, and let $\rho$ be a nonnegative measure on $I$ such~that
\begin{align}
	\int_I t^k\diff\tau(t)&=\int_I t^k\diff\rho(t)
	\quad \text{for all integers } k \geq 0.\label{eq:measure_iden}
\end{align}
Suppose that one of the following conditions holds:
\begin{enumerate}
    \item[(i)] $I=[0,1]$;
    \item[(ii)] $I=[0,\infty)$ and
    \(
        \sum_{n=1}^{\infty}
        \left(\int_I t^n\diff|\tau|(t)\right)^{-\frac{1}{2n}}=\infty;
    \)
    \item[(iii)] $I=\R$ and
    \(
        \sum_{n=1}^{\infty}
        \left(\int_I |t|^{2n}\diff|\tau|(t)\right)^{-\frac{1}{2n}}=\infty.
    \)
\end{enumerate}
Then we have $\tau=\rho$. In particular, $\tau$ is a nonnegative measure.
\end{lemma}

\begin{proof}
Write the Jordan decomposition as $\tau=\tau^+-\tau^-$. Then it follows from \eqref{eq:measure_iden} that
$\int_I t^k\diff \tau^+(t)=\int_I t^k\diff(\rho+\tau^-)(t)$ for all integers $k\ge0$.
Thus, $\tau^+$ and $\rho+\tau^-$ are two nonnegative measures with identical moments. Since nonnegative measures on compact intervals are uniquely determined by their moments, in case (i) we obtain $\tau^+=\rho+\tau^-$.
In case~(ii), note that $\int_I t^n\diff\tau^+(t)\le \int_I t^n\diff|\tau|(t)$ for all integers $n\geq 1$. Then the condition on the divergent series in case (ii) implies
\[
    \sum_{n=1}^\infty\left(\int_I t^n\diff\tau^+(t)\right)^{-\frac{1}{2n}}\ge \sum_{n=1}^\infty\left(\int_I t^n\diff|\tau|(t)\right)^{-\frac{1}{2n}}=\infty.
\]
This indicates that $\tau^+$ satisfies the Stieltjes Carleman condition and is determinate on $[0,\infty)$. Hence, in case (ii) we have $\tau^+=\rho+\tau^-$.
Similarly, in case~(iii) we can deduce
\[
\sum_{n=1}^\infty\left(\int_I |t|^{2n}\diff\tau^+(t)\right)^{-\frac{1}{2n}}\ge \sum_{n=1}^\infty\left(\int_I |t|^{2n}\diff|\tau|(t)\right)^{-\frac{1}{2n}}=\infty,
\]
which implies that $\tau^+$ satisfies the Hamburger Carleman condition and is determinate on $\R$. Hence, we also obtain $\tau^+=\rho+\tau^-$.
Therefore, in all three cases we have $\tau^+=\rho+\tau^-$, which implies $\tau=\tau^+-\tau^-=\rho$. Since $\rho$ is a nonnegative measure, so is $\tau$. The proof is completed.
\end{proof}

\begin{lemma}[Uniqueness from Trigonometric Moments]\label{lem:trigonometric_signed_measure_uniqueness}
Let $\tau$ be a finite signed Borel measure on $I=(0,2\pi]$, and let $\rho$ be a finite nonnegative Borel measure on $I=(0,2\pi]$.
If
\begin{align}
    \int_I e^{\text{i}kt}\diff\tau(t)
    =
    \int_I e^{\text{i}kt}\diff\rho(t)
    \quad \text{for all integers } k \in\Z, \label{eq:measure_iden_tri}
\end{align}
then we have $\tau=\rho$. In particular, $\tau$ is a nonnegative measure.
\end{lemma}

\begin{proof}
Let $\mathbb T:=\{z\in\mathbb C:|z|=1\}$. Define the Borel bijection $\psi:I\to\mathbb T$ by $\psi(t)=e^{\text{i}t}$, whose inverse is also Borel measurable.
Set $\lambda=\psi_{\#}\rho-\psi_{\#}\tau$, where $\psi_{\#}$ denotes the pushforward under $\psi$.
For each $k\in\Z$, the change-of-variables formula gives
$\int_{\mathbb T}z^k\diff\lambda(z)=\int_I e^{\text{i}kt}\diff\rho(t) -\int_I e^{\text{i}kt}\diff\tau(t)=0$,
where the second equality holds due to \eqref{eq:measure_iden_tri}. Consequently, the signed measure $\lambda$ annihilates every monomial $z^k$ on $\mathbb T$.
Let $\mathcal A$ be the algebra of trigonometric polynomials $p(z)=\sum_{k=-N}^N a_kz^k$ on $\mathbb T$.
$\mathcal A$ contains the constant functions, separates points, and is closed under complex conjugation because $\overline{z^k}=z^{-k}$ on $\mathbb T$.
Therefore, the complex Stone--Weierstrass theorem implies that $\mathcal A$ is uniformly dense in the space $C(\mathbb T,\mathbb C)$ of continuous complex-valued functions on \(\mathbb T\).
For any $f\in C(\mathbb T,\mathbb C)$, choose $p_n\in\mathcal A$ such that $\lim_{n\to \infty}\lVert f-p_n\rVert_\infty=0$.
Since $\lambda$ annihilates every monomial $z^k$, it annihilates every $p_n$, and hence
\[
    \left|\int_{\mathbb T}f\diff\lambda\right|
    =\left|\int_{\mathbb T}(f-p_n)\diff\lambda\right|
    \leq \lVert f-p_n\rVert_\infty |\lambda|(\mathbb T)
    \longrightarrow0\quad\text{as $n\to \infty$}.
\]
Thus $\lambda$ annihilates every continuous function on $\mathbb T$.
It follows that $\lambda=0$, since a finite signed Borel measure on the compact space $\mathbb T$ is determined by its integrals against continuous functions.
Consequently, $\psi_{\#}\rho=\psi_{\#}\tau$, and the fact that $\psi$ is a Borel isomorphism yields $\rho=\tau$.
Since $\rho$ is a nonnegative measure, so is $\tau$. The proof is completed.
\end{proof}

\begin{lemma}[Total-Variation Moment Bounds for $\phi_s$]\label{lem:phi_total_variation_bounds}
Let $s\geq 1$ be an integer and $\tau_s$ be the signed measure with density $\phi_s$. Suppose that $\xi$ and $\eta$ have finite absolute moments of all orders.
If $I=[0,\infty)$, then it holds that for any integer $n\ge0$,
\begin{equation}\label{eq:stieltjes_total_variation_bound}
    \int_0^\infty t^n\diff|\tau_s|(t)
    \le
    \frac{n!}{(n+s)!}
    \left(\E[\eta^{n+s}]+\E[\xi^{n+s}]\right).
\end{equation}
If $I=\R$ and $\mu_j=\nu_j$ for $j=1,\ldots,s-1$, then it holds that for any integer $n\ge0$,
\begin{equation}\label{eq:hamburger_total_variation_bound}
    \int_{\R}t^{2n}\diff|\tau_s|(t)
    \le
    \frac{(2n)!}{(2n+s)!}
    \left(\E[|\eta|^{2n+s}]+\E[|\xi|^{2n+s}]\right).
\end{equation}
\end{lemma}

\begin{proof}
For any random variable $Z$ with finite absolute moments of all orders, applying Tonelli's theorem and the beta-integral identity yields that for any integers $r\geq 0$ and $s\geq 1$,
\begin{align}
	&\int_0^\infty t^r\E[((Z-t)_+)^{s-1}]\diff t
	=\E\left[\I{Z>0}\int_0^Z t^r(Z-t)^{s-1}\diff t\right]\notag \\
	&\qquad =\int_0^1u^r(1-u)^{s-1}\diff u\cdot \E\left[Z^{r+s}\I{Z>0}\right]
	=\frac{r!(s-1)!}{(r+s)!}\E[(Z_+)^{r+s}],\label{eq:Z_1}
\end{align}
where the second equality follows by setting $t=uZ$ on $\{Z>0\}$. Similarly, writing $Z_-=(-Z)_+$, we have
\begin{align}
	\int_{-\infty}^0 |t|^r\E[(t-Z)^{s-1}\I{Z\le t}]\diff t
	=&\E\left[\I{Z<0}\int_Z^0 |t|^r(t-Z)^{s-1}\diff t\right]\notag\\
	=&\frac{r!(s-1)!}{(r+s)!}\E[(Z_-)^{r+s}].\label{eq:Z_2}
\end{align}
Here the first equality follows from Tonelli's theorem and the second by setting $t=uZ$ on $\{Z<0\}$. When $s=1$, the ordinary power $(t-Z)^0$ equals one even at $Z=t$. Thus the expectation on the left of \eqref{eq:Z_2} is $F_Z(t)$, whereas the expectation on the left of \eqref{eq:Z_1} is $1-F_Z(t)$.

First, consider the case $I=[0,\infty)$.
Recalling the definition of $\phi_s$ in~\eqref{eq:phi_s_def}, we have that for all integers $n\geq 0$ and $s\geq 1$,
\begin{align*}
&\int_0^\infty t^n\diff|\tau_s|(t)=\int_0^\infty t^n|\phi_s(t)|\diff t\\
&\qquad\leq \frac{1}{(s-1)!}\left[\int_0^\infty t^n\E[((\eta-t)_+)^{s-1}]\diff t+\int_0^\infty t^n\E[((\xi-t)_+)^{s-1}]\diff t\right]\\
&\qquad =\frac{n!}{(n+s)!}\left(\E[(\eta_+)^{n+s}]+\E[(\xi_+)^{n+s}]\right)
=\frac{n!}{(n+s)!}\left(\E[\eta^{n+s}]+\E[\xi^{n+s}]\right),
\end{align*}
where the second equality is obtained by applying \eqref{eq:Z_1} to both $\eta$ and $\xi$ with $r$ replaced by $n$ and the last equality holds because $\eta=\eta_+$ and $\xi=\xi_+$ in this case.
Hence, \eqref{eq:stieltjes_total_variation_bound} is proved.

Next, consider the case $I=\R$ with $\mu_j=\nu_j$ for $j=1,\ldots,s-1$.
Note that for $t\geq 0$,
\begin{align}
	|\phi_s(t)|\leq &\frac{1}{(s-1)!}\left(\E[((\eta-t)_+)^{s-1}]+\E[((\xi-t)_+)^{s-1}]\right) \quad\text{for all integers $s\geq 1$}.\label{eq:dd_1}
\end{align}
For $t<0$, we use the identity
$((x-t)_+)^{s-1}=(x-t)^{s-1}+(-1)^s(t-x)^{s-1}\I{x\le t}$.
For $s=1$, this reduces to $\I{x>t}=1-\I{x\le t}$. The polynomial terms cancel since
\[
 \E[(\eta-t)^{s-1}]-\E[(\xi-t)^{s-1}]
 =\sum_{j=0}^{s-1}\binom{s-1}{j}(\nu_j-\mu_j)(-t)^{s-1-j}=0.
\]
Thus, by \eqref{eq:phi_s_def},
\begin{align}
 |\phi_s(t)|
 &=\frac{1}{(s-1)!}\left|\E[(t-\eta)^{s-1}\I{\eta\le t}]
                     -\E[(t-\xi)^{s-1}\I{\xi\le t}]\right|\notag\\
 &\le\frac{1}{(s-1)!}\left(\E[(t-\eta)^{s-1}\I{\eta\le t}]
                     +\E[(t-\xi)^{s-1}\I{\xi\le t}]\right).\label{eq:dd_2}
\end{align}
Integrating the bounds in \eqref{eq:dd_1} and \eqref{eq:dd_2} and applying \eqref{eq:Z_1} and \eqref{eq:Z_2} with $r=2n$, we obtain
\begin{align*}
 \int_\R t^{2n}\diff|\tau_s|(t)
 &=\int_0^\infty t^{2n}|\phi_s(t)|\diff t+\int_{-\infty}^0 t^{2n}|\phi_s(t)|\diff t\\
 &\le\frac{(2n)!}{(2n+s)!}\left(\E[(\eta_+)^{2n+s}]+\E[(\xi_+)^{2n+s}]
       +\E[(\eta_-)^{2n+s}]+\E[(\xi_-)^{2n+s}]\right)\\
 &=\frac{(2n)!}{(2n+s)!}\left(\E[|\eta|^{2n+s}]+\E[|\xi|^{2n+s}]\right).
\end{align*}
The last equality follows from $(x_+)^{2n+s}+(x_-)^{2n+s}=|x|^{2n+s}$. This proves \eqref{eq:hamburger_total_variation_bound}.
\end{proof}

\subsection{Proof of Theorem~\ref{thm:st_unified}, Theorem~\ref{thm:trig_moment_charac}, and Theorem~\ref{thm:general_stochastic_orders}}

\noindent\textbf{Proof of Theorem~\ref{thm:st_unified}.}
Note that Propositions~\ref{prop:prob_rep_general} and \ref{prop:hamburger_phi_integrability} ensure that if one of the conditions~(i)--(iii) holds, then the normalized difference sequence $\boldsymbol{\delta}^{(s)}$ admits the integral representation~\eqref{eq:phi_s_repre}.
First, we prove the necessity part.
Suppose that $\xi \sicx \eta$. By Definition~\ref{def:s_orders_stoploss}, we have $\mathbb{E}[(\xi-t)_+^{s-1}] \le \mathbb{E}[(\eta-t)_+^{s-1}]$ for all $t \in I$. Recalling the definition of $\phi_s(t)$ in \eqref{eq:phi_s_def}, we obtain $\phi_s(t) \ge 0$ for all $t \in I$.
This nonnegativity, together with the integral representation~\eqref{eq:phi_s_repre} of $\boldsymbol{\delta}^{(s)}$, implies that the sequence $\boldsymbol{\delta}^{(s)}$ is the moment sequence of a nonnegative measure with density $\phi_s(t)$ on $I$. Consequently, applying Theorem~\ref{thm:classical_moment_theorems}, we conclude that all matrices in the set $\mathcal{H}^I(\boldsymbol{\delta}^{(s)})$ are positive semidefinite.

Next, we prove the sufficiency part.
Suppose that all matrices in $\mathcal{H}^I(\boldsymbol{\delta}^{(s)})$ are positive semidefinite.
Then Theorem~\ref{thm:classical_moment_theorems} ensures the existence of a nonnegative measure $\rho$ on $I$ with moments $\boldsymbol{\delta}^{(s)}$.
Let $\tau_s$ denote the signed measure with density $\phi_s$.
By the integral representation~\eqref{eq:phi_s_repre}, we obtain that $\rho$ and $\tau_s$ have identical moments.
If $I=[0,1]$, condition~(i) of Lemma~\ref{lem:signed_measure_uniqueness} applies directly.
If $I=[0,\infty)$, using the result \eqref{eq:stieltjes_total_variation_bound} of Lemma \ref{lem:phi_total_variation_bounds}, the condition  \eqref{eq:joint_carleman_stieltjes} of this theorem, and the fact that  $\lim_{n\to \infty}\left(\frac{n!}{(n+s)!}\right)^{-1/(2n)}=1$, we obtain that condition (ii) of Lemma~\ref{lem:signed_measure_uniqueness} holds.
Similarly,
if $I=\R$, applying the result \eqref{eq:hamburger_total_variation_bound} of Lemma \ref{lem:phi_total_variation_bounds}, the condition~\eqref{eq:joint_carleman_hamburger} of this theorem, and the fact that $\lim_{n\to \infty}\left(\frac{(2n)!}{(2n+s)!}\right)^{-1/(2n)}=1$,
we deduce that condition~(iii) of Lemma~\ref{lem:signed_measure_uniqueness} also holds.
Consequently, we have shown that the conditions of Lemma~\ref{lem:signed_measure_uniqueness} always hold. Then it follows from Lemma~\ref{lem:signed_measure_uniqueness} that $\tau_s=\rho$ and $\tau_s$ is a nonnegative measure. Hence, we have $\phi_s(t)\ge0$ Lebesgue-a.e.
Since $\phi_s(t)$ is continuous for $s \ge 2$ and right continuous for $s=1$ (with $\phi_1(1)=0$ in the case $I=[0,1]$), we obtain that $\phi_s(t)\geq 0$ for all $t \in I$, which implies that $\xi \sicx \eta$ by definition.
This completes the proof.
\qed

\smallskip
\noindent\textbf{Proof of Theorem~\ref{thm:trig_moment_charac}.}
By Proposition~\ref{prop:fourier_coefficients_interpretation}, $\boldsymbol{\gamma}^{(s)}$ is the Fourier sequence of the finite signed measure $\diff\tau_s(t)=\phi_s(t)\diff t$ on $(0,2\pi]$.
For the necessity part, the proof is the same as that of Theorem~\ref{thm:st_unified} with Theorem~\ref{thm:caratheodory_toeplitz} in place of Theorem~\ref{thm:classical_moment_theorems}. For the sufficiency part, applying a similar argument as that of Theorem~\ref{thm:st_unified} with Theorem~\ref{thm:caratheodory_toeplitz} and Lemma~\ref{lem:trigonometric_signed_measure_uniqueness} in place of Theorem~\ref{thm:classical_moment_theorems} and Lemma~\ref{lem:signed_measure_uniqueness}, respectively, we can also obtain that $\phi_s(t)\ge0$ Lebesgue-a.e. Because $\phi_s(t)$ is continuous for $s\geq 2$ and right continuous for $s=1$ with $\phi_1(2\pi)=0$, we have $\phi_s(t)\ge0$ for all $t\in(0,2\pi]$, which implies that $\xi\sicx\eta$.   The proof is completed. \qed

\smallskip%
\noindent\textbf{Proof of Theorem~\ref{thm:general_stochastic_orders}.}
For each of the seven stochastic orders involved in this theorem, let $\tau_*$ denote the signed measure with the order-defining density $\phi_*$ introduced in Section~\ref{sec:other_orders} of the Supplemental Material.

We first prove part (a). Propositions \ref{prop:star_moment_representation}-\ref{prop:lzz} in Section~\ref{sec:other_orders} provide the
moment characterizations for $\delta_k^*=\int t^k\diff\tau_*(t)$ for all integers $k\geq0$, with the integral taken over the corresponding intrinsic parameter domain. For the compact cases in part~(a), condition~(i) of Lemma~\ref{lem:signed_measure_uniqueness} applies directly. For the unbounded cases in part~(a), Lemma~\ref{lem:other_orders_total_variation} in Section~\ref{sec:other_orders} of the Supplemental Material verifies that condition~(ii) of Lemma~\ref{lem:signed_measure_uniqueness} is satisfied. Now we show part~(a) uniformly for all these seven stochastic orders. We start with the proof of the necessity. If $\xi\leq_*\eta$, then $\phi_*\geq0$ on $J_*$. Therefore, $\boldsymbol\delta^*$ is the moment sequence of a nonnegative measure, and this implies that every matrix in $\mathcal H^{J_*}(\boldsymbol\delta^*)$ is positive semidefinite due to Theorem~\ref{thm:classical_moment_theorems}. Next, we prove the sufficiency. If every matrix in $\mathcal H^{J_*}(\boldsymbol\delta^*)$ is positive semidefinite, applying Theorem~\ref{thm:classical_moment_theorems}, we obtain that there exists a nonnegative measure $\rho$ whose moment sequence is given by $\boldsymbol\delta^*$. Thus,
the nonnegative measure $\rho$ and the signed measure $\tau_*$ have identical moments. Then applying Lemma~\ref{lem:signed_measure_uniqueness} yields $\rho=\tau_*$.
Hence, we have $\phi_*\geq0$ Lebesgue-a.e. on $J_*$. Note that the order-defining function $\phi_*$ is continuous for the Laplace transform, hazard rate, harmonic mean residual life, and Lorenz orders and has a standard right continuous version (with $\phi_*(1)=0$ in the case $I=[0,1]$) for the star-shaped, mean residual life, and excess wealth orders.
This implies that $\phi_*\geq0$ on $J_*$. Hence, we have \textbf{$\xi\leq_*\eta$}. The proof of part (a) is completed.

Next, we prove part~(b). For the star-shaped, hazard rate, mean residual life, and harmonic mean residual life orders, Propositions \ref{prop:star_moment_representation}, \ref{prop:hro}, \ref{prop:mrl}, and \ref{prop:HMRL} show that $\boldsymbol\gamma^*$ is the Fourier sequence of the finite signed measure $\tau_*$ on $(0,2\pi]$.
Applying the Carath\'eodory--Toeplitz theorem (i.e., Theorem~\ref{thm:caratheodory_toeplitz}), we can prove the necessity. For the sufficiency, if every matrix in $\mathcal G(\boldsymbol\gamma^*)$ is positive semidefinite, there exists a finite nonnegative measure $\rho$, which has the same Fourier coefficients as $\tau_*$.
Then using Lemma~\ref{lem:trigonometric_signed_measure_uniqueness}, we obtain $\tau_*=\rho$, which implies that $\phi_*\geq 0$ Lebesgue-a.e. on $(0,2\pi]$. Applying a similar argument as in part (a), we deduce $\phi_*\geq 0$ on $(0,2\pi]$, which implies $\xi\leq_*\eta$. The proof of part (b) is completed.
\qed

\subsection{Proof of Proposition~\ref{prop:violation_unified}}

For $V=\xi$ or $\eta$, the integrand in \eqref{eq:violating_polynomial} is nonnegative on $[0,V]$. Hence Tonelli's theorem gives
$\E[u_s(V)]=\frac1{(s-1)!}\int_I \E[(V-z)_+^{s-1}]\,w_M(z)p_{\mathbf a}(z)^2\diff z$.
Subtracting the two expectations and using \eqref{eq:phi_s_def}, we obtain
\begin{align*}
 \E[u_s(\eta)]-\E[u_s(\xi)]
 &=\int_I w_M(z)p_{\mathbf a}(z)^2\phi_s(z)\diff z\\
 &=\sum_{i=0}^n\sum_{j=0}^n a_i a_j\int_I z^{i+j}w_M(z)\phi_s(z)\diff z
 =\mathbf a^\top M(\boldsymbol\delta^{(s)})\mathbf a<0.
\end{align*}
The second equality follows by expanding the square of $p_{\mathbf a}$. For the third, \eqref{eq:def_HnI}, \eqref{eq:phi_s_repre} and \eqref{eq:wM_def} imply that the integral in the double sum is the $(i,j)$ entry of $M(\boldsymbol\delta^{(s)})$.

It remains to show that $u_s\in\mathcal U_s$. Differentiating \eqref{eq:violating_polynomial} gives, for $1\le k\le s-1$,
$u_s^{(k)}(t)=\frac{1}{(s-1-k)!}\int_0^t(t-z)^{s-1-k}w_M(z)p_{\mathbf a}(z)^2\diff z\ge0$.
Moreover, $u_s^{(s)}(t)=w_M(t)p_{\mathbf a}(t)^2\ge0$ for all $t\in I$. Hence $u_s\in\mathcal U_s$, which completes the proof.
\qed

\subsection{Proof of Theorem~\ref{thm:gaussian_weighted}}\label{sec:proof_gaussian_weighted}

Let $\tau_{s,\wt}$ be the signed measure on $I$ defined by
$\diff\tau_{s,\wt}(t)=w(t)\phi_s(t)\diff t$.
By Proposition~\ref{prop:gaussian_hamburger_moment} of the Supplemental Material, the sequence in \eqref{eq:delta_wt} satisfies
\begin{equation}\label{eq:gaussian_weighted_moments}
    \delta_{k,\wt}^{(s)}=\int_I t^k\diff\tau_{s,\wt}(t)
    \quad\text{for all integers }k\geq0.
\end{equation}
Suppose first that $\xi\sicx\eta$. Then $\phi_s(t)\geq0$ for all $t\in I$ by Definition~\ref{def:s_orders_stoploss}.
Since $w>0$, $\tau_{s,\wt}$ is a nonnegative measure. It follows from \eqref{eq:gaussian_weighted_moments} and Theorem~\ref{thm:classical_moment_theorems} that every matrix in $\mathcal H^I(\boldsymbol\delta_{\wt}^{(s)})$ is positive semidefinite.

Conversely, suppose that every matrix in $\mathcal H^I(\boldsymbol\delta_{\wt}^{(s)})$ is positive semidefinite.
By Theorem~\ref{thm:classical_moment_theorems}, there exists a nonnegative measure $\rho$ on $I$ with moment sequence $\boldsymbol\delta_{\wt}^{(s)}$.
When $I=[0,\infty)$, we extend both $\rho$ and $\tau_{s,\wt}$ to $\R$ by assigning zero mass to $(-\infty,0)$.
By \eqref{eq:gaussian_weighted_moments}, the two measures have the same moments on $\R$.

To show that $\tau_{s,\wt}=\rho$, we verify condition~(iii) of Lemma~\ref{lem:signed_measure_uniqueness}.
For every $s\geq1$, we have $(x-t)_+^{s-1}\leq(1+x_+)^{s-1}(1+|t|)^{s-1}$.
Hence, by \eqref{eq:phi_s_def} and the triangle inequality, $|\phi_s(t)|\leq C_s(1+|t|)^{s-1}$ for all $t\in I$, where $C_s:=\frac{1}{(s-1)!}\big(\E[(1+\eta_+)^{s-1}]+\E[(1+\xi_+)^{s-1}]\big)$ is finite by the moment assumption.
It follows that
\[
    K:=1+\int_{\R}e^{|t|}\diff|\tau_{s,\wt}|(t)
    \leq 1+C_s\int_{\R}(1+|t|)^{s-1}e^{|t|}w(t)\diff t<\infty.
\]
Since $|t|^m\leq m!e^{|t|}$, we have $a_m:=\int_{\R}|t|^m\diff|\tau_{s,\wt}|(t)\leq K m!$ for every integer $m\geq0$.
Thus, $\tau_{s,\wt}$ is finite and has finite absolute moments of all orders. Moreover,
\begin{equation}\label{eq:gaussian_weighted_carleman}
    \sum_{n=1}^{\infty}a_{2n}^{-1/(2n)}
    \geq\sum_{n=1}^{\infty}\frac{K^{-1/(2n)}}{((2n)!)^{1/(2n)}}
    \geq K^{-1/2}\sum_{n=1}^{\infty}\frac{1}{2n}=\infty.
\end{equation}
The second inequality follows from $K\geq1$ and $(2n)!\leq(2n)^{2n}$.
In view of \eqref{eq:gaussian_weighted_moments} and \eqref{eq:gaussian_weighted_carleman}, Lemma~\ref{lem:signed_measure_uniqueness}(iii) yields $\tau_{s,\wt}=\rho$.
Since $w>0$, we have $\phi_s(t)\geq0$ Lebesgue-a.e.\ on $I$.
By monotone convergence, each expectation in \eqref{eq:phi_s_def} is right continuous.
Hence $\phi_s(t)\geq0$ for all $t\in I$, which gives $\xi\sicx\eta$.
\qed

\subsection{Proof of Theorem~\ref{prop:method3_asy}}

We first establish several results common to the two methods. These results allow us to prove consistency and to establish size control when $\xi$ and $\eta$ have different distributions. We then consider the two methods separately when $\xi\overset{d}{=}\eta$.

\subsubsection{Preliminary Results}\label{sec:test_prelim}

By \eqref{eq:def_HnI} and \eqref{eq:phi_s_repre}, the matrices in $\mathcal H_n^I(\boldsymbol\delta)$ use moments of the signed measure $\phi_s(t)\diff t$ up to order $m$, where $m=2n$ for $I=\R$ and $m=2n+1$ otherwise. Thus each $M\in\mathcal H_n^I$ is a linear map from $\R^{m+1}$ to the space $\mathcal S_{n+1}$ of real symmetric $(n+1)\times(n+1)$ matrices.

Let $a_N=\sqrt{N_1N_2/N}$. 
We use the subscript $N$ for empirical moment difference vectors and test statistics. 
Define $\boldsymbol\psi:I\to\R^{m+1}$ and $\tau:\R^{m+1}\to\R$ by
\begin{equation}\label{eq:test_psi_tau}
 \boldsymbol\psi(x)=\left(\frac{k!}{(k+s)!}x^{k+s}\right)_{k=0}^m,\qquad
 \tau(\mathbf d)=\min_{M\in\mathcal H_n^I}\lambda_{\min}(M(\mathbf d)).
\end{equation}
Then $\boldsymbol\delta=\E[\boldsymbol\psi(\eta)]-\E[\boldsymbol\psi(\xi)]$ and $T=\tau(\boldsymbol\delta)$. 
Since each $M$ is linear, the eigenvalues are continuous in the matrix entries, and $\mathcal H_n^I$ is finite, $\tau$ is continuous.

\medskip
\noindent (i) \textit{Positive definiteness under the null hypothesis.}
We claim that, under $\mathrm H_0$,
\begin{equation}\label{eq:test_null_sign}
 T=0\quad\text{if }\xi\overset{d}{=}\eta,\qquad
 T>0\quad\text{if }\xi\overset{d}{\ne}\eta.
\end{equation}
The first assertion follows immediately from $\boldsymbol\delta=\mathbf0$ when $\xi\overset{d}{=}\eta$. 
To prove the second, suppose that $\xi\overset{d}{\ne}\eta$. Then $\phi_1(t)=F_\xi(t)-F_\eta(t)$ is not identically zero on $I$. For $j=2,\ldots,s$, Lemma~\ref{lem:phi_derivative_recursion} of the Supplemental Material gives $\phi_j'=-\phi_{j-1}$ almost everywhere on $I$. 
Thus, if $\phi_j$ were identically zero, $\phi_{j-1}$ would vanish almost everywhere and hence throughout $I$ by right continuity and the fact that $\phi_{j-1}(1)=0$ when $I=[0,1]$. 
It follows by induction that $\phi_s$ is not identically zero. 
Since $\phi_s\ge0$ under $\mathrm H_0$, right continuity implies that $\phi_s$ is strictly positive on an interval of positive length.

Let $p_{\mathbf a}$ and $w_M$ be as in \eqref{eq:wM_def}, with $w_{H_n}\equiv1$ also for $I=\R$. 
For each $M\in\mathcal H_n^I$ and each nonzero $\mathbf a=(a_0,\ldots,a_n)^\top\in\R^{n+1}$, \eqref{eq:phi_s_repre} gives
\[
 \mathbf a^\top M(\boldsymbol\delta)\mathbf a =\sum_{i=0}^n\sum_{j=0}^n a_i a_j \int_I t^{i+j}w_M(t)\phi_s(t)\diff t =\int_I w_M(t)p_{\mathbf a}(t)^2\phi_s(t)\diff t>0.
\]
The strict inequality follows since $w_M$ is positive in the interior of $I$ and $p_{\mathbf a}$ has only finitely many roots. Thus each matrix $M(\boldsymbol\delta)$ is positive definite, so its smallest eigenvalue is strictly positive. 
Taking the minimum of these finitely many eigenvalues gives $T=\min_{M\in\mathcal H_n^I}\lambda_{\min}(M(\boldsymbol\delta))>0$.

\medskip
\noindent (ii) \textit{Selection rule for the CFEP method.}
Let $\mathbb S^n$ denote the unit sphere in $\R^{n+1}$. 
In Step~1(b) of Method~2, we use a fixed Borel measurable mapping $(M_*,\mathbf v_*):\R^{m+1}\to\mathcal H_n^I\times\mathbb S^n$ satisfying, for every $\mathbf d\in\R^{m+1}$ and $c>0$,
\begin{equation}\label{eq:test_selection}
(M_*(\mathbf d),\mathbf v_*(\mathbf d)) \in\operatorname*{arg\,min}_{M\in\mathcal H_n^I,\,\mathbf v\in\mathbb S^n} \mathbf v^\top M(\mathbf d)\mathbf v,\quad (M_*(c\mathbf d),\mathbf v_*(c\mathbf d)) =(M_*(\mathbf d),\mathbf v_*(\mathbf d)).
\end{equation}
The first condition selects an operator attaining $\tau(\mathbf d)$ and a corresponding unit eigenvector, as required in Step~1(b). 
The second ensures that positive rescaling leaves the selected pair unchanged.

For example, we may fix an ordering of $\mathcal H_n^I$ and select the first operator $M$ for which $\lambda_{\min}(M(\mathbf d))=\tau(\mathbf d)$. 
Among the unit eigenvectors of $M(\mathbf d)$ corresponding to this eigenvalue, we may choose the lexicographically smallest one. That is, we minimize the first coordinate, then minimize the second among the remaining vectors, and so on. 
Section~\ref{sec:cfep_selection} of the Supplemental Material verifies that this rule is Borel measurable and satisfies \eqref{eq:test_selection}. 
The proof below applies to any such rule.

\medskip
\noindent (iii) \textit{Convergence of the sample statistics.}
Recall that $\hat T_N$ is the full-sample statistic in~\eqref{eq:emp_stat} and $\hat T_{b,N}^*$ is the permutation statistic in Step~2(b) of Method~1 (PPP). We write $\hat Q_{b,N}$ for the sample-split statistic $\hat Q_b$ in Step~1(d) of Method~2 (CFEP).
We next show that, for each fixed $b$, under either $\mathrm H_0$ or $\mathrm H_{1,n}$,
\begin{equation}\label{eq:test_limits}
 \hat T_N\xrightarrow{p}T,\qquad
 \hat T_{b,N}^*\xrightarrow{p}0,\qquad
 \hat Q_{b,N}\xrightarrow{p}T\quad\text{as }N\to\infty.
\end{equation}
To prove the first convergence in~\eqref{eq:test_limits}, recall that
\begin{equation}\label{eq:test_full_sample}
 \hat{\boldsymbol\delta}_N
 =\frac1{N_2}\sum_{j=1}^{N_2}\boldsymbol\psi(Y_j)
  -\frac1{N_1}\sum_{i=1}^{N_1}\boldsymbol\psi(X_i),\qquad
 \hat T_N=\tau(\hat{\boldsymbol\delta}_N).
\end{equation}
The weak law of large numbers gives $\hat{\boldsymbol\delta}_N\xrightarrow{p}\boldsymbol\delta$ as $N\to\infty$. Since $\tau$ is continuous, the continuous mapping theorem gives $\hat T_N\xrightarrow{p}\tau(\boldsymbol\delta)=T$ as $N\to\infty$.

For the second convergence in~\eqref{eq:test_limits}, let $(Z_1,\ldots,Z_N)=(X_1,\ldots,X_{N_1},Y_1,\ldots,Y_{N_2})$ and $\mathcal F_N=\sigma(Z_1,\ldots,Z_N)$. The pooled vectors $\boldsymbol\psi(Z_i)$ have sample mean $\overline{\boldsymbol\psi}_N=\frac1N\sum_{i=1}^N\boldsymbol\psi(Z_i)$ and sample covariance matrix $S_{\psi,N}=\frac1{N-1}\sum_{i=1}^N(\boldsymbol\psi(Z_i)-\overline{\boldsymbol\psi}_N)(\boldsymbol\psi(Z_i)-\overline{\boldsymbol\psi}_N)^\top$.

Let $\mathcal A=\{A\subseteq\{1,\ldots,N\}:|A|=N_1\}$. In replication $b$ of Method~1, denote the index sets of $\mathcal X_b^*$ and $\mathcal Y_b^*$ by $A_b$ and $A_b^{\mathrm c}$, respectively. The group means are $\overline{\boldsymbol\psi}_{X,b}^*=N_1^{-1}\sum_{i\in A_b}\boldsymbol\psi(Z_i)$ and $\overline{\boldsymbol\psi}_{Y,b}^*=N_2^{-1}\sum_{i\in A_b^{\mathrm c}}\boldsymbol\psi(Z_i)$. Conditional on $\mathcal F_N$, $A_b$ is uniform on $\mathcal A$. Thus, by simple random sampling without replacement, $\E[\overline{\boldsymbol\psi}_{X,b}^*\mid\mathcal F_N]=\overline{\boldsymbol\psi}_N$ and $\operatorname{Cov}(\overline{\boldsymbol\psi}_{X,b}^*\mid\mathcal F_N)=\frac{N_2}{N_1N}S_{\psi,N}$.
The identity $N_1\overline{\boldsymbol\psi}_{X,b}^*+N_2\overline{\boldsymbol\psi}_{Y,b}^*=N\overline{\boldsymbol\psi}_N$ gives
$\hat{\boldsymbol\delta}_{b,N}^*=\overline{\boldsymbol\psi}_{Y,b}^*-\overline{\boldsymbol\psi}_{X,b}^*=\frac{N}{N_2}\big(\overline{\boldsymbol\psi}_N-\overline{\boldsymbol\psi}_{X,b}^*\big)$.
Since $\overline{\boldsymbol\psi}_N$ is $\mathcal F_N$-measurable, it follows that $\E[\hat{\boldsymbol\delta}_{b,N}^*\mid\mathcal F_N]=\mathbf0$ and
$\operatorname{Cov}(\hat{\boldsymbol\delta}_{b,N}^*\mid\mathcal F_N)=\left(\frac{N}{N_2}\right)^2 \operatorname{Cov}(\overline{\boldsymbol\psi}_{X,b}^*\mid\mathcal F_N)=a_N^{-2}S_{\psi,N}$.
Since the conditional mean is zero, taking traces and then expectations gives
\begin{align*}
 \E\big\|\hat{\boldsymbol\delta}_{b,N}^*\big\|^2
 &=a_N^{-2}\E[\operatorname{tr}(S_{\psi,N})]
 =\frac{a_N^{-2}}{N-1}\E\left[\sum_{i=1}^N\|\boldsymbol\psi(Z_i)\|^2
                          -N\|\overline{\boldsymbol\psi}_N\|^2\right]\\
 &\le a_N^{-2}
 \frac{N_1\E\|\boldsymbol\psi(\xi)\|^2+N_2\E\|\boldsymbol\psi(\eta)\|^2}{N-1}
 \longrightarrow0\quad\text{as }N\to\infty.
\end{align*}
Both equalities use $\operatorname{tr}(\mathbf u\mathbf u^\top)=\|\mathbf u\|^2$. The second also uses $\sum_{i=1}^N\boldsymbol\psi(Z_i)=N\overline{\boldsymbol\psi}_N$. For the inequality, we drop $-N\|\overline{\boldsymbol\psi}_N\|^2$. By~\eqref{eq:test_psi_tau}, $\|\boldsymbol\psi(x)\|^2$ is a polynomial of degree $2(m+s)$. Under the assumptions of Theorem~\ref{thm:st_unified}, $\E|\xi|^{2(m+s)}+\E|\eta|^{2(m+s)}<\infty$, so both expectations are finite. The bound is $O(N^{-1})$ since $a_N^2/N\to\ell(1-\ell)>0$ as $N\to\infty$.

Thus $\hat{\boldsymbol\delta}_{b,N}^*$ converges to $\mathbf0$ in mean square and hence in probability. Applying the continuous mapping theorem to $\tau$, we obtain $\hat T_{b,N}^*=\tau(\hat{\boldsymbol\delta}_{b,N}^*)\xrightarrow{p}\tau(\mathbf0)=0$ as $N\to\infty$.

To prove the third convergence in~\eqref{eq:test_limits}, consider half $j$ of split $b$ in Method~2, where $j=1,2$. Conditional on the index sets defining $\mathcal D_{j,b}$, the selected $X_i$'s are i.i.d.\ copies of $\xi$ and the selected $Y_i$'s are i.i.d.\ copies of $\eta$, independently of the $X_i$'s. Since the half-sample sizes are fixed in advance, the conditional distribution of $\hat{\boldsymbol\delta}_{j,b,N}$ is the same for every choice of these index sets and thus equals its unconditional distribution. As both half-sample sizes tend to infinity, the weak law of large numbers gives $\hat{\boldsymbol\delta}_{j,b,N}\xrightarrow{p}\boldsymbol\delta$ for $j=1,2$ as $N\to\infty$.

Recall that $(\hat M_{1,b},\hat{\mathbf v}_{1,b})=(M_*(\hat{\boldsymbol\delta}_{1,b,N}),\mathbf v_*(\hat{\boldsymbol\delta}_{1,b,N}))$ in Step~1(b) of Method~2. Hence
\begin{align*}
 \tau(\hat{\boldsymbol\delta}_{2,b,N})
 &\le \hat Q_{b,N}
 =\hat{\mathbf v}_{1,b}^\top\hat M_{1,b}(\hat{\boldsymbol\delta}_{2,b,N})\hat{\mathbf v}_{1,b}
 =\tau(\hat{\boldsymbol\delta}_{1,b,N})-\hat{\mathbf v}_{1,b}^\top
     \hat M_{1,b}(\hat{\boldsymbol\delta}_{1,b,N}-\hat{\boldsymbol\delta}_{2,b,N})\hat{\mathbf v}_{1,b}\\
 &\le \tau(\hat{\boldsymbol\delta}_{1,b,N})-\tau(\hat{\boldsymbol\delta}_{1,b,N}-\hat{\boldsymbol\delta}_{2,b,N}).
\end{align*}
Both inequalities follow from $\tau(\mathbf d)=\min_{M\in\mathcal H_n^I,\,\mathbf v\in\mathbb S^n}\mathbf v^\top M(\mathbf d)\mathbf v$. The second equality follows from the linearity of $\hat M_{1,b}$ and \eqref{eq:test_selection} at $\hat{\boldsymbol\delta}_{1,b,N}$. By the continuous mapping theorem, both bounds converge in probability to $T$ as $N\to\infty$, since $\tau(\boldsymbol\delta)=T$ and $\tau(\mathbf0)=0$. This proves the third convergence in~\eqref{eq:test_limits}.

\subsubsection{Size Control under Different Distributions and Consistency}\label{sec:test_nonzero}

For each replication $b$, define $R_{b,N}^{\ppp}=\hat T_N-\hat T_{b,N}^*$ and $R_{b,N}^{\cfep}=\hat Q_{b,N}$. In this subsection, we suppress the superscript and write $R_{b,N}$ and $\hat p_{N,B}$ for the corresponding quantities of either method. By the definitions of the two $p$-values and~\eqref{eq:test_limits},
\[
 \hat p_{N,B}=\frac1B\sum_{b=1}^B\I{R_{b,N}\ge0},\qquad
 R_{b,N}\xrightarrow{p}T\quad\text{as }N\to\infty\text{ for each fixed }b.
\]
For the PPP method, the convergence follows from the first two assertions in~\eqref{eq:test_limits} by the continuous mapping theorem applied to the difference $\hat T_N-\hat T_{b,N}^*$. For the CFEP method, it is the third assertion in~\eqref{eq:test_limits}.

Consider first $\mathrm H_0$ with $\xi\overset{d}{\ne}\eta$. In this case, $T>0$ by \eqref{eq:test_null_sign}. Hence
\[
 \thickmuskip=2.5mu
 \E[1-\hat p_{N,B}] =\frac1B\sum_{b=1}^B\p(R_{b,N}<0) =\p(R_{1,N}<0) \le\p\big(|R_{1,N}-T|>T\big)\longrightarrow0\;\text{as }N\to\infty.
\]
The second equality follows since the replications are identically distributed. The inequality holds because $R_{1,N}<0$ implies $|R_{1,N}-T|>T$. The last probability tends to zero since $R_{1,N}\xrightarrow{p}T$ as $N\to\infty$. Thus Markov's inequality gives $\hat p_{N,B}\xrightarrow{p}1$ as $N\to\infty$.

Under $\mathrm H_{1,n}$, we have $T<0$. Similarly, $\E[\hat p_{N,B}]=\p(R_{1,N}\ge0)\to0$ and hence $\hat p_{N,B}\xrightarrow{p}0$ as $N\to\infty$. Both convergences in probability hold uniformly over $B\ge1$ since the distribution of $R_{1,N}$ does not depend on $B$.

Consequently, for every fixed $\alpha\in(0,1)$, the rejection probability tends to zero under $\mathrm H_0$ with $\xi\overset{d}{\ne}\eta$ and to one under $\mathrm H_{1,n}$ as $N\to\infty$. This proves \eqref{eq:size_PPP} and \eqref{eq:size_CFEP} when the two distributions differ and establishes \eqref{eq:consis} for both methods.

\subsubsection{Size Control under Identical Distributions}\label{sec:test_equal}

It remains to prove \eqref{eq:size_PPP} and \eqref{eq:size_CFEP} when $\xi\overset{d}{=}\eta$. We consider the two methods separately.

\medskip
\noindent (i) \textit{The PPP method.}
For the pooled sample, define $f_N:\mathcal A\to\R$ by
\[
 f_N(A)=\tau\left(\frac1{N_2}\sum_{i\in A^{\mathrm c}}\boldsymbol\psi(Z_i)
                 -\frac1{N_1}\sum_{i\in A}\boldsymbol\psi(Z_i)\right).
\]
With $A_{\mathrm{obs}}=\{1,\ldots,N_1\}$, we have $\hat T_N=f_N(A_{\mathrm{obs}})$ and $\hat T_{b,N}^*=f_N(A_b)$ for $b=1,\ldots,B$.

For any fixed $A\in\mathcal A$, let $\pi$ be a permutation of $\{1,\ldots,N\}$ such that $\pi(A_{\mathrm{obs}})=A$. Then
\[
 \thinmuskip=1.5mu
 (\hat T_N,\hat T_{1,N}^*,\ldots,\hat T_{B,N}^*) \overset{d}{=}(f_N(A),f_N(\pi(A_1)),\ldots,f_N(\pi(A_B))) \overset{d}{=}(f_N(A),\hat T_{1,N}^*,\ldots,\hat T_{B,N}^*).
\]
For the first equality in distribution, replace each $Z_i$ by $Z_{\pi(i)}$. This replaces $f_N(C)$ by $f_N(\pi(C))$ for every $C\in\mathcal A$ and preserves the joint distribution since the pooled observations are i.i.d.\ and independent of the random partitions. The second equality follows since $\pi(A_1),\ldots,\pi(A_B)$ are again independent uniform draws from $\mathcal A$.

Let $A_0$ be uniform on $\mathcal A$ and independent of the observations and the $B$ random partitions. Averaging the preceding equality over $A\in\mathcal A$ gives
$(\hat T_N,\hat T_{1,N}^*,\ldots,\hat T_{B,N}^*) \overset{d}{=}(f_N(A_0),f_N(A_1),\ldots,f_N(A_B))$.
Conditional on $\mathcal F_N$, the $B+1$ statistics on the right are i.i.d.\ since $A_0,\ldots,A_B$ are independent uniform draws from $\mathcal A$. Hence $f_N(A_0),\allowbreak \ldots,f_N(A_B)$ are exchangeable.

For $i=0,\ldots,B$, let $K_i=\sum_{j=0}^B\I{f_N(A_j)\le f_N(A_i)}$. For every $k\in\{1,\ldots,B+1\}$, we have $\sum_{i=0}^B\I{K_i\le k}\le k$.

By exchangeability, we have
$\p(K_0\le k)=\frac1{B+1}\allowbreak\E\big[\sum_{i=0}^B\I{K_i\le k}\big] \le\frac{k}{B+1}$.
By the joint distribution of $f_N(A_0),\ldots,f_N(A_B)$ established above, $K_0\overset{d}{=}1+B\hat p_{N,B}^{\ppp}$. Thus, for every fixed $\alpha\in(0,1)$,
\[
 \p\big(\hat p_{N,B}^{\ppp}\le\alpha\big)
 =\p\big(K_0\le1+\lfloor B\alpha\rfloor\big)
 \le\frac{1+\lfloor B\alpha\rfloor}{B+1}
 \le\alpha+\frac{1-\alpha}{B+1},
\]
where $\lfloor x\rfloor=\max\{k\in\Z:k\le x\}$. Letting $B\to\infty$ proves \eqref{eq:size_PPP}.\par

\medskip
\noindent (ii) \textit{The CFEP method.}
We first state two lemmas used in the proof of \eqref{eq:size_CFEP}. See Sections~\ref{sec:cfep_gaussian_proof} and~\ref{sec:cfep_split_proof} of the Supplemental Material for their respective proofs.

\begin{lemma}[A Gaussian Probability Bound]\leavevmode\label{lem:cfep_gaussian}%
Let $r\ge1$ be an integer and $\mathcal K$ a nonempty compact subset of $\R^r$. Suppose that $\boldsymbol\beta_*:\R^r\to\mathcal K$ is a Borel measurable selection rule satisfying, for all $\mathbf u\in\R^r$ and $c>0$,
\begin{equation}\label{eq:cd_opt}
 \boldsymbol\beta_*(\mathbf u)\in\operatorname*{arg\,min}_{\mathbf b\in\mathcal K}
                      \mathbf b^\top\mathbf u,\qquad
 \boldsymbol\beta_*(c\mathbf u)=\boldsymbol\beta_*(\mathbf u).
\end{equation}
Let $\mathbf Z$ and $\mathbf C$ be independent random vectors with the standard normal distribution $\gamma$ on $\R^r$. Define $g:\R^r\times\R^r\to\R$, $J:\R^r\times\R^r\to\{0,1\}$ and $h:\R^r\to[0,1]$ by
\begin{align}
 g(\mathbf x,\mathbf y)
 &=\big[\boldsymbol\beta_*(\mathbf x+\mathbf y)\big]^\top(\mathbf x-\mathbf y),
 \qquad J(\mathbf x,\mathbf y)=\I{g(\mathbf x,\mathbf y)\ge0},\label{eq:cd_g}\\*
 h(\mathbf x)&=\int_{\R^r}J(\mathbf x,\mathbf y)\diff\gamma(\mathbf y)
 =\p\big(g(\mathbf x,\mathbf C)\ge0\big).\label{eq:cd_h}
\end{align}
Let $\Phi:\R\to[0,1]$ denote the standard normal distribution function. Then
\begin{equation}\label{eq:cd_bound}
 \p\big(h(\mathbf Z)\le\alpha\big)\le\alpha\qquad\text{for every }0<\alpha\le\Phi(-\sqrt{2r}).
\end{equation}
\end{lemma}

\begin{lemma}[Joint Convergence under Random Sample Splitting]\label{lem:cfep_split}
Let $\mathbf W_1,\ldots,\mathbf W_N$ be i.i.d.\ random vectors in $\R^r$ with mean $\mathbf0$ and finite covariance matrix $\Omega$. Split the indices uniformly at random into two groups of equal size (if $N$ is odd, the group sizes differ by one). Perform two such splits independently of each other and of the observations. Denote the full-sample mean by $\overline{\mathbf W}$ and the mean in group $j$ of split $b$ by $\overline{\mathbf W}_{j,b}$, $j,b=1,2$. Then
\begin{align*}
 &\sqrt N\big(\overline{\mathbf W},\overline{\mathbf W}_{1,1},\overline{\mathbf W}_{2,1},
       \overline{\mathbf W}_{1,2},\overline{\mathbf W}_{2,2}\big)\\
 &\qquad\xrightarrow{d}
   (\mathbf G_0,\mathbf G_0+\mathbf G_1,\mathbf G_0-\mathbf G_1,
    \mathbf G_0+\mathbf G_2,\mathbf G_0-\mathbf G_2)\quad\text{as }N\to\infty,
\end{align*}
where $\mathbf G_0,\mathbf G_1,\mathbf G_2$ are independent $\mathcal{N}_r(\mathbf0,\Omega)$ random vectors.
\end{lemma}

We now turn to the proof of \eqref{eq:size_CFEP}. With $\boldsymbol\psi$ as in~\eqref{eq:test_psi_tau}, let $\boldsymbol\mu_\psi=\E[\boldsymbol\psi(\xi)]$, $\Sigma_\psi=\operatorname{Cov}(\boldsymbol\psi(\xi))$ and $r=\operatorname{rank}(\Sigma_\psi)$.

If $r=0$, then $\boldsymbol\psi(\xi)=\boldsymbol\psi(\eta)=\boldsymbol\mu_\psi$ almost surely. Hence $\hat{\boldsymbol\delta}_{j,b,N}=\mathbf0$ for $j=1,2$ and every $b$ almost surely. It follows that $\hat Q_{b,N}=0$ for every $b$ and $\hat p_{N,B}^{\cfep}=1$ almost surely, which proves \eqref{eq:size_CFEP} in this case.

Suppose henceforth that $r\ge1$. Since $\Sigma_\psi$ is positive semidefinite of rank $r$, we may write $\Sigma_\psi=LL^\top$, where $L$ is an $(m+1)\times r$ matrix of full column rank. Define $L^+=(L^\top L)^{-1}L^\top$. For each $\mathbf u$ orthogonal to the column space of $L$,
$\E\big[\{\mathbf u^\top(\boldsymbol\psi(\xi)-\boldsymbol\mu_\psi)\}^2\big]=\mathbf u^\top\Sigma_\psi\mathbf u=\|L^\top\mathbf u\|^2=0$.
Applying this equality to a basis of the orthogonal complement shows that $\boldsymbol\psi(\xi)-\boldsymbol\mu_\psi$ is in the column space of $L$ almost surely. The same holds for $\eta$. Since $\boldsymbol\mu_\psi$ cancels in each difference of sample means and $LL^+$ is the orthogonal projection onto the column space of $L$, we have, almost surely, for each $b$,
\begin{equation}\label{eq:cd_projection}
 LL^+\hat{\boldsymbol\delta}_N=\hat{\boldsymbol\delta}_N,\qquad
 LL^+\hat{\boldsymbol\delta}_{j,b,N}=\hat{\boldsymbol\delta}_{j,b,N},\quad j=1,2.
\end{equation}

Define
\begin{equation}\label{eq:cd_standardized}
 \mathbf Z_N=a_NL^+\hat{\boldsymbol\delta}_N,\qquad
 \mathbf U_{j,b,N}=a_NL^+\hat{\boldsymbol\delta}_{j,b,N},
 \quad j=1,2,\quad b=1,\ldots,B.
\end{equation}

To evaluate the mean squared error of $\hat p_{N,B}^{\cfep}$, it suffices to consider two independent splits of the same samples. We claim that, jointly for $b=1,2$,
\begin{equation}\label{eq:cd_clt}
 (\mathbf Z_N,\mathbf U_{1,b,N},\mathbf U_{2,b,N})
 \xrightarrow{d}(\mathbf Z,\mathbf Z+\mathbf C_b,\mathbf Z-\mathbf C_b)
 \quad\text{as }N\to\infty,
\end{equation}
where $\mathbf Z,\mathbf C_1,\mathbf C_2$ are independent $\mathcal{N}_r(\mathbf0,I_r)$ random vectors.

To prove \eqref{eq:cd_clt}, apply Lemma~\ref{lem:cfep_split} separately to the two samples
\[
 \mathbf W_i^X=L^+(\boldsymbol\psi(X_i)-\boldsymbol\mu_\psi),\; i=1,\ldots,N_1,\qquad
 \mathbf W_i^Y=L^+(\boldsymbol\psi(Y_i)-\boldsymbol\mu_\psi),\; i=1,\ldots,N_2.
\]
Each vector has mean $\mathbf0$ and covariance matrix $L^+\Sigma_\psi(L^+)^\top=(L^+L)(L^+L)^\top=I_r$, since $\Sigma_\psi=LL^\top$ and $L^+L=I_r$. As in the lemma, let $\overline{\mathbf W}^X$ and $\overline{\mathbf W}_{j,b}^X$ denote the full-sample mean and the mean over half $j$ of split $b$, respectively, and similarly for $\mathcal Y$.

By Lemma~\ref{lem:cfep_split} and the independence of the two samples and their splits, we have, jointly for $b=1,2$,
\begin{align*}
 \sqrt{N_1}\big(\overline{\mathbf W}^X,
   \overline{\mathbf W}_{1,b}^X,\overline{\mathbf W}_{2,b}^X\big)
 &\xrightarrow{d}\big(\mathbf G_0^X,
   \mathbf G_0^X+\mathbf G_b^X,
   \mathbf G_0^X-\mathbf G_b^X\big),\\*
 \sqrt{N_2}\big(\overline{\mathbf W}^Y,
   \overline{\mathbf W}_{1,b}^Y,\overline{\mathbf W}_{2,b}^Y\big)
 &\xrightarrow{d}\big(\mathbf G_0^Y,
   \mathbf G_0^Y+\mathbf G_b^Y,
   \mathbf G_0^Y-\mathbf G_b^Y\big)\quad\text{as }N\to\infty,
\end{align*}
where $\mathbf G_0^X,\mathbf G_1^X,\mathbf G_2^X,\mathbf G_0^Y,\mathbf G_1^Y,\mathbf G_2^Y$ are independent $\mathcal{N}_r(\mathbf0,I_r)$ random vectors.

Define $\mathbf Z=\sqrt\ell\,\mathbf G_0^Y-\sqrt{1-\ell}\,\mathbf G_0^X,$ $\mathbf C_b=\sqrt\ell\,\mathbf G_b^Y-\sqrt{1-\ell}\,\mathbf G_b^X,\ b=1,2$.
The three vectors are independent since each is a function of a different pair of independent Gaussian vectors. Each has mean $\mathbf0$ and covariance matrix $\ell I_r+(1-\ell)I_r=I_r$.

By \eqref{eq:test_full_sample} and \eqref{eq:cd_standardized}, $\mathbf Z_N=a_N(\overline{\mathbf W}^Y-\overline{\mathbf W}^X)$ and $\mathbf U_{j,b,N}=a_N(\overline{\mathbf W}_{j,b}^Y-\overline{\mathbf W}_{j,b}^X)$ for $j,b=1,2$. Since $a_N/\sqrt{N_2}=\sqrt{N_1/N}\to\sqrt\ell$ and $a_N/\sqrt{N_1}=\sqrt{N_2/N}\to\sqrt{1-\ell}$ as $N\to\infty$, \eqref{eq:cd_clt} follows from the preceding joint convergence and Slutsky's theorem.

We next express $\I{\hat Q_{b,N}\ge0}$ in terms of $J$ in Lemma~\ref{lem:cfep_gaussian}. Let $\mathbf e_1,\ldots,\mathbf e_r$ be the standard basis of $\R^r$ and define $\boldsymbol\beta:\mathcal H_n^I\times\mathbb S^n\to\R^r$ by
$\boldsymbol\beta(M,\mathbf v)= (\mathbf v^\top M(L\mathbf e_1)\mathbf v,\ldots,\allowbreak \mathbf v^\top M(L\mathbf e_r)\mathbf v)^\top$.
By the linearity of $M$, for any $\mathbf u=(u_1,\ldots,u_r)^\top\in\R^r$,
$\mathbf v^\top M(L\mathbf u)\mathbf v=\allowbreak\sum_{j=1}^r u_j\mathbf v^\top M(L\mathbf e_j)\mathbf v=\big[\boldsymbol\beta(M,\mathbf v)\big]^\top\mathbf u$.
Let $\mathcal K=\{\boldsymbol\beta(M,\mathbf v):M\in\mathcal H_n^I,\ \mathbf v\in\mathbb S^n\}$. For each fixed $M$, $\boldsymbol\beta(M,\mathbf v)$ is continuous in $\mathbf v$. Thus $\mathcal K$ is compact as a finite union of compact sets.

Define $\boldsymbol\beta_*:\R^r\to\mathcal K$ by $\boldsymbol\beta_*(\mathbf u)=\boldsymbol\beta(M_*(L\mathbf u),\mathbf v_*(L\mathbf u))$. By \eqref{eq:test_selection}, $\boldsymbol\beta_*$ is Borel measurable and $\boldsymbol\beta_*(c\mathbf u)=\boldsymbol\beta_*(\mathbf u)$ for all $c>0$. By the preceding identity and \eqref{eq:test_selection} at $\mathbf d=L\mathbf u$,
\[
 \big[\boldsymbol\beta_*(\mathbf u)\big]^\top\mathbf u
 =\min_{M\in\mathcal H_n^I,\,\mathbf v\in\mathbb S^n}\mathbf v^\top M(L\mathbf u)\mathbf v
 =\min_{\mathbf b\in\mathcal K}\mathbf b^\top\mathbf u .
\]
Thus $\boldsymbol\beta_*$ satisfies \eqref{eq:cd_opt}. Let $J$ and $h$ be as in \eqref{eq:cd_g} and \eqref{eq:cd_h} for this choice of $\boldsymbol\beta_*$.

By \eqref{eq:cd_projection} and \eqref{eq:cd_standardized}, $L\mathbf U_{j,b,N}=a_N\hat{\boldsymbol\delta}_{j,b,N}$ almost surely for $j=1,2$. Hence
\[
 a_N\hat Q_{b,N} =\hat{\mathbf v}_{1,b}^\top\hat M_{1,b}(L\mathbf U_{2,b,N})\hat{\mathbf v}_{1,b} =\big[\boldsymbol\beta(\hat M_{1,b},\hat{\mathbf v}_{1,b})\big]^\top\mathbf U_{2,b,N} =\big[\boldsymbol\beta_*(\mathbf U_{1,b,N})\big]^\top\mathbf U_{2,b,N}.
\]
The last equality follows from \eqref{eq:test_selection} since multiplying $\hat{\boldsymbol\delta}_{1,b,N}$ by $a_N>0$ leaves the selected pair unchanged. Thus, by \eqref{eq:cd_g},
\begin{equation}\label{eq:cd_stat}
 J_{b,N}:=\I{\hat Q_{b,N}\ge0}
 =J\left(\frac{\mathbf U_{1,b,N}+\mathbf U_{2,b,N}}2,
          \frac{\mathbf U_{1,b,N}-\mathbf U_{2,b,N}}2\right).
\end{equation}

By \eqref{eq:cd_clt} and the continuous mapping theorem, we have, jointly for $b=1,2$,
\[
 \left(\mathbf Z_N,\frac{\mathbf U_{1,b,N}+\mathbf U_{2,b,N}}2,
                    \frac{\mathbf U_{1,b,N}-\mathbf U_{2,b,N}}2\right)
 \xrightarrow{d}(\mathbf Z,\mathbf Z,\mathbf C_b)\quad\text{as }N\to\infty.
\]
Let $D_{b,N}=J_{b,N}-h(\mathbf Z_N)$ for $b=1,\ldots,B$. For $b=1,2$, let $J_b=J(\mathbf Z,\mathbf C_b)$ and $D_b=J_b-h(\mathbf Z)$. By Lemma~\ref{lem:cfep_continuity} of the Supplemental Material, $J$ is continuous at $(\mathbf Z,\mathbf C_b)$ almost surely for $b=1,2$ and $h$ is continuous at $\mathbf Z$ almost surely. Thus, by \eqref{eq:cd_stat} and the continuous mapping theorem,
\begin{equation}\label{eq:cd_joint}
 \big(h(\mathbf Z_N),D_{1,N},D_{2,N}\big)
 \xrightarrow{d}\big(h(\mathbf Z),D_1,D_2\big)\quad\text{as }N\to\infty.
\end{equation}

Since the product is continuous and bounded on $[-1,1]^2$ and $|D_{b,N}|\le1$, we obtain
\[
 \E[D_{1,N}D_{2,N}]\ \longrightarrow\
 \E[D_1D_2]=\E\big[\E[D_1\mid\mathbf Z]\E[D_2\mid\mathbf Z]\big]=0\quad\text{as }N\to\infty.
\]
The first equality follows since $\mathbf C_1$ and $\mathbf C_2$ are independent of each other and of $\mathbf Z$, so that $D_1$ and $D_2$ are conditionally independent given $\mathbf Z$. For the second, \eqref{eq:cd_h} gives $\E[J_b\mid\mathbf Z]=h(\mathbf Z)$ and hence $\E[D_b\mid\mathbf Z]=0$.

Since the splits are i.i.d.\ given the samples and $\mathbf Z_N$ depends only on the samples, the $D_{b,N}$'s are exchangeable. Thus, for $B\ge2$, using $\hat p_{N,B}^{\cfep}=B^{-1}\sum_{b=1}^B J_{b,N}$, we obtain
\begin{align}
 &\E\big[(\hat p_{N,B}^{\cfep}-h(\mathbf Z_N))^2\big]
 =\frac1{B^2}\sum_{b=1}^B\sum_{k=1}^B\E[D_{b,N}D_{k,N}]
 =\frac1B\E[D_{1,N}^2]
   +\frac{B-1}{B}\E[D_{1,N}D_{2,N}]\notag\\
 &\qquad\le\frac1B+\big|\E[D_{1,N}D_{2,N}]\big|\longrightarrow0\quad\text{as }N,B\to\infty.
 \label{eq:cd_square}
\end{align}
It follows from \eqref{eq:cd_joint}, \eqref{eq:cd_square} and Slutsky's theorem that $\hat p_{N,B}^{\cfep}\xrightarrow{d}h(\mathbf Z)$ as $N,B\to\infty$.

Finally, for any fixed $0<\alpha\le\Phi(-\sqrt{2r})$, we obtain
\[
 \limsup_{N,B\to\infty}\p\big(\hat p_{N,B}^{\cfep}\le\alpha\big)
 \le\p\big(h(\mathbf Z)\le\alpha\big)\le\alpha .
\]
The first inequality follows from the Portmanteau theorem since $(-\infty,\alpha]$ is closed, and the second follows from Lemma~\ref{lem:cfep_gaussian}.
Since $r\le m+1$, taking $\alpha_0=\Phi(-\sqrt{2(m+1)})$ gives \eqref{eq:size_CFEP} and completes the proof.\qed

\beginsupplement

\begin{center}
    SUPPLEMENT TO ``MOMENT CHARACTERIZATIONS AND NONPARAMETRIC TESTING FOR STOCHASTIC ORDERS''
\end{center}

\section{Moment Representations of the Normalized Difference Sequences}\label{sec:prob_rep}

In this section, we derive moment representations for the normalized difference sequences $\boldsymbol{\delta}^{(s)}$ and $\boldsymbol{\gamma}^{(s)}$ for any positive integer $s$ under the conditions in Theorems~\ref{thm:st_unified} and \ref{thm:trig_moment_charac}. These representations bridge the moment problems and the stochastic orders.

\subsection{Moment Representation for the Hausdorff and Stieltjes Cases}
\label{sec:prob_rep_general}

\begin{proposition}
\label{prop:prob_rep_general}
Let $s$ be a positive integer.
Suppose that $\xi$ and $\eta$ are supported on $I$, where $I$ denotes either $[0, 1]$ or $[0, +\infty)$.
Then, the $s$-th order normalized difference sequence $\boldsymbol{\delta}^{(s)}$ coincides with the moment sequence of the signed measure with density $\phi_s(t)$ defined in \eqref{eq:phi_s_def}.
That is, the identity \eqref{eq:phi_s_repre} holds.
\end{proposition}

\begin{proof}
We only prove the result for $I=[0,+\infty)$; the case $I=[0,1]$ can be treated analogously. For any $y \geq 0$ and for any integers $k \ge 0$ and $s \ge 1$, applying the change of variables $t = uy$ yields the identity
\begin{equation*}
    \int_{0}^{y} t^k (y-t)^{s-1} \diff t
    = \int_0^1 (uy)^k (y - uy)^{s - 1} y \diff u
    = y^{k+s} \int_0^1 u^k (1-u)^{s-1} \diff u.
\end{equation*}
Using the Euler Beta integral $\int_0^1 u^k (1-u)^{s-1} \diff u = \frac{k!(s-1)!}{(k+s)!}$, we can deduce that
\begin{equation}
    \label{eq:moment_identity}
    y^{k+s}
    = \frac{(k+s)!}{k!(s-1)!} \int_{0}^{y} t^k (y-t)^{s-1} \diff t
    = \frac{(k+s)!}{k!(s-1)!} \int_{0}^{\infty} t^k [(y-t)_+]^{s-1} \diff t.
\end{equation}
Applying \eqref{eq:moment_identity} to the random variable $\eta$, taking the expectation on both sides, and using the Fubini-Tonelli theorem
yields
\begin{equation*}
    \mathbb{E}[\eta^{k+s}]
    = \mathbb{E}\left[ \frac{(k+s)!}{k!(s-1)!} \int_{0}^{\infty} t^k [(\eta-t)_+]^{s-1} \diff t \right]
    = \frac{(k+s)!}{k!(s-1)!} \int_{0}^{\infty} t^k \mathbb{E}[((\eta-t)_+)^{s-1}] \diff t.
\end{equation*}
Similarly, the same expression can be derived for $\xi$.
Substituting these expressions into~\eqref{eq:s_seq_def} gives
\begin{align*}
    \delta_k^{(s)}
    &= \frac{k!}{(k+s)!}\! \left[ \frac{(k+s)!}{k!(s-1)!} \!\int_{0}^{\infty}\!\!\! t^k \mathbb{E}\![((\eta-t)_+)^{s-1}] \!\diff t \!-\! \frac{(k+s)!}{k!(s-1)!} \!\int_{0}^{\infty}\!\!\! t^k \mathbb{E}\![((\xi-t)_+)^{s-1}] \!\diff t \right] \\
    &= \int_{0}^{\infty} t^k \left[ \frac{1}{(s-1)!} \left( \mathbb{E}[((\eta-t)_+)^{s-1}] - \mathbb{E}[((\xi-t)_+)^{s-1}] \right) \right] \diff t = \int_{0}^{\infty} t^k \phi_s(t) \diff t.
\end{align*}
This completes the proof of \eqref{eq:phi_s_repre}.
\end{proof}

\subsection{Moment Representation for the Hamburger Case}

For any integer $s\ge1$ and any $x,t\in\R$, we have
$((x-t)_+)^{s-1}=(x-t)^{s-1}+(-1)^s{(t-x)^{s-1}}\I{x\le t}$.
When $s=1$, the identity reads $\I{x>t}=1-\I{x\le t}$. Applying it to $\eta$ and $\xi$ in \eqref{eq:phi_s_def} yields
\begin{equation}\label{eq:phi_decomposition}
\phi_s(t) = P_s(t) + (-1)^s R_s(t),
\end{equation}
where $P_s:\R\to\R$ is the polynomial given by
\begin{equation}\label{eq:polynomial_part_def}
\begin{split}
P_s(t) :=& \frac{1}{(s-1)!} \left( \E[(\eta-t)^{s-1}] - \E[(\xi-t)^{s-1}] \right)\\
=&\frac{1}{(s-1)!}\sum_{j=0}^{s-1}\binom{s-1}{j}\big(\nu_j - \mu_j \big)(-t)^{s-1-j}
\end{split}
\end{equation}
and $R_s:\R\to\R$ is defined by
\begin{equation}\label{eq:remainder_part_def}
 R_s(t)=\frac{1}{(s-1)!}\left(\E[(t-\eta)^{s-1}\I{\eta\le t}]
                      -\E[(t-\xi)^{s-1}\I{\xi\le t}]\right).
\end{equation}
In particular, $P_1(t)=0$ and $R_1(t)=F_\eta(t)-F_\xi(t)$ for every $t\in\R$, including atoms of either distribution.

\begin{lemma}[Asymptotic Behavior of $\phi_s$]\leavevmode\label{lem:hamburger_phi_asymptotics}%
Let $s\ge1$ be an integer and suppose that $\xi$ and $\eta$ are supported on $\R$. For every integer $k\ge0$,
\[
 t^k\phi_s(t)\to0\quad\text{as }t\to\infty,\qquad
 |t|^kR_s(t)\to0\quad\text{as }t\to-\infty.
\]
If $\mu_j=\nu_j$ for $j=0,\ldots,s-1$, then $|t|^k\phi_s(t)\to0$ as $t\to-\infty$.
\end{lemma}

\begin{proof}
For $Z=\xi$ or $\eta$ and $t>0$, we have
\begin{align*}
 0\le t^k\E[((Z-t)_+)^{s-1}]
 &\le \E\big[|Z|^{k+s-1}\I{Z>t}\big],\\*
 0\le t^k\E[(-t-Z)^{s-1}\I{Z\le -t}]
 &\le \E\big[|Z|^{k+s-1}\I{Z\le -t}\big].
\end{align*}
Indeed, $t$ and $Z-t$ are bounded by $|Z|$ on $\{Z>t\}$, as are $t$ and $-t-Z$ on $\{Z\le -t\}$. Since $\E|Z|^{k+s-1}<\infty$, both upper bounds tend to zero as $t\to\infty$ by dominated convergence. The first two assertions now follow from \eqref{eq:phi_s_def} and \eqref{eq:remainder_part_def}, respectively. If the lower moments agree, \eqref{eq:polynomial_part_def} gives $P_s\equiv0$, so that $\phi_s=(-1)^sR_s$ by \eqref{eq:phi_decomposition}. This proves the last assertion.
\end{proof}

\begin{lemma}[Derivative Recursion for $\phi_s$]\label{lem:phi_derivative_recursion}
Let $s\ge2$ be an integer. Suppose that $\xi$ and $\eta$ are supported on $\R$. Then $\phi_s$ is locally absolutely continuous on $\R$, and $\phi_s'(t)=-\phi_{s-1}(t)$ for Lebesgue-a.e.\ $t\in\R$ when $s=2$ and for every $t\in\R$ when $s>2$.
\end{lemma}

\begin{proof}
For any $x,t\in\R$ and any integer $s\ge2$,
$\frac{((x-t)_+)^{s-1}}{(s-1)!} =\int_t^\infty\frac{((x-u)_+)^{s-2}}{(s-2)!}\diff u$.
When $s=2$, the integrand is $\I{x>u}$ by our convention. Applying Tonelli's theorem separately to $\eta$ and $\xi$ and subtracting the two finite integrals, we obtain from \eqref{eq:phi_s_def} that
$\phi_s(t)=\int_t^\infty\phi_{s-1}(u)\diff u$.
Thus $\phi_s$ is locally absolutely continuous and $\phi_s'(t)=-\phi_{s-1}(t)$ for Lebesgue-a.e.\ $t\in\R$. When $s\ge3$, the same integral representation for $\phi_{s-1}$ implies that $\phi_{s-1}$ is continuous. Hence the derivative identity holds for every $t\in\R$.
\end{proof}
\begin{remark}\leavevmode\label{rem:recursion}%
The same proof applies when $\xi$ and $\eta$ are supported on $[0,1]$ or $[0,\infty)$, with $\phi_s$ defined by \eqref{eq:phi_s_def} for all $t\in\R$.
\end{remark}

\begin{proposition}\label{prop:hamburger_phi_integrability}
Let $s\ge1$ be an integer and suppose that $\xi$ and $\eta$ are supported on $\R$. Then the following statements hold.

\noindent(i) If $\mu_j=\nu_j$ for $j=0,\ldots,s-1$, then $\phi_s\in L^1(\R)$ and \eqref{eq:phi_s_repre} holds.

\noindent(ii) If $\mu_j\ne\nu_j$ for some $j\in\{0,\ldots,s-1\}$, then $\phi_s\notin L^1(\R)$ and hence $\phi_s$ does not define a finite signed measure on $\R$.
\end{proposition}
\begin{proof}
We first prove (i). Since $\mu_j=\nu_j$ for $j=0,\ldots,s-1$, we have $P_s\equiv0$ and hence $\phi_s=(-1)^sR_s$ by \eqref{eq:phi_decomposition}. Fix an integer $k\ge0$. We use the two integral identities in the proof of Lemma~\ref{lem:phi_total_variation_bounds} of the Appendix. Applying \eqref{eq:Z_1} and \eqref{eq:Z_2} with $r=k$ to $\eta$ and $\xi$ separately gives
\begin{align*}
 \int_0^\infty t^k\phi_s(t)\diff t
 &=\frac{k!}{(k+s)!}\left(\E[(\eta_+)^{k+s}]-\E[(\xi_+)^{k+s}]\right),\\*
 \int_{-\infty}^0 t^k\phi_s(t)\diff t
 &=(-1)^{k+s}\int_{-\infty}^0 |t|^kR_s(t)\diff t
 =\frac{(-1)^{k+s}k!}{(k+s)!}
   \left(\E[(\eta_-)^{k+s}]-\E[(\xi_-)^{k+s}]\right).
\end{align*}
The first line uses \eqref{eq:phi_s_def}. On the negative half-line, $t^k=(-1)^k|t|^k$, and the last equality follows from \eqref{eq:remainder_part_def}. Both integrals are absolutely convergent since each is a difference of two finite integrals of nonnegative functions, up to a sign. In particular, taking $k=0$ gives $\phi_s\in L^1(\R)$. Adding the two integrals and using $x^{k+s}=(x_+)^{k+s}+(-1)^{k+s}(x_-)^{k+s}$ gives
$\int_\R t^k\phi_s(t)\diff t =\frac{k!}{(k+s)!}(\nu_{k+s}-\mu_{k+s})=\delta_k^{(s)}$,
as desired.

To prove (ii), let $j^*$ be the smallest $j\in\{0,\ldots,s-1\}$ for which $\mu_j\ne\nu_j$. By \eqref{eq:polynomial_part_def}, $P_s$ is a polynomial of degree $d=s-1-j^*\ge0$ with nonzero leading coefficient. Since $R_s(t)\to0$ as $t\to-\infty$ by Lemma~\ref{lem:hamburger_phi_asymptotics}, \eqref{eq:phi_decomposition} implies that $|\phi_s(t)|\ge C|t|^d$ for some $C>0$ and all sufficiently negative $t$. Thus $\phi_s\notin L^1(\R)$.
\end{proof}

\subsection{Lower Moment Constraints in the Hamburger Case}
\label{sec:appendix_lower_moment_constraints}

The following example illustrates why the lower moment constraints in the Hamburger case of Theorem~\ref{thm:st_unified} cannot be removed.

\begin{example}%
\label{rem:counterexample}
Consider the case $s=2$, and assume that $\xi$ and $\eta$ are normally distributed: $\xi \sim \mathcal{N}(0, 1)$ and $\eta \sim \mathcal{N}(1, 1)$.
Since $\xi \st \eta$, we must have $\xi \icx \eta$.
However, their first moments differ: $\mu_1 = 0 \neq 1 = \nu_1$.

To check the Hankel positive semidefiniteness, we compute the relevant moments: $\mu_2 = 1, \, \mu_3 = 0, \, \mu_4 = 3, \,  \nu_2 = 2, \, \nu_3 = 4,$ and $\nu_4 = 10.$
Using the definition in \eqref{eq:s_seq_def}, the normalized difference sequence $\delta_k^{(2)} = \frac{\nu_{k+2} - \mu_{k+2}}{(k+2)!/k!}$ is calculated as
$\delta_0^{(2)} =\frac{1}{2}, \, \delta_1^{(2)} = \frac{2}{3},$ and $\delta_2^{(2)} = \frac{7}{12}$.
Thus the Hankel matrix of order $n=1$ is given by
\[
    H_1(\boldsymbol{\delta}^{(2)}) = \begin{pmatrix} \delta_0^{(2)} & \delta_1^{(2)} \\ \delta_1^{(2)} & \delta_2^{(2)} \end{pmatrix}
    = \begin{pmatrix} 1/2 & 2/3 \\ 2/3 & 7/12 \end{pmatrix}.
\]
Since $\det(H_1) = -\frac{11}{72} < 0$,
$H_1(\boldsymbol{\delta}^{(2)})$ is not positive semidefinite.
This demonstrates that  in the Hamburger case, when the lower-order moments do not match, the Hankel positive semidefiniteness fails even though the increasing convex order is valid.
\end{example}

As illustrated in Example \ref{rem:counterexample}, when the lower moments do not match in the Hamburger case, the Hankel positive semidefiniteness fails to provide a complete characterization of $\icx$. Nonetheless, for the important special case $s=2$, an increasing convex comparison between two distributions with unequal first moments can be reduced to an increasing convex comparison of a corresponding pair of distributions with matching first moments.

\begin{proposition}[Reduction of $\icx$ with Unequal First Moments to $\icx$ of a Corresponding Pair of Distributions with Matching First Moments]\label{prop_reduction_icx_cx}
Suppose that $\xi$ and $\eta$ are supported on $\R$ and that $\mu_1 < \nu_1$.
Define the left truncated random variable $\xi^* := \max\{\xi, t^*\}$, where $t^*$ is chosen such that $\E[\max\{\xi, t^*\}] = \E[\eta]$.
Then $\xi \icx \eta$ if and only if $\xi^* \icx \eta$.
\end{proposition}

\begin{proof}
We first prove the necessity part. Assume that $\xi \icx \eta$.
To show $\xi^* \icx \eta$, it is equivalent to prove $\SL_1(\xi^*; t) \le \SL_1(\eta; t)$ for all $t \in \mathbb{R}$.

For any $t \ge t^*$, it holds that ${(\xi^* - t)}_+ = {(\xi - t)}_+$. Then we can obtain
$\SL_1(\xi^*; t) = \E[{(\xi^* - t)}_+] = \E[{(\xi - t)}_+] = \SL_1(\xi; t) \le \SL_1(\eta; t)$,
where the last inequality holds because $\xi\icx\eta$.
For any $t < t^*$, we have ${(\xi^* - t)}_+ = \xi^* - t$, which in turn implies
$\SL_1(\xi^*; t) = \E[{(\xi^* - t)}_+] = \E[\xi^* - t] = \E[\eta] - t \leq \SL_1(\eta; t)$.
Thus the necessity is proved.

Next, we prove the sufficiency part. Assume that $\xi^* \icx \eta$. Then we have $\xi^* \le_{\text{2-cx}} \eta$ because $\E[\xi^*]=\E[\eta]$. Furthermore,
since $\xi^* = \max\{\xi, t^*\} \ge \xi$ holds pointwise, we obtain $\xi \st \xi^*$. Hence we have $\xi \st \xi^* \le_{\text{2-cx}} \eta$.
Applying the result (a) of Theorem 4.A.6 of~\cite{shaked2007stochastic} yields $\xi \icx  \eta$.
This completes the proof.
\end{proof}

\subsection{Trigonometric Moment Representations}

\begin{proposition}\label{prop:fourier_coefficients_interpretation}
    Under the assumption of Theorem~\ref{thm:trig_moment_charac}, the normalized difference sequence $\boldsymbol{\gamma}^{(s)}$ coincides with the trigonometric moments of the signed density $\phi_s$ defined in \eqref{eq:phi_s_def}.
    That is, \eqref{eq:trig_moment_phi_s} holds.
\end{proposition}
\begin{proof}
    The proof for the case $k = 0$ is trivial, and we consider the case $k \neq 0$ in the following.
    We start with the proof for $s = 1$.
    For $k \neq 0$, applying integration by parts yields
    \begin{align*}
        \nu_k^\triangle - \mu_k^\triangle
        &= \int_0^{2\pi}\! e^{\text{i}kt} \diff [F_\eta(t) - F_\xi(t)] = - \int_0^{2\pi}\! [F_\eta(t) - F_\xi(t)] \diff e^{\text{i}kt}= \text{i}k \int_0^{2\pi}\! \phi_1(t) e^{\text{i}kt} \diff t,
    \end{align*}
    where the second equality holds because $F_\eta(2\pi) = F_\xi(2\pi) = 1$ and $F_\eta(0) = F_\xi(0) = 0$.
    Thus, we can deduce that
    \begin{equation}\label{eq:fourier_s1}
        \gamma_k^{(1)} = \frac{\nu_k^\triangle - \mu_k^\triangle}{\text{i}k} = \int_0^{2\pi} \phi_1(t) e^{\text{i}kt} \diff t.
    \end{equation}

    Next, we prove the case $s \geq 2$.
    Utilizing the identity $\phi_m'(t) = - \phi_{m - 1}(t)$ for $m \geq 2$ and Lebesgue-a.e. $t \in (0, 2\pi]$ established in Lemma~\ref{lem:phi_derivative_recursion} and applying integration by parts yields
    \begin{equation}\label{eq:fourier_integration_by_parts}
        \begin{split}
        \int_0^{2\pi} e^{\text{i}kt} \phi_m(t) \diff t
        =& \left[ \frac{e^{\text{i}kt}}{\text{i}k} \phi_m(t) \right]_0^{2\pi} - \frac{1}{\text{i}k} \int_0^{2\pi} e^{\text{i}kt} \phi_m'(t) \diff t\\
        =& - \frac{\nu_{m - 1} - \mu_{m - 1}}{(m - 1)! \text{i}k} + \frac{1}{\text{i}k} \int_0^{2\pi} e^{\text{i}kt} \phi_{m-1}(t) \diff t,
        \end{split}
    \end{equation}
    where we use the fact that $\phi_m(0) = \frac{\nu_{m - 1} - \mu_{m - 1}}{(m - 1)!}$ and $\phi_m(2\pi) = 0$ in the second equality.
    Applying~\eqref{eq:fourier_integration_by_parts} recursively for $m = s, s-1, \ldots, 2$ yields
    \begin{equation}\label{eq:fourier_recursive_result}
        \int_0^{2\pi} e^{\text{i}kt} \phi_s(t) \diff t
        =\frac{1}{(\text{i}k)^{s-1}} \int_0^{2\pi} e^{\text{i}kt} \phi_1(t) \diff t - \sum_{j=1}^{s-1} \frac{\nu_j - \mu_j}{j!(\text{i}k)^{s-j}}.
    \end{equation}
    Substituting~\eqref{eq:fourier_s1} into~\eqref{eq:fourier_recursive_result} and recalling the definition of $\gamma_k^{(s)}$ in~\eqref{eq:trig_diff_sequence} yields
    \begin{equation*}
        \int_0^{2\pi} e^{\text{i}kt} \phi_s(t) \diff t = \frac{1}{(\text{i}k)^{s-1}} \cdot \frac{\nu_k^\triangle - \mu_k^\triangle}{\text{i}k} - \sum_{j=1}^{s-1} \frac{\nu_j - \mu_j}{j!(\text{i}k)^{s-j}} = \gamma_k^{(s)}.
    \end{equation*}
    This completes the proof.
\end{proof}

\section{Moment Characterizations for Other Stochastic Orders}\label{sec:other_orders}

Using arguments analogous to the proof of Theorem~\ref{thm:st_unified}, we establish moment characterizations for several further important stochastic orders, including the star-shaped order, the hazard rate order, the Laplace transform order (i.e., the infinite-order stochastic dominance), the mean residual life order, the harmonic mean residual life order, the excess wealth order, and the Lorenz order.
For the definitions and equivalent characterizations of these stochastic orders, we refer the readers to \cite{shaked2007stochastic}.
Some of these characterizations are not expressed in terms of standard moments, but rather through the moments of specific transformations of the random variables.

\subsection{Moment Characterization for Star-Shaped Orders}

The \emph{star-shaped order} $\le_{\mathrm{ss}}$ is defined as follows: for nonnegative random variables $\xi$ and $\eta$,
$\xi \le_{\mathrm{ss}} \eta$ if and only if
$\mathbb{E}[u(\xi)] \le \mathbb{E}[u(\eta)]$ for all star-shaped functions
$u\colon[0,\infty)\to\mathbb{R}$ (i.e., functions satisfying
$u(\lambda x)\le \lambda u(x)$ for all $\lambda\in[0,1]$ and $x>0$).
Equivalently,
$\xi \le_{\mathrm{ss}} \eta$ if and only if
$\int_t^{\infty} x\,dF_\xi(x)\le \int_t^{\infty} x\,dF_\eta(x)$ for all $t\ge 0$.

Define
$\phi_{\mathrm{ss}}(t):=\int_t^{\infty} x\,dF_\eta(x)-\int_t^{\infty} x\,dF_\xi(x)$ for $t\ge 0$. Then $\xi \le_{\mathrm{ss}} \eta$ if and only if $\phi_{\mathrm{ss}}(t) \geq 0$ for all $t \geq 0$.
Then the moment and trigonometric moment sequences of the signed measure with density
$\phi_{\mathrm{ss}}$ are given by the following proposition. When $\xi$ and $\eta$ are supported on $[0,1]$, similar expressions for the moment sequences can be obtained for the star-shaped order.

\begin{proposition}\label{prop:star_moment_representation}
    Suppose that $\xi$ and $\eta$ are nonnegative random variables with finite moments of all orders.
    Then the moment sequence $\{\delta_k^{\mathrm{ss}}\}_{k=0}^{\infty}$ of the signed measure with density $\phi_{\mathrm{ss}}(t)$ is given by
    \begin{equation}\label{eq:star_diff_sequence}
        \delta_k^{\mathrm{ss}} = \int_0^\infty t^k \phi_{\mathrm{ss}}(t) \diff t = \frac{\nu_{k + 2} - \mu_{k + 2}}{k + 1} \quad \text{for all integers $k \ge 0$}.
    \end{equation}
    If $\xi$ and $\eta$ are supported on $(0, 2\pi]$, then the trigonometric moment sequence $\{\gamma_k^{\mathrm{ss}}\}_{k=-\infty}^{\infty}$ of the signed measure with density $\phi_{\mathrm{ss}}(t)$ is given by
    \begin{equation}\label{eq:star_trig_diff_sequence}
        \gamma_k^{\mathrm{ss}}
        = \int_0^{2\pi} e^{\sqrt{-1}kt} \phi_{\mathrm{ss}}(t) \diff t
        = \begin{cases}
         \delta_0^{\mathrm{ss}} & \text{if } k = 0 \\
         \frac{\nu_k^{\text{mix}} - \mu_k^{\text{mix}}}{\sqrt{-1}k} - \frac{\nu_1 - \mu_1}{\sqrt{-1}k} & \text{if } k \neq 0
        \end{cases}
         \quad \text{for $k \in \Z$},
    \end{equation}
    where for any $k \in \Z$, $\nu_k^{\text{mix}}$ and $\mu_k^{\text{mix}}$ are the $k$-th order mixed moments defined as $\nu_k^{\text{mix}} := \E[\eta e^{\text{i}k\eta}]$ and $\mu_k^{\text{mix}} := \E[\xi e^{\text{i}k\xi}]$, respectively.
\end{proposition}
\begin{proof}
    We start with the proof for \eqref{eq:star_diff_sequence}.
    For each integer $k \ge 0$, applying the Fubini-Tonelli theorem yields
    \begin{align*}
        \int_0^\infty t^k \int_t^\infty x \diff F_\eta(x) \diff t
        =\int_0^\infty x \int_0^x t^k\diff t \diff F_\eta(x)
        =\frac{1}{k+1}\int_0^\infty x^{k+2}\diff F_\eta(x)=\frac{\nu_{k+2}}{k+1}.
    \end{align*}
    Similarly, we can deduce that $\int_0^\infty t^k \int_t^\infty x \diff F_\xi(x) \diff t=\frac{\mu_{k+2}}{k+1}$. Using these two results and recalling the definition of $\delta_k^{\mathrm{ss}}$, we obtain \eqref{eq:star_diff_sequence}.

    Next, we establish the identity~\eqref{eq:star_trig_diff_sequence}.
    The case $k = 0$ is trivial, and it remains to consider the case $k \neq 0$.
    Applying the Fubini-Tonelli theorem again, we can obtain
    \begin{equation}
        \gamma_k^{\mathrm{ss}} = \int_{0}^{2\pi} e^{\text{i}kt} \phi_{\mathrm{ss}}(t) \diff t = \int_{0}^{2\pi} x \int_{0}^{x} e^{\text{i}kt} \diff t \diff [F_\eta(x) - F_\xi(x)]. \label{eq:fubini}
    \end{equation}
    For $k \neq 0$, substituting the identity $\int_0^x e^{\text{i}kt} \diff t = \frac{e^{\text{i}kx} - 1}{\text{i}k}$ into~\eqref{eq:fubini} yields
    \begin{align*}
        \gamma_k^{\mathrm{ss}}
        &= \int_0^{2\pi} \frac{xe^{\text{i}kx} - x}{\text{i}k}  \diff [F_\eta(x) - F_\xi(x)]
        = \frac{\nu_k^{\text{mix}} - \mu_k^{\text{mix}}}{\text{i}k} - \frac{\nu_1 - \mu_1}{\text{i}k}.
    \end{align*}
    This completes the proof.
\end{proof}

\subsection{Moment Characterization for the Hazard Rate Order}
The hazard rate order (also called uniform stochastic ordering in parts of the literature) $\le_{\mathrm{hr}}$ is defined as follows: for nonnegative, absolutely continuous random variables $\xi$ and $\eta$ with densities $f_\xi$ and $f_\eta$ continuous on $[0,\infty)$, we say $\xi \le_{\mathrm{hr}} \eta$ if and only if $\frac{f_\xi(t)}{\overline{F}_\xi(t)} \geq \frac{f_\eta(t)}{\overline{F}_\eta(t)}$ for all $t \geq 0$.

Define
\(
    \phi_{\mathrm{hr}}(t) := f_\xi(t)\overline{F}_\eta(t) - f_\eta(t)\overline{F}_\xi(t)
\) for $t \ge 0$.
Then $\xi \le_{\mathrm{hr}} \eta$ if and only if $\phi_{\mathrm{hr}}(t) \ge 0$ for all $t \ge 0$.
The moment and trigonometric moment sequences of the signed measure with density $\phi_{\mathrm{hr}}(t)$ are given by the following proposition. When $\xi$ and $\eta$ are supported on $[0,1]$, similar expressions for the moment sequences can be obtained for the hazard rate order.
\begin{proposition}\label{prop:hro}
    Suppose that $\xi$ and $\eta$ are independent, nonnegative, absolutely continuous random variables with finite moments of all orders and with densities continuous on $[0,\infty)$.
    The moment sequence $\{\delta_k^{\mathrm{hr}}\}_{k=0}^\infty$ of the signed measure with density $\phi_{\mathrm{hr}}(t)$ is given by
    \begin{equation}\label{eq:hr_moment_sequence}
        \delta_k^{\mathrm{hr}} = \int_0^\infty t^k \phi_{\mathrm{hr}}(t) \diff t = \E\left[\min(\xi, \eta)^k \sgn(\eta - \xi)\right] \quad \text{for all integers $k \ge 0$},
    \end{equation}
    where $\sgn(x) = \I{x > 0} - \I{x < 0}$.

    If $\xi$ and $\eta$ are supported on $(0, 2\pi]$, then the trigonometric moment sequence $\{\gamma_k^{\mathrm{hr}}\}_{k=-\infty}^\infty$ of the signed measure with density $\phi_{\mathrm{hr}}(t)$ is given by
    \begin{equation}\label{eq:hr_trig_moment_sequence}
        \gamma_k^{\mathrm{hr}} = \int_0^{2\pi} e^{\sqrt{-1}k t} \phi_{\mathrm{hr}}(t) \diff t = \E\left[e^{\sqrt{-1}k\min(\xi, \eta)} \sgn(\eta - \xi)\right] \quad \text{for $k \in \Z$}.
    \end{equation}
\end{proposition}

\begin{proof}
    We first prove the result \eqref{eq:hr_moment_sequence}.
    Define $\phi_1(t) :=\! f_\xi(t)\overline{F}_\eta(t)$, $\phi_2(t) :=\! f_\eta(t)\overline{F}_\xi(t)$,
    $C_{1,k} := \int_0^\infty t^k \phi_1(t) \diff t$, and $C_{2,k} := \int_0^\infty t^k \phi_2(t) \diff t$.
    Since $\xi$ and $\eta$ are independent, it holds that
    \[
        C_{1, k}
        = \int_0^\infty t^k f_\xi(t) \overline{F}_\eta(t) \diff t
        = \E\left[ \xi^k \overline{F}_\eta(\xi) \right]
        = \E\left[ \xi^k \E(\I{\eta > \xi} \mid \xi) \right]
        = \E\left[ \xi^k \I{\eta > \xi} \right].
    \]
    Analogously, we can obtain $C_{2, k} = \E\left[ \eta^k \I{\xi > \eta} \right]$.
    Substituting these expressions into the definition of $\delta_k^{\mathrm{hr}}$ yields the desired result.

    Next, we establish the result \eqref{eq:hr_trig_moment_sequence}.
    Define $D_{1, k} := \int_0^{2\pi} e^{\text{i}k t} \phi_1(t) \diff t$ and $D_{2, k} := \int_0^{2\pi} e^{\text{i}k t} \phi_2(t) \diff t$.
    By virtue of the independence of $\xi$ and $\eta$, we deduce that
    \[
    \begin{split}
        D_{1, k}
        =& \int_0^{2\pi} e^{\text{i}k t} f_\xi(t) \overline{F}_\eta(t) \diff t
        = \E\left[ e^{\text{i}k\xi} \overline{F}_\eta(\xi) \right]
        = \E\left[ e^{\text{i}k\xi} \E(\I{\eta > \xi} \mid \xi) \right]
        = \E\left[ e^{\text{i}k\xi} \I{\eta > \xi} \right].
    \end{split}
    \]
    Similarly, we can obtain $D_{2, k} = \E\left[ e^{\sqrt{-1}k\eta} \I{\xi > \eta} \right]$.
    Substituting these expressions for $D_{1, k}$ and $D_{2, k}$ into the definition of $\gamma_k^{\mathrm{hr}}$ immediately yields the result \eqref{eq:hr_trig_moment_sequence}.
\end{proof}

\subsection{Moment Characterization for the Laplace Transform Order}

The Laplace transform order (also known as infinite-order stochastic dominance) $\le_{\LT}$ is defined as follows:  for two nonnegative random variables $\xi$ and $\eta$, we say $\xi \le_{\LT} \eta$ if and only if $\E[e^{-t\xi}] \ge \E[e^{-t\eta}]$ for all $t > 0$.
Define  $\phi_{\LT}(t) := e^{-t}[\E[e^{-t\xi}] - \E[e^{-t\eta}]]$ for $t > 0$.
Then $\xi \le_{\LT} \eta$ if and only if $\phi_{\LT}(t) \geq 0$ for all $t > 0$. The moment sequence of the signed measure with density $\phi_{\LT}(t)$ can be expressed as follows.
\begin{proposition}
    Suppose that $\xi$ and $\eta$ are nonnegative random variables.
    The moment sequence $\{\delta_k^{\LT}\}_{k=0}^\infty$  of the signed measure with density $\phi_{\LT}(t)$ is given by
    \begin{equation}\label{eq:lt_moment_sequence}
        \delta_k^{\LT} \! =\!\!  \int_0^\infty\!  t^k \phi_{\LT}(t) \diff t = \E\! \left[ \frac{ k!}{(1+\xi)^{k+1}} \right]\!  -\!  \E\! \left[ \frac{k!}{(1+\eta)^{k+1}} \right] \quad \text{for all integers $k \ge 0$}.
    \end{equation}
\end{proposition}
\begin{proof}
    We start with the proof for \eqref{eq:lt_moment_sequence}.
    Applying the Fubini-Tonelli theorem yields
    \begin{align}
    \delta_k^{\LT}
    = &\int_{0}^{\infty} t^{k} e^{-t} \left( \E [e^{-t\xi}] - \E[e^{-t\eta}] \right) \diff t
    = \E\!\left[\! \int_{0}^{\infty} t^{k} e^{-t(1+\xi)} \diff t \right] - \E\!\left[\! \int_{0}^{\infty} t^{k} e^{-t(1+\eta)} \diff t \right]\notag\\
    =&\E\left[ \frac{ k!}{(1+\xi)^{k+1}} \right]- \E \left[ \frac{k!}{(1+\eta)^{k+1}} \right],
    \end{align}
    where the last equality follows from the Gamma integral identity $\int_{0}^{\infty} t^{k} e^{-at} \diff t = \frac{k!}{a^{k+1}}$ for any $a>0$. This is exactly the result \eqref{eq:lt_moment_sequence}.
\end{proof}

\subsection{Moment Characterization for the Mean Residual Life Order}

For a nonnegative random variable $X$, the mean residual life (MRL) of $X$ is defined as
\begin{equation}
    m_X(t) := \begin{cases}
        \E[X-t \mid X>t] \quad &\text{for $t < t_X^*$}, \\
        0 \quad &\text{for $t \ge t_X^*$},
        \end{cases}
\end{equation}
where $t_X^* := \sup\{t: \overline{F}_X(t) > 0\}$.
Then the mean residual life order $\le_{\mrl}$ is defined as follows:  for two nonnegative random variables $\xi$ and $\eta$, we say $\xi \le_{\mrl} \eta$ if and only if $m_\xi(t) \le m_\eta(t)$ for all $t \ge 0$. Equivalently, $\xi \le_{\mrl} \eta$ if and only if \(
\overline{F}_{\xi}(t)\int_t^\infty \overline{F}_\eta(u) \diff u \geq  \overline{F}_{\eta}(t)\int_t^\infty \overline{F}_\xi(u) \diff u
\) for all $t \ge 0$.

Define \(
\phi_{\mrl}(t) := \overline{F}_{\xi}(t)\int_t^\infty \overline{F}_\eta(u) \diff u - \overline{F}_{\eta}(t)\int_t^\infty \overline{F}_\xi(u) \diff u
\). Then  $\xi \le_{\mrl} \eta$ if and only if $\phi_{\mrl}(t)\geq 0$ for all $t \ge 0$.
The moment and trigonometric moment sequences  of the signed measure with density $\phi_{\mrl}(t)$ are given by the following proposition. When $\xi$ and $\eta$ are supported on $[0,1]$, similar expressions for the moment sequences can be obtained for the mean residual life order.
\begin{proposition}\label{prop:mrl}
Suppose that $\xi$ and $\eta$ are independent, nonnegative random variables with finite moments of all orders.
The moment sequence $\{\delta_k^{\mrl}\}_{k=0}^\infty$ of the signed measure with density $\phi_{\mrl}(t)$ is given by
\begin{equation}\label{eq:mrl_moment_sequence}
    \delta_k^{\mrl} =\!\! \int_0^\infty t^k \phi_{\mrl}(t) \diff t
    = \frac{1}{k+1} \E \left[ (\eta - \xi) \min(\xi, \eta)^{k+1} \right]\quad\text{for all integers $k\geq 0$.}
\end{equation}
If $\xi$ and $\eta$ are supported on $(0, 2\pi]$, then the trigonometric moment sequence $\{\gamma_k^{\mrl}\}_{k=-\infty}^\infty$ of the signed measure with density $\phi_{\mrl}(t)$ is given by
\begin{equation}\label{eq:mrl_trig_moment_sequence}
    \gamma_k^{\mrl} = \int_0^{2\pi} e^{\text{i}kt} \phi_{\mrl}(t) \diff t
    = \frac{1}{\text{i}k} \E \left[ (\eta - \xi) \left( e^{\text{i}k \min(\eta, \xi)} - 1 \right) \right]\quad\text{for $k\in\Z$.}
\end{equation}
\end{proposition}

\begin{proof}
We start with the proof for \eqref{eq:mrl_moment_sequence}.
Define $\phi_1(t) := \overline{F}_{\xi}(t)\int_t^\infty \overline{F}_\eta(u) \diff u$,
$\phi_2(t) := \overline{F}_{\eta}(t)\int_t^\infty \overline{F}_\xi(u) \diff u$, $C_{1, k} := \int_0^\infty t^k \phi_1(t) \diff t$, and $C_{2, k} := \int_0^\infty t^k \phi_2(t) \diff t$.
Applying the Fubini-Tonelli theorem, we can deduce that
\begin{equation}\label{eq:change_order_integration}
C_{1, k} = \int_0^\infty t^k \overline{F}_{\xi}(t)\int_t^\infty \overline{F}_\eta(u) \diff u \diff t = \int_0^\infty \overline{F}_\eta(u) \int_0^u t^k \overline{F}_{\xi}(t) \diff t \diff u.
\end{equation}
Focusing on the inner integral, we apply integration by parts to obtain
\begin{equation}\label{eq:inner_integral}
\int_0^u t^k \overline{F}_{\xi}(t) \diff t
= \frac{1}{k+1} \left( \overline{F}_\xi(u) u^{k+1} - \int_0^u t^{k+1} \diff \overline{F}_\xi(t) \right)
= \frac{\E\left[\min(\xi, u)^{k+1}\right]}{k+1}.
\end{equation}
Then substituting \eqref{eq:inner_integral} back into \eqref{eq:change_order_integration} yields
\begin{equation*}
    \begin{split}
    C_{1, k} &= \frac{1}{k+1} \int_0^\infty \E \left[\min(\xi, u)^{k+1}\right] \overline{F}_\eta(u) \diff u
    = \frac{1}{k+1} \int_0^\infty \E \left[\min(\xi, u)^{k+1} \I{\eta > u} \right] \diff u\\
    &= \frac{1}{k+1} \E\left[\int_0^\infty \min(\xi, u)^{k+1} \I{\eta > u} \diff u \right],
    \end{split}
\end{equation*}
where we use the independence of $\xi$ and $\eta$ in the second equality and the Fubini-Tonelli theorem in the third equality.

Using the identity
$\min(\xi, u)^{k+1} = (k + 1) \int_0^{\min(\xi, u)}\! x^k \diff x = (k + 1) \int_0^\infty x^k \I{x \le \xi, x \le u} \diff x,$
we can further deduce that
\begin{equation*}
    \begin{split}
    C_{1, k} &= \E\left[\int_0^\infty\!\int_0^\infty x^k \I{x \le \xi, x \le u, u < \eta} \diff x \diff u \right]
    = \E\left[ \int_0^\infty\! x^k \I{x \le \xi} \int_0^\infty \I{x \le u, u < \eta} \diff u \diff x \right]\\
    &= \E\left[ \int_0^\infty \max(\eta - x, 0) x^k \I{x \le \xi} \diff x \right]
    = \E\left[ \int_0^{\min(\xi, \eta)} (\eta - x) x^k \diff x \right]\\
    &= \frac{1}{k + 1} \E\left[\eta \min(\xi, \eta)^{k + 1}\right] - \frac{1}{k + 2}\E\left[\min(\xi, \eta)^{k + 2}\right].%
    \end{split}
\end{equation*}
By symmetry, we can obtain $C_{2, k}=\frac{1}{k + 1} \E\left[\xi \min(\xi, \eta)^{k + 1}\right] - \frac{1}{k + 2}\E\left[\min(\xi, \eta)^{k + 2}\right]$.
Then subtracting these two expressions yields the result \eqref{eq:mrl_moment_sequence}.

Next, we prove the result \eqref{eq:mrl_trig_moment_sequence}.
Define $D_{1, k} := \int_0^{2\pi}\! e^{\text{i}kt} \phi_1(t) \diff t$ and $D_{2, k} := \int_0^{2\pi}\! e^{\text{i}kt} \allowbreak\phi_2(t) \diff t$.
Applying the Fubini-Tonelli theorem yields
\begin{equation}\label{eq:change_order_integration_trig}
    \begin{split}
    D_{1, k} &= \int_0^{2\pi} e^{\text{i}kt} \overline{F}_{\xi}(t)\int_t^{2\pi} \overline{F}_\eta(u) \diff u \diff t
    = \int_0^{2\pi} \overline{F}_\eta(u) \int_0^u e^{\text{i}kt} \overline{F}_{\xi}(t) \diff t \diff u.
    \end{split}
\end{equation}
Focusing on the inner integral and using integration by parts, we deduce that
\begin{equation}\label{eq:inner_integral_trig}
    \begin{split}
    \int_0^u \!e^{\text{i}kt} \overline{F}_{\xi}(t) \diff t
    &= \frac{1}{\text{i}k} \left(\! e^{\text{i}ku} \overline{F}_\xi(u) - 1 - \int_0^u e^{\text{i}kt} \diff \overline{F}_\xi(t) \!\right) = \frac{1}{\text{i}k} \E\left[e^{\text{i}k\min(\xi, u)} - 1\right].
    \end{split}
\end{equation}
Then substituting \eqref{eq:inner_integral_trig} into \eqref{eq:change_order_integration_trig} yields
\begin{equation*}
    \begin{split}
    D_{1, k}
    &= \frac{1}{\text{i}k} \int_0^{2\pi} \E\left[e^{\text{i}k\min(\xi, u)} - 1\right] \overline{F}_\eta(u) \diff u = \frac{1}{\text{i}k} \int_0^{2\pi} \E\left[(e^{\text{i}k\min(\xi, u)} - 1) \I{\eta > u}\right] \diff u \\
    &= \frac{1}{\text{i}k} \E\left[\int_0^{2\pi} (e^{\text{i}k\min(\xi, u)} - 1) \I{\eta > u} \diff u \right],
    \end{split}
\end{equation*}
where the second equality follows from the independence of $\xi$ and $\eta$ and the third equality holds due to the Fubini-Tonelli theorem.
Note that $
    e^{\text{i}k\min(\xi, u)} - 1 = \text{i}k \int_0^{\min(\xi, u)} e^{\text{i}kx} \diff x = \text{i}k \int_0^{2\pi} e^{\text{i}kx} \I{x \leq \xi}\I{x\leq u} \diff x.
$
Then we can deduce that
\begin{equation*}
    \thinmuskip=1.5mu \medmuskip=2mu \thickmuskip=2.5mu
    \begin{split}
    D_{1, k} &=\E\!\left[\int_0^{2\pi}\!\int_0^{2\pi}\!e^{\text{i}kx} \I{x \le \xi, x \le u, u < \eta} \diff x \diff u\right]\!=\! \E\!\left[ \int_0^{2\pi}\!e^{\text{i}kx} \I{x \le \xi} \int_0^{2\pi}\!\I{x \le u, u < \eta} \diff u \diff x\right]\\
    &= \E\left[ \int_0^{2\pi} \max(\eta - x, 0) e^{\text{i}kx} \I{x \le \xi} \diff x \right]
    = \E\left[ \int_0^{\min(\xi, \eta)} (\eta - x) e^{\text{i}kx} \diff x \right]\\
    &= \frac{1}{\text{i}k} \E\left[\eta e^{\text{i}k\min(\xi, \eta)} - 1 \right] - \E\left[\int_0^{\min(\xi, \eta)} x e^{\text{i}kx} \diff x\right].
    \end{split}
\end{equation*}
By symmetry, we can also obtain  $D_{2, k}= \frac{1}{\text{i}k} \E\left[\xi e^{\text{i}k\min(\xi, \eta)} - 1 \right] - \E\left[\int_0^{\min(\xi, \eta)} x e^{\text{i}kx} \diff x\right]$.
Then subtracting these two expressions yields \eqref{eq:mrl_trig_moment_sequence}.
\end{proof}

\subsection{Moment Characterization for the Harmonic Mean Residual Life Order}
The harmonic mean residual life order $\xi\le_{\hmrl}\eta$ is defined as follows: for two nonnegative random variables $\xi$ and $\eta$, we say $\xi\le_{\hmrl}\eta$ if and only if $    \left[\frac{1}{t} \int_0^t m_\xi(u)\diff u\right]^{-1} \le \left[\frac{1}{t} \int_0^t m_\eta(u)\diff u\right]^{-1}$ for all $t > 0$. Equivalently, $\xi\le_{\hmrl}\eta$ if and only if $\frac{\E[(\xi - t)_+]}{\E \xi} \le \frac{\E[(\eta - t)_+]}{\E \eta}$ for all $t > 0$.

Define $\phi_{\hmrl}(t) := \frac{\E[(\eta - t)_+]}{\E \eta} - \frac{\E[(\xi - t)_+]}{\E \xi}$ for $t > 0$. Then $\xi\le_{\hmrl}\eta$ if and only if $\phi_{\hmrl}(t) \geq 0$ for all $t > 0$.
The moment and trigonometric moment sequences of the signed measure with density $\phi_{\hmrl}(t)$ are given by the following proposition. When $\xi$ and $\eta$ are supported on $[0,1]$, similar expressions for the moment sequences can be obtained for the harmonic mean residual life order.

\begin{proposition}\label{prop:HMRL}
    Suppose that $\xi$ and $\eta$ are nonnegative random variables with finite moments of all orders.
    Moreover, assume that $\E[\xi]>0$ and $\E[\eta]>0$.
    The moment sequence $\{\delta_k^{\hmrl}\}_{k=0}^\infty$ of the signed measure with density $\phi_{\hmrl}(t)$ is given by
    \[
        \delta_k^{\hmrl} = \int_0^\infty t^k \phi_{\hmrl}(t) \diff t
        = \frac{1}{(k+1)(k+2)} \left( \frac{\nu_{k+2}}{\nu_1} - \frac{\mu_{k+2}}{\mu_1} \right)\quad\text{for all integers $k\geq 0$}.
    \]
    If $\xi$ and $\eta$ are supported on $I = (0, 2\pi]$, then the trigonometric moment sequence $\{\gamma_k^{\hmrl}\}_{k\in\Z}$ of the signed measure with density $\phi_{\hmrl}(t)$ is given by
    \[
        \gamma_k^{\hmrl} = \int_0^{2\pi} e^{\mathrm{i}kt}\phi_{\hmrl}(t)\diff t
        = \begin{cases}
            \dfrac{\mu_k^\triangle-1}{k^2\mu_1}-\dfrac{\nu_k^\triangle-1}{k^2\nu_1} & \text{if } k\ne 0, \\[3pt]
            \delta_0^{\hmrl} & \text{if } k=0,
        \end{cases}\quad k\in\Z.
    \]
\end{proposition}
The proof of this proposition is similar to that of the increasing convex order ($s = 2$) and is therefore omitted.

\subsection{Moment Characterization for the Excess Wealth Order}
For a nonnegative random variable $X$, its excess wealth transform is defined as $W_X(t):= \int_{F_X^{-1}(t)}^\infty \overline{F}_X(x) \diff x$ for $t \in (0, 1]$. The excess wealth order $\xi \le_{\mathrm{ew}} \eta$ is defined as follows:
for two nonnegative random variables $\xi$ and $\eta$, we say $\xi \le_{\mathrm{ew}} \eta$ if and only if $W_\xi(t) \leq W_\eta(t)$ for all $t \in (0, 1)$.

Define
\(
    \phi_{\mathrm{ew}}(t) := W_\eta(t) - W_\xi(t)
\) for $t \in (0, 1)$. Then $\xi \le_{\mathrm{ew}} \eta$ if and only if $\phi_{\mathrm{ew}}(t)\geq 0$ for all $t \in (0, 1)$.
The moment sequence of the signed measure with density $\phi_{\mathrm{ew}}(t)$ can be expressed as follows.
\begin{proposition}\label{prop:ew_moment_characterization}
    Suppose that $\xi$ and $\eta$ are nonnegative random variables with finite means.
    The moment sequence $\{\delta_k^{\mathrm{ew}}\}_{k=0}^\infty$ of the signed measure with density $\phi_{\mathrm{ew}}(t)$ is given~by
    \begin{equation*}
    \delta_k^{\mathrm{ew}} =\!\!\int_0^1 \!\! t^k \phi_{\mathrm{ew}}(t) \diff t
    = \frac{\E[\eta_{(k + 2)}]\! -\! \E[\eta_{(k + 1)}]\! +\! \E[\xi_{(k + 1)}] \!- \!\E[\xi_{(k + 2)}]}{k+1} \; \text{for all integers $k \geq 0$}.
\end{equation*}
Here, for all integers $n\geq 1$, $\eta_{(n)}:=\max\{\eta_1,\cdots,\eta_{n}\}$ and $\xi_{(n)}:=\max\{\xi_1,\cdots,\xi_{n}\}$, where $\eta_1,\eta_2,\cdots$ are i.i.d. copies of $\eta$ and $\xi_1,\xi_2,\cdots$ are i.i.d. copies of $\xi$.
\end{proposition}
\begin{proof}
    Define $C_{1, k} := \int_0^1 t^k W_\eta(t) \diff t$ and $C_{2, k} := \int_0^1 t^k W_\xi(t) \diff t$.
    Applying the Fubini-Tonelli theorem, we can obtain that
    \begin{equation*}
    \begin{split}
        C_{1, k} &= \int_0^1 t^k \int_{F_\eta^{-1}(t)}^\infty \overline{F}_\eta(x) \diff x \diff t
        = \int_0^{\infty} \int_0^{F_\eta(x)} t^k \diff t \overline{F}_\eta(x) \diff x\\
        &= \frac{1}{k + 1} \int_0^{\infty} F_{\eta}(x)^{k + 1} \overline{F}_\eta(x) \diff x
        = \frac{\E[\eta_{(k + 2)}] - \E[\eta_{(k + 1)}]}{k + 1},
    \end{split}
    \end{equation*}
    where the last equality follows from the identity  $\E[\eta_{(n)}] =  \int_0^{\infty} (1 - F^{n}_{\eta}(x))\diff x$ for all integers $n \geq 1$. Similarly, we can deduce that $C_{2, k} =\frac{\E[\xi_{(k + 2)}] - \E[\xi_{(k + 1)}]}{k + 1}$.
    Subtracting these two expressions yields the desired result.
\end{proof}

\subsection{Moment Characterization for the Lorenz Order}

The Lorenz order $\xi \le_{\mathrm{Lor}} \eta$ is defined as follows: for two non-negative random variables $\xi$ and $\eta$ with positive means, we say $\xi \le_{\mathrm{Lor}} \eta$ if and only if their Lorenz curves satisfy $L_{\xi}(p) \ge L_{\eta}(p)$ for all $p \in [0,1]$, where $L_{\xi}(p) := \frac{1}{\mu_1} \int_{0}^{p} F_{\xi}^{-1}(t) \diff t$ and $L_{\eta}(p) := \frac{1}{\nu_1} \int_{0}^{p} F_{\eta}^{-1}(t) \diff t$.

Define
\(
    \phi_{\mathrm{Lor}}(p) := L_{\xi}(p) - L_{\eta}(p)
\) for $p \in [0,1]$. Then $\xi \le_{\mathrm{Lor}} \eta$ if and only if $\phi_{\mathrm{Lor}}(p)\geq 0$ for all $p \in [0,1]$.
The moment sequence of the signed measure with density $\phi_{\mathrm{Lor}}(p)$ can be expressed as follows.
\begin{proposition}\label{prop:lzz}
Suppose that $\xi$ and $\eta$ are non-negative random variables with finite, positive means. The moment sequence $\{\delta_k^{\mathrm{Lor}}\}_{k=0}^\infty$ of the signed measure with density $\phi_{\mathrm{Lor}}(p)$ is given by
\[
    \delta_k^{\mathrm{Lor}}
    =\!\! \int_{0}^{1} \!p^k \phi_{\mathrm{Lor}}(p) \diff p
    = \frac{1}{(k+1)(k+2)} \!\left(\! \frac{\mathbb{E}[\eta_{(k+2)}]}{\nu_1} \!-\! \frac{\mathbb{E}[\xi_{(k+2)}]}{\mu_1} \!\right) \quad \text{for all integers $k \ge 0$}.
\]
Here, for all integers $n\geq 1$, $\eta_{(n)}:=\max\{\eta_1,\cdots,\eta_{n}\}$ and $\xi_{(n)}:=\max\{\xi_1,\cdots,\xi_{n}\}$, where $\eta_1,\eta_2,\cdots$ are i.i.d. copies of $\eta$ and $\xi_1,\xi_2,\cdots$ are i.i.d. copies of $\xi$.
\end{proposition}
\begin{proof}
Define $C_{1,k} := \int_{0}^{1} p^k L_{\xi}(p) \diff p$ and $C_{2,k} := \int_{0}^{1} p^k L_{\eta}(p) \diff p$.
Applying the Fubini-Tonelli theorem, we obtain that
\begin{equation}\label{eq:fdfd}
\begin{aligned}
&C_{1,k} = \int_{0}^{1}\! p^k \left( \tfrac{1}{\mu_1} \int_{0}^{p} F_{\xi}^{-1}(t) \diff t \right) \diff p
= \tfrac{1}{\mu_1} \int_{0}^{1}\! \left( \int_{t}^{1} p^k \diff p \right) F_{\xi}^{-1}(t) \diff t \\
&= \tfrac{1}{\mu_1} \int_{0}^{1}\! \frac{1 - t^{k+1}}{k+1} F_{\xi}^{-1}(t) \diff t
= \tfrac{1}{\mu_1(k+1)} \left( \int_{0}^{1}\! F_{\xi}^{-1}(t) \diff t - \int_{0}^{1}\! t^{k+1} F_{\xi}^{-1}(t) \diff t \right).
\end{aligned}
\end{equation}
Using change of variables $t = F_{\xi}(x)$, we can deduce that  $\int_{0}^{1} F_{\xi}^{-1}(t) \diff t = \int_{0}^{\infty} x  \diff F_{\xi}(x)=\E[\xi] = \mu_1$ and
\[
    \int_{0}^{1} t^{k+1} F_{\xi}^{-1}(t) \diff t
    = \int_{0}^{\infty} x F^{k+1}_{\xi}(x) \diff F_{\xi}(x)
    = \frac{1}{k+2} \int_{0}^{\infty} x \diff F_{\xi_{(k+2)}}(x)
    = \frac{1}{k+2} \E[\xi_{(k+2)}].
\]
Substituting these two results back into \eqref{eq:fdfd}
yields
\(
    C_{1,k}
    = \frac{1}{k+1} - \frac{\E[\xi_{(k+2)}]}{\mu_1(k+1)(k+2)}.
\)
Analogously, we can obtain $C_{2,k} = \frac{1}{k+1} - \frac{\E[\eta_{(k+2)}]}{\nu_1(k+1)(k+2)}$.
Subtracting these two expressions yields the desired result.
\end{proof}

\subsection{Total-Variation Bounds on the Unbounded Parameter Domains}

Consider the following five stochastic orders on the unbounded parameter domain $[0,\infty)$: the star-shaped order, the hazard rate order, the Laplace transform order, the mean residual life order, and the harmonic mean residual life order. Lemma \ref{lem:other_orders_total_variation} gives the total-variation bounds of the signed measures associated with these five stochastic orders and also shows that under the conditions in Theorem~\ref{thm:general_stochastic_orders}, these five signed measures all satisfy condition~(ii) of Lemma~\ref{lem:signed_measure_uniqueness}.

\begin{lemma}[Total-Variation Bounds on the Unbounded Parameter Domains $[0,\infty)$]
\label{lem:other_orders_total_variation}
Suppose that $\xi$ and $\eta$ are nonnegative random variables, and  define $M:=\min(\xi,\eta)$. Let $\tau_*$ be the signed measure with density $\phi_*$ on $[0,\infty)$, where $*\in\{\mathrm{ss},\mathrm{hr},\mathrm{mrl},\mathrm{hmrl},\LT\}$. For the star-shaped order, assume additionally that $\xi$ and $\eta$ have finite moments of all orders; for the hazard rate order, assume additionally that $\xi$ and $\eta$ are independent, absolutely continuous random variables with finite moments of all orders and with densities continuous on $[0,\infty)$; for the mean residual life order, assume additionally that $\xi$ and $\eta$ are independent random variables with finite moments of all orders; for the harmonic mean residual life order, assume additionally that $\xi$ and $\eta$ have finite moments of all orders with $\E[\xi]>0$ and $\E[\eta]>0$.
Then for all integers $n\ge0$, the following bounds hold:
\begin{align}
    \int_0^\infty t^n\diff|\tau_{\mathrm{ss}}|(t)
    &\le \frac{\E[\xi^{n+2}]+\E[\eta^{n+2}]}{n+1},\label{eq:b1}\\
    \int_0^\infty t^n\diff|\tau_{\mathrm{hr}}|(t)
    &\le \E[M^n]\le \min\{\E[\xi^n],\E[\eta^n]\},\label{eq:b2}\\
    \int_0^\infty t^n\diff|\tau_{\mathrm{mrl}}|(t)
    &\le \frac{\E[\xi^{n+2}]+\E[\eta^{n+2}]}{n+1},\label{eq:b3}\\
    \int_0^\infty t^n\diff|\tau_{\mathrm{hmrl}}|(t)
    &\le \frac{1}{(n+1)(n+2)}
    \left\{\frac{\E[\xi^{n+2}]}{\E[\xi]}+\frac{\E[\eta^{n+2}]}{\E[\eta]}\right\},\label{eq:b4}\\
    \int_0^\infty t^n\diff|\tau_{\LT}|(t)
    &\le 2n!.\label{eq:b5}
\end{align}
Furthermore, under the conditions in Theorem~\ref{thm:general_stochastic_orders}, each of these five signed measures satisfies condition~(ii) of Lemma~\ref{lem:signed_measure_uniqueness}.
\end{lemma}

\begin{proof}
For the star-shaped order, \eqref{eq:b1} follows directly from the proof of the result \eqref{eq:star_diff_sequence} of Proposition~\ref{prop:star_moment_representation}.
For the hazard rate order, we can deduce from the proof of the result \eqref{eq:hr_moment_sequence} of Proposition \ref{prop:hro} that
\(
    \int_0^\infty t^n\diff|\tau_{\mathrm{hr}}|(t)
    \le \E[\xi^n\I{\eta>\xi}]+\E[\eta^n\I{\xi>\eta}]
    \le \E[M^n],
\)
which is exactly \eqref{eq:b2}.

For the MRL order, using the expressions for $C_{1,n}$ and $C_{2,n}$ obtained in the proof of the result \eqref{eq:mrl_moment_sequence} of Proposition \ref{prop:mrl}, we can obtain that
\[
    \int_0^\infty t^n\diff|\tau_{\mathrm{mrl}}|(t)\leq C_{1,n}+C_{2,n}
    =\frac{\E[(\xi+\eta)M^{n+1}]}{n+1}
     -\frac{2\E[M^{n+2}]}{n+2}
    \le \frac{\E[\xi^{n+2}]+\E[\eta^{n+2}]}{n+1}.
\]
Hence, \eqref{eq:b3} is derived.
For the HMRL order, note that applying \eqref{eq:moment_identity} to the random variables $\eta$ and $\xi$ with $k=n$ and $s=2$ yields $\int_0^\infty t^n\E[(\eta-t)_+]\diff t
=\frac{\E[\eta^{n+2}]}{(n+1)(n+2)}$ and $\int_0^\infty t^n\E[(\xi-t)_+]\diff t
=\frac{\E[\xi^{n+2}]}{(n+1)(n+2)}$. Then it follows that
\begin{align}
	\int_0^\infty t^n\diff|\tau_{\mathrm{hmrl}}|(t)&\leq 	\int_0^\infty t^n\left\{\frac{\E[(\eta - t)_+]}{\E \eta} + \frac{\E[(\xi - t)_+]}{\E \xi}\right\}\diff t\notag\\
	& = \frac{1}{(n+1)(n+2)}
	\left\{\frac{\E[\xi^{n+2}]}{\E[\xi]}+\frac{\E[\eta^{n+2}]}{\E[\eta]}\right\},\notag
\end{align}
which is exactly \eqref{eq:b4}.
Finally, for the Laplace transform order, since $|\phi_{\LT}(t)|\le2e^{-t}$ for all $t>0$, we obtain \eqref{eq:b5} immediately.

For the star-shaped order, using the result \eqref{eq:b1},
we can obtain that
\begin{align}
	\sum_{n=1}^{\infty}\left(\int_0^\infty t^n\diff|\tau_{\mathrm{ss}}|(t)\right)^{-\frac{1}{2n}}
	&\ge \sum_{n=1}^{\infty}\left(\frac{\E[\xi^{n+2}]+\E[\eta^{n+2}]}{n+1}\right)^{-\frac{1}{2n}}=\infty,\notag
\end{align}
where the equality follows from  condition~\eqref{eq:joint_carleman_stieltjes} with $s=2$ assumed in Theorem~\ref{thm:general_stochastic_orders} and the fact that $\lim_{n\to\infty}\left(\frac{1}{n+1}\right)^{-\frac{1}{2n}}=1$. Namely, condition (ii) of Lemma~\ref{lem:signed_measure_uniqueness} is satisfied. Applying an analogous argument, we can deduce that condition (ii) of Lemma~\ref{lem:signed_measure_uniqueness} is also satisfied for the MRL and HMRL orders.

For the hazard rate order, it follows from the result \eqref{eq:b2} that
\begin{align}
	&\sum_{n=1}^{\infty}\left(\int_0^\infty t^n\diff|\tau_{\mathrm{hr}}|(t)\right)^{-\frac{1}{2n}}
	\ge \sum_{n=1}^{\infty}\left(\min\{\E[\xi^n],\E[\eta^n]\}\right)^{-\frac{1}{2n}}\notag\\
	&= \sum_{n=1}^{\infty}\max\{(\E[\xi^n])^{-\frac{1}{2n}},(\E[\eta^n])^{-\frac{1}{2n}}\}\notag\\
	&\ge \max\left\{\sum_{n=1}^{\infty}(\E[\xi^n])^{-\frac{1}{2n}},\sum_{n=1}^{\infty}(\E[\eta^n])^{-\frac{1}{2n}}\right\}%
	=\infty,\notag
\end{align}
where the last equality follows from the condition assumed in Theorem~\ref{thm:general_stochastic_orders} that at least one of $\xi$ and $\eta$ satisfies the Stieltjes-Carleman condition. Hence, condition (ii) of Lemma~\ref{lem:signed_measure_uniqueness} is satisfied.
For the Laplace transform order, we can deduce that
\begin{align}
    \sum_{n=1}^{\infty}
    \left(\int_0^\infty t^n\diff|\tau_{\LT}|(t)\right)^{-\frac{1}{2n}}
    &\geq \sum_{n=1}^{\infty}\left(2\,n!\right)^{-\frac{1}{2n}}
    \geq \frac{1}{\sqrt{2}}\sum_{n=1}^{\infty}\frac{1}{\sqrt{n}}
    =\infty. \notag
\end{align}
where the second inequality follows from $n! \leq n^n$.
This implies that condition (ii) of Lemma~\ref{lem:signed_measure_uniqueness} is also satisfied. The proof is completed.
\end{proof}

\section{Extensions and Modifications of the Moment-Based Framework}\label{sec:extensions}

\subsection{Weighted Moment Characterization for Heavy-Tailed Cases}\label{sec:weighted_moment_characterization}

In Theorem~\ref{thm:st_unified}, we established an unweighted moment characterization under the assumption that all moments are finite and, on unbounded supports, that the corresponding joint shifted Carleman condition holds.
In this section, we extend the moment-based framework to accommodate heavy-tailed distributions by introducing a weighted moment characterization.

\subsubsection{Gaussian-Weighted Moment Characterization}\label{sec:gaussian_weighted_moment_characterization_hamburger}
Let $w(t) = \frac{1}{\sqrt{2\pi}} e^{-t^2/2}$ be the standard Gaussian density.
Define the Gaussian-weighted signed density $\phi_{s,\wt}(t) \equiv w(t)\,\phi_s(t)$ on $\R$.
The following proposition gives the moment representation of this weighted signed measure.

\begin{proposition}\label{prop:gaussian_hamburger_moment}
    Suppose that the first $s - 1$ moments of both $\xi$ and $\eta$ exist.
    Then the moment sequence $\bm{\delta}_{\wt}^{(s)} = \{\delta_{k,\wt}^{(s)}\}_{k=0}^{\infty}$ of the signed measure with density $\phi_{s,\wt}(t)$ on $\R$ or $\Rp$ is given by \eqref{eq:delta_wt}.
\end{proposition}

\begin{proof}
    We prove the Hamburger case; the Stieltjes case follows by the same argument with the integration domain replaced by $[0, \infty)$ and $J_m$ replaced by $J_m^+$.

    Denote $C_{1, k} = \int_{-\infty}^{\infty} w(t)\,t^k\,\E[(\eta - t)_+^{s - 1}]\,\diff t$ and $C_{2, k} = \int_{-\infty}^{\infty} w(t)\,t^k\,\E[(\xi - t)_+^{s - 1}]\,\diff t$.
    Since $\eta$ has finite moments up to order $s-1$, $\E[(\eta-t)_+^{s-1}]$ exhibits at most polynomial growth as $|t| \to \infty$.
    The Gaussian weight guarantees absolute integrability over $\R$, so $C_{1, k}$ is well-defined and finite.
    By the Fubini-Tonelli theorem, it holds that
    \begin{align*}
        C_{1, k} &= \E\left[\int_{-\infty}^{\infty} w(t)\,t^{k}\,(\eta-t)_+^{s-1}\,\diff t\right]
        = \E\left[\int_{-\infty}^{\eta} w(t)\,t^{k}\,(\eta-t)^{s-1}\,\diff t\right].
    \end{align*}
    Expanding $(\eta-t)^{s-1} = \sum_{j=0}^{s-1} \binom{s-1}{j} \eta^{s-1-j} (-t)^{j}$ via the binomial theorem yields
    \begin{align*}
        C_{1, k} &= \E\left[ \sum_{j=0}^{s-1} \binom{s-1}{j} (-1)^{j}\, \eta^{s-1-j} \int_{-\infty}^{\eta} t^{k+j}\, w(t)\,\diff t \right] \\
            &= \E\left[ \sum_{j=0}^{s-1} \binom{s-1}{j} (-1)^{j}\, \eta^{s-1-j}\, J_{k+j}(\eta) \right]
             = (s-1)!\,\E[g_k(\eta)],
    \end{align*}
    by the definitions of $J_m$ and $g_k$. The same computation gives $C_{2, k} = (s-1)!\,\E[g_k(\xi)]$.
    Subtracting the two expressions and dividing by $(s-1)!$ yields \eqref{eq:delta_wt}.
\end{proof}

Although the function $J_m$ is defined as an integral, it can be computed recursively using the following recurrence relation.
Using integration by parts, it is straightforward to check that $J_m(y) = -y^{m - 1} w(y) + (m - 1) J_{m - 2}(y)$ for $m \ge 2$.
Consequently, the function $J_k$ can be computed recursively using the base cases $J_0(y) = \Phi(y)$ and $J_1(y) = -w(y)$, where $\Phi$ is the standard Gaussian CDF.
The function $J_m^+$ satisfies the same recurrence relation, but with different base cases $J_0^+(y) = \Phi(y) - 1/2$ and $J_1^+(y) = w(0)-w(y)$.

\subsubsection{Exponentially-Weighted Moment Characterization}\label{sec:exponentially_weighted_moment_characterization}

Let $\tilde{w}(t) = e^{-t}$. Define the exponentially-weighted signed density $\tilde \phi_{s,\wt}(t) \equiv \tilde{w}(t)\,\phi_s(t)$ on $[0, \infty)$.
The following proposition gives the moment representation of this weighted signed measure.
\begin{proposition}
    Suppose that the first $s - 1$ moments of both $\xi$ and $\eta$ exist.
    Then the moment sequence of the signed measure with density $\tilde \phi_{\mathrm{wt}}(t) \equiv e^{-t} \phi(t)$ on $[0, \infty)$ is given by
    \begin{equation}\label{eq:delta_wt_def}
    \tilde \delta_{k,\mathrm{wt}}^{(s)} \equiv \int_{0}^{\infty} t^{k} \tilde{\phi}_{s, \mathrm{wt}}(t) \diff t = \E[\tilde{g}_k(\eta)] - \E[\tilde{g}_k(\xi)],
    \end{equation}
    where $\tilde{g}_k(y) = \frac{1}{(s-1)!}\sum_{j=0}^{s-1} \binom{s-1}{j} (-1)^j y^{s-1-j} L(k+j+1, y)$, and $L(a, y) = \int_0^y t^{a-1} e^{-t} \diff t$ is the lower incomplete gamma function.
\end{proposition}
The proof of this proposition is similar to the proof of Proposition \ref{prop:gaussian_hamburger_moment}, and is therefore omitted.

\subsection{Numerical Stabilization of Moment Matrices}
\label{sec:numerical-stabilization}

The moment characterizations in Theorems~\ref{thm:st_unified} and \ref{thm:gaussian_weighted} are formulated in terms of Hankel-type matrices constructed from monomial moments.
This representation is algebraically convenient, but the monomial basis may be poorly conditioned when the truncation order is large.
In this section, we describe equivalent formulations based on orthogonal polynomial bases, which are numerically more stable.
These formulations preserve the positive semidefinite conditions exactly, since they are obtained from the original Hankel matrices by nonsingular congruence transformations.

\subsubsection{The Hamburger Case (\texorpdfstring{$I = \R$}{I = ℝ}) with Gaussian Weighting}\label{sec:numerical-hamburger}

For $I = \mathbb{R}$, Theorem~\ref{thm:gaussian_weighted} characterizes $\xi\sicx\eta$ by the positive semidefiniteness of $H_n(\boldsymbol{\delta}_{\wt}^{(s)})$ for $n \ge 0$, where $\delta_{k,\wt}^{(s)} = \int_{-\infty}^{\infty} t^k w(t)\phi_s(t)\diff t$ and $w(t)=\frac{1}{\sqrt{2\pi}}e^{-t^2/2}$ is the standard Gaussian density.
We now rewrite this condition in an orthonormal Hermite basis.

Let $\He_i(\cdot)$ be the probabilist's Hermite polynomial of degree $i$, defined by $\He_0(t)=1, \He_1(t)=t$, and
\begin{equation}\label{eq:hermite_recurrence}
    \He_{k+1}(t) = t\,\He_k(t) - k\,\He_{k-1}(t)
    \quad \text{for} \quad k \ge 1.
\end{equation}
These polynomials are orthogonal with respect to the Gaussian weight:
\[\int_{-\infty}^{\infty} \He_i(t)\He_j(t)\,w(t)\diff t = i! \I{i=j} \quad \text{for } i,j \ge 0.\]
We use the orthonormal version $\widehat{\He}_i(t) = \He_i(t)/\sqrt{i!}$.
Since $\widehat{\He}_i(t)$ is a polynomial in $t$ of degree $i$, we can write $\widehat{\He}_i(t)=\sum_{r=0}^{i} a_{ir}t^{r}$ for coefficients
\begin{equation}\label{eq:hermite_coeff}
    a_{ir} = \begin{cases}
        \displaystyle\frac{\sqrt{i!}\;(-1)^{(i-r)/2}}
                         {2^{(i-r)/2}\,((i-r)/2)!\,r!}, & i-r \text{ even}, \\[4pt]
        0, & i-r \text{ odd}.
    \end{cases}
\end{equation}
Define the matrix $A_n = (a_{ir})_{0\le i,r\le n}$, where $a_{ir}=0$ for $r>i$.
Then the matrix $A_n$ is lower triangular with nonzero diagonal entries $a_{ii}=1/\sqrt{i!}\neq 0$, and is therefore nonsingular.
For $n \ge 0$, define the transformed matrix $B_n^{(s)} = (b_{ij}^{(s)})_{0\le i,j\le n}$, where $b_{ij}^{(s)} = \int_{-\infty}^{\infty} \widehat{\He}_i(t)\widehat{\He}_j(t)\,\phi_{s,\wt}(t)\diff t$.
It is straightforward to verify that $B_n^{(s)} = A_n\,H_n(\boldsymbol{\delta}_{\wt}^{(s)})\,A_n^{\!\top}.$
Since $A_n$ is nonsingular, it follows that $B_n^{(s)} \succeq 0 \Longleftrightarrow H_n(\boldsymbol{\delta}_{\wt}^{(s)}) \succeq 0$.
Thus, the positive semidefinite condition in Theorem~\ref{thm:gaussian_weighted} can be equivalently expressed as $B_n^{(s)} \succeq 0$ for all $n \ge 0$.

We next describe how to compute the entries of $B_n^{(s)}$.
For $y \in \R$, define the function
\begin{equation}\label{eq:Gamma_def}
    \Gamma_{ij}^{(s)}(y) =
    \frac{1}{(s-1)!} \int_{-\infty}^{y} \widehat{\He}_i(t)\widehat{\He}_j(t)\,w(t)\,(y-t)^{s-1}\diff t.
\end{equation}
Then it follows that
\(
    b_{ij}^{(s)} = \E\bigl[\Gamma_{ij}^{(s)}(\eta)\bigr] - \E\bigl[\Gamma_{ij}^{(s)}(\xi)\bigr].
\)

To compute $\Gamma_{ij}^{(s)}(y)$ in a numerically stable manner, we exploit the product formula for Hermite polynomials (Feldheim--Watson identity):
\begin{equation}\label{eq:hermite_product}
    \widehat{\He}_i(t)\widehat{\He}_j(t)
    = \frac{1}{\sqrt{i!j!}} \sum_{k=0}^{\min(i,j)} \binom{i}{k}\binom{j}{k} k! \,\He_{i+j-2k}(t) \quad \text{for } i,j \ge 0.
\end{equation}

Define the partial integral function
\begin{equation}\label{eq:K_def}
    K_m^{(s)}(y) \equiv \int_{-\infty}^{y} \He_m(t)\,w(t)\,(y-t)^{s-1}\diff t
    \quad \text{for } m \ge 0.
\end{equation}
Substituting \eqref{eq:hermite_product} and \eqref{eq:K_def} into \eqref{eq:Gamma_def}, $\Gamma_{ij}^{(s)}(y)$ is given by a linear combination of the functions $K_m^{(s)}(y)$:
\begin{equation}\label{eq:Gamma_entry}
    \Gamma_{ij}^{(s)}(y)
    = \frac{1}{(s-1)!\sqrt{i!j!}}
      \sum_{k=0}^{\min(i,j)} \binom{i}{k}\binom{j}{k} k! \; K_{i+j-2k}^{(s)}(y) \quad \text{for } i,j \ge 0.
\end{equation}

It remains to compute $K_m^{(s)}(y)$.
Using the identities $\He_{m - 1}'(t) = (m - 1) \,\He_{m - 2}(t)$, $w'(t) = -t\,w(t)$, and \eqref{eq:hermite_recurrence}, we can derive the differentiation identity
\[
    -\frac{\diff}{\diff t}\left[\He_{m-1}(t)w(t)(y{-}t)^{s-1}\right]
    = \He_m(t)w(t)(y{-}t)^{s-1}
      + (s{-}1)\He_{m-1}(t)w(t)(y{-}t)^{s-2}
\]
for $m \ge 1$ and $s \ge 1$.
Integrating from $-\infty$ to $y$ yields, for $m \ge 1$,
\begin{equation}\label{eq:K_recurrence}
    K_m^{(s)}(y) =
    \begin{cases}
        -(s-1)\,K_{m-1}^{(s-1)}(y), & s \ge 2,\\
        -\He_{m-1}(y)\,w(y),        & s = 1.
    \end{cases}
\end{equation}
Iterating \eqref{eq:K_recurrence} until $s=1$ or $m=1$ yields
\begin{equation}\label{eq:K_closed}
    K_m^{(s)}(y) =
    \begin{cases}
        (-1)^s\,(s-1)! \,\He_{m-s}(y)\,w(y),           & m \ge s,\\
        (-1)^m \dfrac{(s-1)!}{(s-1-m)!}\,K_0^{(s-m)}(y), & 0 \le m < s.
    \end{cases}
\end{equation}
The base integrals $K_0^{(r)}(y) = \int_{-\infty}^{y} w(t)(y-t)^{r-1}\diff t$ satisfy the stable forward recurrence
\begin{equation}\label{eq:K0_recurrence}
    K_0^{(r+1)}(y) = y\,K_0^{(r)}(y) + (r-1)\,K_0^{(r-1)}(y) \quad \text{for } r \ge 2,
\end{equation}
with $K_0^{(1)}(y) = \Phi(y)$ and $K_0^{(2)}(y) = y\Phi(y) + w(y)$, where $\Phi$ is the standard Gaussian CDF.

The empirical counterpart of $B_n^{(s)}$ can be obtained by replacing the expectations of $\Gamma_{ij}^{(s)}(\eta)$ and $\Gamma_{ij}^{(s)}(\xi)$ with the corresponding sample averages.

\subsubsection{The Stieltjes Case (\texorpdfstring{$I=[0,\infty)$}{I=[0,∞)})}\label{sec:numerical-stieltjes}
For $I=[0,\infty)$, Section~\ref{sec:exponentially_weighted_moment_characterization} characterizes $\xi\sicx\eta$ by the positive semidefiniteness of $H_n(\boldsymbol{\delta}_{\mathrm{wt}}^{(s)})$ and $H_n^{(1)}(\boldsymbol{\delta}_{\mathrm{wt}}^{(s)})$ for $n \ge 0$, where $\delta_{k,\mathrm{wt}}^{(s)}=\int_0^\infty t^k e^{-t}\phi_s(t) \diff t$ for $k\ge0$.
We now rewrite these two conditions in a scaled Laguerre basis.

Let $L_i$ be the Laguerre polynomial of degree $i$, defined by $L_0(x)=1, L_1(x)=1-x$,
and
\begin{equation}\label{eq:laguerre_recurrence}
(k+1)L_{k+1}(x)=(2k+1-x)L_k(x)-kL_{k-1}(x)
\quad \text{for} \quad k \ge 1.
\end{equation}

For $p\in\{0,1\}$ and $n \ge 0$, define the matrices $\tilde{B}_n^{(s,p)} = (\tilde{b}_{ij}^{(s,p)})_{0\le i,j\le n}$ with entries $\tilde{b}_{ij}^{(s,p)} = \int_0^\infty t^p L_i(t)L_j(t)e^{-t}\phi_s(t)\diff t$.
Using the same argument as in Section~\ref{sec:numerical-hamburger}, we have
$
\tilde{B}_n^{(s,0)}\succeq0
\Longleftrightarrow
H_n(\boldsymbol{\delta}_{\mathrm{wt}}^{(s)})\succeq0,
$ and  $
\tilde{B}_n^{(s,1)}\succeq0
\Longleftrightarrow
H_n^{(1)}(\boldsymbol{\delta}_{\mathrm{wt}}^{(s)})\succeq0.
$
Thus, the positive semidefinite conditions in Section~\ref{sec:exponentially_weighted_moment_characterization} can be equivalently expressed as $\tilde{B}_n^{(s,0)}\succeq0$ and $\tilde{B}_n^{(s,1)}\succeq0$ for all $n \ge 0$.

We next describe how to compute the entries of $\tilde{B}_n^{(s,0)}$ and $\tilde{B}_n^{(s,1)}$.
For $p \in \{0, 1\}$, $y \ge 0$, and $0 \le i,j \le n$, define
\begin{equation}
    \tilde{\Gamma}_{ij}^{(s,p)}(y) =
    \frac{1}{(s-1)!} \int_0^y t^p L_i(t)L_j(t)e^{-t}(y-t)^{s-1}\diff t.
    \label{eq:tildeGamma_def}
\end{equation}
Then it follows that
\(
\tilde{b}_{ij}^{(s,p)} = \E[\tilde{\Gamma}_{ij}^{(s,p)}(\eta)] - \E[\tilde{\Gamma}_{ij}^{(s,p)}(\xi)].
\)

To compute $\tilde{\Gamma}_{ij}^{(s,p)}(y)$, splitting $\int_0^y = \int_0^\infty - \int_y^\infty$ in~\eqref{eq:tildeGamma_def} and substituting $t = u + y$ in the tail integral gives
\begin{multline}\label{eq:Gamma_split}
    \tilde{\Gamma}_{ij}^{(s,p)}(y)
    = \frac{1}{(s-1)!}
      \int_0^\infty t^p (y-t)^{s-1} e^{-t} L_i(t)L_j(t)\diff t \\
    - \frac{e^{-y}}{(s-1)!}
      \int_0^\infty (u+y)^p (-u)^{s-1} e^{-u}
        L_i(u+y)L_j(u+y)\diff u .
\end{multline}
Both integrals can be computed exactly by Gauss--Laguerre quadrature with at least $\lceil (i+j+s+1)/2 \rceil$ nodes.

When $y$ is small (e.g., $y < 2$), the two terms in~\eqref{eq:Gamma_split} become nearly equal and their subtraction suffers from catastrophic cancellation; in this regime one may instead use the change of variables $u=yv$ to obtain
\[
    \tilde{\Gamma}_{ij}^{(s,p)}(y)=
    \frac{y^{p+s}}{(s-1)!}
    \int_0^1 v^p(1-v)^{s-1}e^{-yv}
    L_i(yv)L_j(yv) \diff v ,
\]
which can be evaluated by Gauss--Jacobi quadrature with respect to the weight $v^p(1-v)^{s-1}$ on $[0,1]$.

\subsubsection{The Hausdorff Case (I=[0,1])}
\label{sec:numerical-hausdorff}

For $I = [0,1]$, Theorem~\ref{thm:st_unified} requires the positive semidefiniteness of $H_n^{(1)}(\boldsymbol{\delta}^{(s)})$ and $H_n(\Delta\boldsymbol{\delta}^{(s)})$, where $\delta_k^{(s)} = \int_0^1 t^k\phi_s(t)\diff t$.
We now rewrite these two conditions in a shifted Chebyshev basis.

Let $S_i$ be the Chebyshev polynomial of the first kind of degree $i$, defined by $S_0(x)=1, S_1(x)=x$, and $
S_{k+1}(x) = 2x S_k(x) - S_{k-1}(x)$ for $k \ge 1$.
We use the shifted Chebyshev polynomials $S_i(2t-1)$ on $[0,1]$.

For $p \in \{0, 1\}$ and $n \geq 0$, define the matrices $\check{B}_n^{(s,p)} = (\check{b}_{ij}^{(s,p)})_{0\le i,j\le n}$ with entries $\check{b}_{ij}^{(s,p)} = \int_0^1 t^{1-p} (1-t)^p S_i(2t-1) S_j(2t-1) \phi_s(t) \diff t$.
Using the same argument as in Section~\ref{sec:numerical-hamburger}, we have
$\check{B}_n^{(s,0)}\succeq 0 \Longleftrightarrow H_n^{(1)}(\boldsymbol{\delta}^{(s)})\succeq0$, and $\check{B}_n^{(s,1)}\succeq 0 \Longleftrightarrow H_n(\Delta\boldsymbol{\delta}^{(s)})\succeq0.$
Thus, the positive semidefinite conditions in Theorem~\ref{thm:st_unified} can be equivalently expressed as $\check{B}_n^{(s,0)}\succeq0$ and $\check{B}_n^{(s,1)}\succeq0$ for all $n \ge 0$.

We next describe how to compute the entries of $\check{B}_n^{(s,p)}$ for $p \in \{0, 1\}$.
For $y\in[0,1]$, $p \in \{0, 1\}$, and $0 \le i,j \le n$, define
\[
    \check{\Gamma}_{ij}^{(s,p)}(y)=
    \frac{1}{(s-1)!}
    \int_0^y
    u^{1-p} (1-u)^p S_i(2u-1)S_j(2u-1)(y-u)^{s-1}\diff u.
\]
Then the entries of $\check{B}_n^{(s,p)}$ are given by
\(
\check{b}_{ij}^{(s,p)} = \E[\check{\Gamma}_{ij}^{(s,p)}(\eta)] - \E[\check{\Gamma}_{ij}^{(s,p)}(\xi)].
\)

To compute $\check{\Gamma}_{ij}^{(s,p)}(y)$, after the change of variables $u=yv$, we can obtain
\[
    \check{\Gamma}_{ij}^{(s,p)}(y) = \frac{y^{s}}{(s-1)!} \int_0^1 (yv)^{1-p} (1-yv)^p (1-v)^{s-1} S_i(2yv-1)S_j(2yv-1) \diff v.
\]
These integrals can be evaluated exactly by Gauss-Jacobi quadrature with at least $\lceil (i+j+s+1)/2 \rceil$ nodes.

\subsubsection{The Star-Shaped and Laplace Transform Orders}\label{sec:numerical-other-orders}

The orthogonal polynomial corrections for the star-shaped order ($\le_{\mathrm{ss}}$) and the Laplace transform order ($\le_{\LT}$) of Section~\ref{sec:other_orders} are completely parallel to the Stieltjes case above: both are formulated in the same Laguerre basis $\{L_i\}$ of \eqref{eq:laguerre_recurrence}, and positive semidefiniteness is preserved by the same nonsingular congruence transformation. We record only the resulting formulas, which directly specify the implementation.

\paragraph{The star-shaped order.}
As in Section~\ref{sec:weighted_moment_characterization}, heavy-tailed distributions are regularized by the exponential weight $e^{-t}$. With $\phi_{\mathrm{ss}}(t)$ as in Proposition~\ref{prop:star_moment_representation}, the weighted moments are
\[
    \delta_{k,\wt}^{\mathrm{ss}} = \int_0^\infty t^k e^{-t}\phi_{\mathrm{ss}}(t)\diff t
    = \E[\eta\,\gamma(k{+}1,\eta)] - \E[\xi\,\gamma(k{+}1,\xi)],
\]
where $\gamma(a,y)$ is the lower incomplete gamma function. Only the first moments of $\xi$ and $\eta$ are required, and the moment problem is determinate. For $p\in\{0,1\}$ and $n\ge 0$, define $\tilde{B}_n^{(\mathrm{ss},p)}=(\tilde{b}_{ij}^{(\mathrm{ss},p)})_{0\le i,j\le n}$ with $\tilde{b}_{ij}^{(\mathrm{ss},p)} = \int_0^\infty t^p L_i(t)L_j(t)\,e^{-t}\,\phi_{\mathrm{ss}}(t)\diff t$.
Using the same congruence argument as in Section~\ref{sec:numerical-hamburger}, $\tilde{B}_n^{(\mathrm{ss},p)}\succeq 0 \Longleftrightarrow H_n^{(p)}(\boldsymbol{\delta}_{\wt}^{\mathrm{ss}})\succeq 0$, so the star-shaped order is equivalently characterized by $\tilde{B}_n^{(\mathrm{ss},0)}\succeq 0$ and $\tilde{B}_n^{(\mathrm{ss},1)}\succeq 0$ for all $n\ge 0$. The entries admit the per-observation form
\[
    \Gamma_{ij}^{(\mathrm{ss},p)}(y)=\int_0^y t^p L_i(t)L_j(t)\,e^{-t}\diff t,\qquad
    \tilde{b}_{ij}^{(\mathrm{ss},p)}=\E[\eta\,\Gamma_{ij}^{(\mathrm{ss},p)}(\eta)]-\E[\xi\,\Gamma_{ij}^{(\mathrm{ss},p)}(\xi)].
\]
Note that $\Gamma_{ij}^{(\mathrm{ss},p)}$ is simply a truncated Laguerre moment and contains no $(y-t)^{s-1}$ factor, so it is structurally simpler than $\tilde{\Gamma}_{ij}^{(s,p)}$ in \eqref{eq:tildeGamma_def}. To evaluate it, split $\int_0^y=\int_0^\infty-\int_y^\infty$ for large $y$ (the first term is a pure Laguerre moment, equal to $\delta_{ij}$ for $p=0$, and the tail is handled by Gauss--Laguerre quadrature after $u=t-y$); for small $y$, the change of variables $t=yv$ yields a Gauss--Jacobi quadrature on $[0,1]$ with weight $v^p$, which avoids catastrophic cancellation.

\paragraph{The Laplace transform order.}
For $\le_{\LT}$, the factor $e^{-t}$ is already present in the definition $\phi_{\LT}(t)=e^{-t}[\E[e^{-t\xi}]-\E[e^{-t\eta}]]$, so no additional exponential weighting is needed; all moments $\delta_k^{\LT}=k!\bigl(\E[(1+\xi)^{-(k+1)}]-\E[(1+\eta)^{-(k+1)}]\bigr)$ of \eqref{eq:lt_moment_sequence} are finite and the moment problem is determinate. For $p\in\{0,1\}$ and $n\ge 0$, define $\tilde{B}_n^{(\LT,p)}=(\tilde{b}_{ij}^{(\LT,p)})_{0\le i,j\le n}$ with
\[
    \tilde{b}_{ij}^{(\LT,p)} = \int_0^\infty t^p L_i(t)L_j(t)\,\phi_{\LT}(t)\diff t
    = \E[\Lambda_{ij}^{(p)}(1+\xi)]-\E[\Lambda_{ij}^{(p)}(1+\eta)],
\]
where the auxiliary function (now on the full half-line) is $\Lambda_{ij}^{(p)}(z)\equiv\!\int_0^\infty t^p L_i(t)L_j(t)e^{-tz}\!\diff t$, $z>0$.
The same congruence argument yields $\tilde{B}_n^{(\LT,p)}\succeq 0 \Longleftrightarrow H_n^{(p)}(\boldsymbol{\delta}^{\LT})\succeq 0$, so $\xi\le_{\LT}\eta$ is equivalently characterized by $\tilde{B}_n^{(\LT,0)}\succeq 0$ and $\tilde{B}_n^{(\LT,1)}\succeq 0$ for all $n\ge 0$. Since $z=1+y\ge 1$, the substitution $u=zt$ places $\Lambda_{ij}^{(p)}(z)$ in standard Gauss--Laguerre form with weight $u^p e^{-u}$, and the computation is stable as $u/z\le u$; for $p=0$, the Laguerre linearization $L_iL_j=\sum_k c_{ijk}L_k$ together with $\int_0^\infty L_k(t)e^{-tz}\diff t=(z-1)^k/z^{k+1}$ gives the closed form $\Lambda_{ij}^{(0)}(1+y)=\sum_k c_{ijk}\,y^k/(1+y)^{k+1}$.

For both orders, the empirical matrices are obtained by replacing expectations with sample averages, and the test statistic is $\min\{\lambda_{\min}(\hat{B}_n^{(\cdot,0)}),\lambda_{\min}(\hat{B}_n^{(\cdot,1)})\}$, exactly as in the $\sicx$ case.

\section{Auxiliary Results for the CFEP Method}\label{sec:cfep_supp}

\subsection{The Lexicographic Selection Rule}\label{sec:cfep_selection}

We verify the lexicographic rule in \hyperref[eq:test_selection]{Section~\ref*{sec:test_prelim}(ii)} of the Appendix. For each $\mathbf d\in\R^{m+1}$, let $M_*(\mathbf d)$ be the first operator $M$ in the fixed ordering of $\mathcal H_n^I$ for which $\lambda_{\min}(M(\mathbf d))=\tau(\mathbf d)$. Define $D_*:\R^{m+1}\to\mathcal S_{n+1}$ by $D_*(\mathbf d)=M(\mathbf d)$ when $M_*(\mathbf d)=M$. For $D=D_*(\mathbf d)$, the unit eigenvectors of $D$ corresponding to $\lambda_{\min}(D)$ form a nonempty compact set. Minimizing each coordinate in turn over the vectors retained at the preceding step leaves a nonempty compact set. Once all $n+1$ coordinates have been fixed, exactly one vector remains. Denote it by $\mathbf v_*(\mathbf d)$.

By construction, $\mathbf v_*(\mathbf d)^\top D\mathbf v_*(\mathbf d)=\lambda_{\min}(D)=\tau(\mathbf d)$, which proves the first condition in \eqref{eq:test_selection}. For $c>0$, linearity gives $M(c\mathbf d)=cM(\mathbf d)$ for every $M\in\mathcal H_n^I$. Thus the ordering of the smallest eigenvalues and all ties are preserved, so $M_*(c\mathbf d)=M_*(\mathbf d)$. Since $cD$ and $D$ have the same eigenspace for their respective smallest eigenvalues, the lexicographic rule selects the same unit vector. This proves the second condition in \eqref{eq:test_selection}.

It remains to verify Borel measurability. The map $M_*:\R^{m+1}\to\mathcal H_n^I$ is Borel measurable since it involves finitely many comparisons of continuous functions. On each Borel set $\{\mathbf d:M_*(\mathbf d)=M\}$, $D_*$ agrees with the continuous map $M$. Since $\mathcal H_n^I$ is finite, $D_*$ is also Borel measurable.

For $j=0,\ldots,n$ and $t\in\R$, let $\mathcal C_{j,t}$ be the set of all $(A,\mathbf u)\in\mathcal S_{n+1}\times\R^j$, with $\mathbf u=(u_0,\ldots,u_{j-1})^\top$, for which there exists a vector $\mathbf v=(v_0,\ldots,v_n)^\top\in\mathbb S^n$ satisfying
$A\mathbf v=\lambda_{\min}(A)\mathbf v$, $v_i=u_i\;(0\le i<j)$, $v_j\le t$.
When $j=0$, we omit $\mathbf u$ and the coordinate equalities, so that $\mathcal C_{0,t}\subseteq\mathcal S_{n+1}$.

The set $\mathcal C_{j,t}$ is closed. Indeed, let $(A_k,\mathbf u_k)\in\mathcal C_{j,t}$ converge to $(A,\mathbf u)$ and choose a corresponding unit vector $\mathbf v_k$ for each $k$. By compactness of $\mathbb S^n$, we may assume, after passing to a subsequence, that $\mathbf v_k\to\mathbf v\in\mathbb S^n$ as $k\to\infty$. Since $\lambda_{\min}$ is continuous, we have
\begin{gather*}
 A\mathbf v
 =\lim_{k\to\infty}A_k\mathbf v_k
 =\lim_{k\to\infty}\lambda_{\min}(A_k)\mathbf v_k
 =\lambda_{\min}(A)\mathbf v,\\*
 v_i=\lim_{k\to\infty}v_{k,i}=\lim_{k\to\infty}u_{k,i}=u_i\quad(0\le i<j),
 \qquad v_j=\lim_{k\to\infty}v_{k,j}\le t.
\end{gather*}
Thus $(A,\mathbf u)\in\mathcal C_{j,t}$.

Write $\mathbf v_*=(v_{*,0},\ldots,v_{*,n})^\top$, where $v_{*,j}:\R^{m+1}\to[-1,1]$. Once the first $j$ coordinates have been fixed, the lexicographic rule gives $v_{*,j}(\mathbf d)\le t$ if and only if at least one of the remaining unit eigenvectors satisfies $v_j\le t$. Thus
\[
 \{\mathbf d:v_{*,j}(\mathbf d)\le t\}
 =\big\{\mathbf d:\big(D_*(\mathbf d),(v_{*,0}(\mathbf d),\ldots,v_{*,j-1}(\mathbf d))^\top\big)\in \mathcal C_{j,t}\big\}.
\]
For $j=0$, the right-hand side is $\{\mathbf d:D_*(\mathbf d)\in \mathcal C_{0,t}\}$, a Borel set for every $t\in\R$. Thus $v_{*,0}$ is Borel measurable. For $j\ge1$, if $v_{*,0},\ldots,v_{*,j-1}$ are Borel measurable, the right-hand side is again the inverse image of a closed set under a Borel measurable map. Hence $v_{*,j}$ is Borel measurable. By induction, all coordinates of $\mathbf v_*$ are Borel measurable, and so is $\mathbf v_*:\R^{m+1}\to\mathbb S^n$.\qed

\subsection{Proof of Lemma~\ref{lem:cfep_gaussian}}\label{sec:cfep_gaussian_proof}

\begin{proof}
Fix $0<\alpha\le\Phi(-\sqrt{2r})$ and let $A_\alpha=\{\mathbf x\in\R^r:h(\mathbf x)\le\alpha\}$.
Since $J$ is a bounded Borel measurable function, $h$ is Borel measurable by \eqref{eq:cd_h}. Consequently, $A_\alpha$ is a Borel set and $\p\big(h(\mathbf Z)\le\alpha\big)=\gamma(A_\alpha)$. We first show that
\begin{equation}\label{eq:cd_outer}
 A_\alpha\subseteq\{\mathbf x\in\R^r:\|\mathbf x\|^2\ge 2r\}.
\end{equation}
For $\mathbf x,\mathbf y\in\R^r$, let $\mathbf w=\boldsymbol\beta_*(\mathbf x)$ and $\mathbf d=\boldsymbol\beta_*(\mathbf x+\mathbf y)-\mathbf w$. Both $\mathbf w$ and $\mathbf w+\mathbf d$ belong to $\mathcal K$. By \eqref{eq:cd_opt}, $\mathbf w+\mathbf d$ minimizes at $\mathbf x+\mathbf y$ and $\mathbf w$ minimizes at $\mathbf x$. Thus $\mathbf d^\top(\mathbf x+\mathbf y)\le0$ and $\mathbf d^\top\mathbf x\ge0$.
It follows that
\[
    g(\mathbf x,\mathbf y)-\mathbf w^\top(\mathbf x-\mathbf y) =\mathbf d^\top(\mathbf x-\mathbf y) =2\mathbf d^\top\mathbf x-\mathbf d^\top(\mathbf x+\mathbf y)\ge0.
\]
If $\mathbf w=\mathbf0$, the above inequality implies that $g(\mathbf x,\mathbf y)\ge0$ for every $\mathbf y\in\R^r$ and hence $h(\mathbf x)=1$. Therefore, for any $\mathbf x\in A_\alpha$, we have $\mathbf w\ne\mathbf0$ and
\begin{equation}\label{eq:cd_proj}
    \Phi(-\sqrt{2r})\ge\alpha\ge h(\mathbf x) \ge\p\big(\mathbf w^\top\mathbf C \le\mathbf w^\top\mathbf x\big) =\Phi\left(\frac{\mathbf w^\top\mathbf x}{\|\mathbf w\|}\right) \ge\Phi(-\|\mathbf x\|).
\end{equation}
Here the third inequality follows from the inclusion of the event on its right in $\{g(\mathbf x,\mathbf C)\ge0\}$. The equality follows since $\mathbf w^\top\mathbf C$ is normal with mean zero and variance $\|\mathbf w\|^2$, and the last inequality follows from the Cauchy--Schwarz inequality. Since $\Phi$ is strictly increasing, it follows from \eqref{eq:cd_proj} that $\|\mathbf x\|\ge\sqrt{2r}$. This proves \eqref{eq:cd_outer}.

We now show that $\gamma(A_\alpha)\le\alpha$. Write $A=A_\alpha$ and $p=\gamma(A)$. For $c>1$, let $cA=\{c\mathbf x:\mathbf x\in A\}$ and $q_c=\gamma(cA)$. Since $h\le\alpha$ on $A$ and $h>\alpha$ on $A^{\mathrm c}$, we have
\begin{align}
 \int_A h\diff\gamma-\int_{cA}h\diff\gamma
 &=\int_{A\setminus cA}h\diff\gamma-\int_{cA\setminus A}h\diff\gamma\notag\\
 &\le\alpha\big[\gamma(A\setminus cA)-\gamma(cA\setminus A)\big]
 =\alpha(p-q_c).\label{eq:cd_upper}
\end{align}

To obtain a lower bound for the same difference, define $\rho_c:\R^r\to(0,\infty)$ by $\rho_c(\mathbf x)=c^r\exp\bigl(-\frac{c^2-1}{2}\|\mathbf x\|^2\bigr)$.
The change of variables $\mathbf u=c\mathbf x$ in the standard normal density gives
\begin{equation}\label{eq:cd_scale}
 q_c=\int_A\frac{c^r}{(2\pi)^{r/2}}\exp\left(-\frac{c^2}{2}\|\mathbf x\|^2\right)\diff\mathbf x
     =\int_A \rho_c(\mathbf x)\diff\gamma(\mathbf x).
\end{equation}
For every $\mathbf x\in A$ and $\mathbf y\in\R^r$,
\begin{equation}\label{eq:cd_product}
    \rho_c(\mathbf x)\rho_c(\mathbf y) =c^{2r}\exp\left[-\frac{c^2-1}{2} \big(\|\mathbf x\|^2+\|\mathbf y\|^2\big)\right] \le\exp\big[r(2\log c-c^2+1)\big]<1.
\end{equation}
The first inequality follows from $\|\mathbf x\|^2\ge2r$ by \eqref{eq:cd_outer}, and the second from $2\log c=\log(c^2)<c^2-1$ for $c>1$.

Let $\Gamma=\gamma\otimes\gamma$. By \eqref{eq:cd_opt} and \eqref{eq:cd_g}, $g(c\mathbf x,c\mathbf y)=c\,g(\mathbf x,\mathbf y)$, so $J(c\mathbf x,c\mathbf y)=J(\mathbf x,\mathbf y)$. Also, $g(\mathbf y,\mathbf x)=-g(\mathbf x,\mathbf y)$, so $J(\mathbf x,\mathbf y)+J(\mathbf y,\mathbf x)\ge1$, with both indicators equal to one in the event of a tie. It follows that
\begin{align}
 \int_A h\diff\gamma-\int_{cA}h\diff\gamma
 &=\int_{A\times\R^r}J(\mathbf x,\mathbf y)
             \big[1-\rho_c(\mathbf x)\rho_c(\mathbf y)\big]\diff\Gamma(\mathbf x,\mathbf y)\notag\\
 &\ge\int_{A\times A}J(\mathbf x,\mathbf y)
             \big[1-\rho_c(\mathbf x)\rho_c(\mathbf y)\big]\diff\Gamma(\mathbf x,\mathbf y)\notag\\
 &\ge\frac12\int_{A\times A}
             \big[1-\rho_c(\mathbf x)\rho_c(\mathbf y)\big]\diff\Gamma(\mathbf x,\mathbf y)
       =\frac12(p^2-q_c^2).\label{eq:cd_lower}
\end{align}
For the first equality, use \eqref{eq:cd_h} and apply the change of variables $\mathbf u=c\mathbf x$, $\mathbf v=c\mathbf y$ to the integral over $cA\times\R^r$. The first inequality follows from the nonnegativity of the integrand by \eqref{eq:cd_product}. For the second, interchange $\mathbf x$ and $\mathbf y$ in the integral over $A\times A$ and average the two expressions. The last equality follows from \eqref{eq:cd_scale} and the product form of $\Gamma$.

If $p=0$, the conclusion is immediate. Suppose that $p>0$. Taking $\mathbf y=\mathbf0$ in \eqref{eq:cd_product} gives $0<\rho_c(\mathbf x)<c^{-r}<1$ on $A$. Hence $q_c<p$ by \eqref{eq:cd_scale}. Combining \eqref{eq:cd_upper} and \eqref{eq:cd_lower} and dividing by $p-q_c$ gives $\frac{p+q_c}{2}\le\alpha$.
As $c\downarrow1$, $\rho_c(\mathbf x)\to1$ for every $\mathbf x\in A$. Thus $q_c\to p$ by \eqref{eq:cd_scale} and dominated convergence. Letting $c\downarrow1$ in the preceding inequality yields $\p\big(h(\mathbf Z)\le\alpha\big)=p\le\alpha$, as desired.
\end{proof}

\subsection{Proof of Lemma~\ref{lem:cfep_split}}\label{sec:cfep_split_proof}

We compare a uniform split into two halves with a split in which each observation is assigned independently to either group with probability $1/2$. Using the same uniform random variables for both schemes, we show that the corresponding group sums differ by $o_p(\sqrt N)$. After division by $\sqrt N$, the group sums therefore have the same joint limit under both schemes. Under independent assignment, this limit is Gaussian by the multivariate central limit theorem.

\begin{proof}
Let $q$ be the prescribed size of the first group, so that $|q-N/2|\le1/2$. Generate i.i.d.\ uniform random variables $U_{bi}$ on $(0,1)$ for $b=1,2$ and $i=1,\ldots,N$, independently of the observations. For split $b$, order the indices by increasing $U_{bi}$. Assign the first $q$ indices to the first group and the rest to the second. All orderings are equally likely, so the resulting partition has the required distribution.

Let $\epsilon_{bi}$ be $1$ or $-1$ according as index $i$ belongs to the first or the second group in split $b$. For the independent assignments, define $\sigma_{bi}=2\I{U_{bi}\le1/2}-1$, $M_b=\sum_{i=1}^{N}\I{U_{bi}\le1/2}$.
In the ordering induced by the $U_{bi}$'s, $\epsilon_{bi}$ and $\sigma_{bi}$ are positive for the first $q$ and the first $M_b$ observations, respectively. Thus $(\epsilon_{bi}-\sigma_{bi})^2$ equals four at exactly $|M_b-q|$ indices and zero elsewhere. Conditional on the $U_{bi}$'s, the cross terms vanish by independence and centering of the $\mathbf W_i$'s. Hence
\begin{equation}\label{eq:cd_signs}
    \E\left\|\tfrac1{\sqrt{N}}\sum_{i=1}^{N}(\epsilon_{bi}{-}\sigma_{bi})\mathbf W_i\right\|^2 =\tfrac{4\operatorname{tr}(\Omega)}{N}\,\E|M_b{-}q| \le\tfrac{2\operatorname{tr}(\Omega)}{N}(\sqrt N{+}1) \to0\;\text{as }N\to\infty.
\end{equation}
The inequality follows since $M_b\sim\operatorname{Binomial}(N,1/2)$ and $\E|M_b-q|\le\E|M_b-N/2|+1/2\le\sqrt{\operatorname{Var}(M_b)}+1/2=(\sqrt N+1)/2$.

Define $\mathbf S_0=\frac1{\sqrt{N}}\sum_{i=1}^{N}\mathbf W_i,$ $\mathbf S_b=\frac1{\sqrt{N}}\sum_{i=1}^{N} \sigma_{bi}\mathbf W_i,$ $b=1,2$.

The triples $(\mathbf W_i,\sigma_{1i}\mathbf W_i,\sigma_{2i}\mathbf W_i)$ are i.i.d.\ over $i$. Each component has covariance matrix $\Omega$, and the three cross-covariance matrices vanish since $\E[\sigma_{1i}]=\E[\sigma_{2i}]=\E[\sigma_{1i}\sigma_{2i}]=0$. Hence $\mathbf S_0,\mathbf S_1,\mathbf S_2$ converge jointly to three independent $\mathcal{N}_r(\mathbf0,\Omega)$ vectors by the multivariate central limit theorem.

Since $\I{\epsilon_{bi}=1}=(1+\epsilon_{bi})/2$ and $\I{\epsilon_{bi}=-1}=(1-\epsilon_{bi})/2$, for $b=1,2$ we have
\begin{align*}
 \frac{2q}{\sqrt N}\,\overline{\mathbf W}_{1,b}
 &=\mathbf S_0+\frac1{\sqrt N}\sum_{i=1}^N\epsilon_{bi}\mathbf W_i
 =\mathbf S_0+\mathbf S_b+o_p(1),\\*
 \frac{2(N-q)}{\sqrt N}\,\overline{\mathbf W}_{2,b}
 &=\mathbf S_0-\frac1{\sqrt N}\sum_{i=1}^N\epsilon_{bi}\mathbf W_i
 =\mathbf S_0-\mathbf S_b+o_p(1).
\end{align*}
The last equality in each line follows from \eqref{eq:cd_signs}. Since $\sqrt N\,\overline{\mathbf W}=\mathbf S_0$ and both $2q/N$ and $2(N-q)/N$ tend to one as $N\to\infty$, the claimed joint convergence follows from Slutsky's theorem.
\end{proof}

\subsection{Almost Sure Continuity}

\begin{lemma}\label{lem:cfep_continuity}
Under the assumptions of Lemma~\ref{lem:cfep_gaussian}, the functions $J$ and $h$ defined in \eqref{eq:cd_g} and \eqref{eq:cd_h} are continuous at $(\mathbf Z,\mathbf C)$ and $\mathbf Z$, respectively, almost surely.
\end{lemma}

\begin{proof}
For $\mathbf u\in\R^r$, let $\mathcal M(\mathbf u)=\operatorname*{arg\,min}_{\mathbf b\in\mathcal K}\mathbf b^\top\mathbf u$. This is a nonempty compact subset of $\mathcal K$. We first show that $\mathcal M(\mathbf u)$ is a singleton for Lebesgue-almost every $\mathbf u$.

Fix $j\in\{1,\ldots,r\}$ and define $m_j^-,m_j^+:\R^r\to\R$ by $m_j^-(\mathbf u)=\min_{\mathbf b\in\mathcal M(\mathbf u)} b_j$, $m_j^+(\mathbf u)=\max_{\mathbf b\in\mathcal M(\mathbf u)} b_j$.
Let $E_j=\{\mathbf u\in\R^r:m_j^-(\mathbf u)<m_j^+(\mathbf u)\}$. Thus $\mathbf u\in E_j$ if and only if two minimizers at $\mathbf u$ differ in their $j$th coordinate.

Let $\mathbf e_j$ be the $j$th coordinate vector in $\R^r$. 
Fix $\mathbf z\in\R^r$ with $z_j=0$ and write $\mathbf u_t=\mathbf z+t\mathbf e_j$ for $t\in\R$. 
For $t_1<t_2$, take any $\mathbf b\in\mathcal M(\mathbf u_{t_1})$ and $\mathbf d\in\mathcal M(\mathbf u_{t_2})$. 
By optimality, $(\mathbf b-\mathbf d)^\top\mathbf u_{t_1}\le0\le (\mathbf b-\mathbf d)^\top\mathbf u_{t_2}$.
Subtracting gives $(t_2-t_1)(b_j-d_j)\ge0$, so $b_j\ge d_j$. 
Taking the minimum over $\mathbf b$ and the maximum over $\mathbf d$, we obtain $m_j^-(\mathbf u_{t_1})\ge m_j^+(\mathbf u_{t_2})$ whenever $t_1<t_2$.
Thus the open intervals $I_t=(m_j^-(\mathbf u_t),m_j^+(\mathbf u_t))$, $t\in\R$, are pairwise disjoint. 
Each nonempty $I_t$ contains a rational number. 
Hence $\{t:\mathbf u_t\in E_j\}=\{t:I_t\ne\varnothing\}$ is at most countable.

Write $E_j=\bigcup_{k\ge1}E_{j,k}$, where $E_{j,k}=\{\mathbf u\in\R^r:m_j^+(\mathbf u)-m_j^-(\mathbf u)\ge1/k\}$. 
Let $\mathbf x_m\in E_{j,k}$ with $\mathbf x_m\to\mathbf u$ and choose $\mathbf b_m,\mathbf d_m\in\mathcal M(\mathbf x_m)$ with $b_{m,j}-d_{m,j}\ge1/k$. 
By compactness of $\mathcal K\times\mathcal K$, we may assume, after passing to a subsequence, that $(\mathbf b_m,\mathbf d_m)\to(\mathbf b,\mathbf d)\in\mathcal K\times\mathcal K$. 
For each $\mathbf v\in\mathcal K$, taking limits in $\mathbf b_m^\top\mathbf x_m=\mathbf d_m^\top\mathbf x_m\le\mathbf v^\top\mathbf x_m$ gives $\mathbf b^\top\mathbf u=\mathbf d^\top\mathbf u\le\mathbf v^\top\mathbf u$. 
Thus $\mathbf b,\mathbf d\in\mathcal M(\mathbf u)$ and $m_j^+(\mathbf u)-m_j^-(\mathbf u)\ge b_j-d_j=\lim_{m\to\infty}(b_{m,j}-d_{m,j})\ge1/k$. 
Hence $\mathbf u\in E_{j,k}$, so each $E_{j,k}$ is closed and $E_j$ is Borel measurable. 
Since $E_j$ has countable sections parallel to $\mathbf e_j$, it has Lebesgue measure zero by Fubini's theorem. 
Outside $\bigcup_{j=1}^r E_j$, all minimizers agree in every coordinate.

At any $\mathbf u$ with a unique minimizer, $\boldsymbol\beta_*$ is continuous. 
Indeed, if $\mathbf u_k\to\mathbf u$, every convergent subsequence of $\boldsymbol\beta_*(\mathbf u_k)$ has a limit minimizing at $\mathbf u$, by the same argument as above. 
Uniqueness and compactness therefore imply $\boldsymbol\beta_*(\mathbf u_k)\to\boldsymbol\beta_*(\mathbf u)$.

Let $\mathbf U=\mathbf Z+\mathbf C$ and $\mathbf V=\mathbf Z-\mathbf C$. 
They are jointly Gaussian with zero cross-covariance and hence are independent, each with distribution $\mathcal{N}_r(\mathbf0,2I_r)$. 
Since $\mathbf U$ has a density, $\boldsymbol\beta_*$ is continuous at $\mathbf U$ almost surely. 
Conditional on $\mathbf U=\mathbf u$ with $\boldsymbol\beta_*(\mathbf u)\ne\mathbf0$, the variable $[\boldsymbol\beta_*(\mathbf u)]^\top\mathbf V$ is normal with variance $2\|\boldsymbol\beta_*(\mathbf u)\|^2>0$. 
Thus on this event $g(\mathbf Z,\mathbf C)$ is almost surely nonzero and its sign is locally constant.

It remains to consider the event $\boldsymbol\beta_*(\mathbf U)=\mathbf0$. 
On this event, $\mathbf0\in\mathcal K$ and, by \eqref{eq:cd_opt}, $\mathbf U$ belongs to the closed convex cone $\mathcal D=\{\mathbf u\in\R^r:\mathbf b^\top\mathbf u\ge0 \text{ for all }\mathbf b\in\mathcal K\}$.
Since the boundary of a convex set has Lebesgue measure zero and $\mathbf U$ has a density, $\mathbf U\in\operatorname{int}\mathcal D$ almost surely on this event. 
For each $\mathbf u\in\operatorname{int}\mathcal D$ and each nonzero $\mathbf b\in\mathcal K$, we have $\mathbf u-\epsilon\mathbf b\in\mathcal D$ for sufficiently small $\epsilon>0$. Hence $\mathbf b^\top\mathbf u\ge\epsilon\|\mathbf b\|^2>0$. 
Thus $\mathbf0$ is the unique minimizer throughout $\operatorname{int}\mathcal D$. Since $\mathbf U=\mathbf Z+\mathbf C$, \eqref{eq:cd_g} gives $g=0$ and hence $J=1$ in a neighborhood of $(\mathbf Z,\mathbf C)$ almost surely on this event. 
This proves the almost sure continuity of $J$ at $(\mathbf Z,\mathbf C)$.

By Fubini's theorem, for $\gamma$-almost every $\mathbf x$, $J$ is continuous at $(\mathbf x,\mathbf y)$ for $\gamma$-almost every $\mathbf y$. For any such $\mathbf x$ and any $\mathbf x_k\to\mathbf x$, dominated convergence yields
\[
 h(\mathbf x_k)=\int J(\mathbf x_k,\mathbf y)\diff\gamma(\mathbf y)
 \longrightarrow\int J(\mathbf x,\mathbf y)\diff\gamma(\mathbf y)=h(\mathbf x).
\]
Consequently, $h$ is continuous at $\mathbf Z$ almost surely.
\end{proof}

\end{document}